\documentclass[11pt,a4paper,oneside,reqno]{amsart}
\usepackage[left=23mm,right=23mm,top=24mm,bottom=25mm,headheight=15pt,headsep=7mm,footskip=13mm]{geometry}
\usepackage[T1]{fontenc}
\usepackage{lmodern,amsmath,amssymb,amsthm,mathtools,mathrsfs,bm}
\usepackage{microtype,booktabs,xcolor}
\definecolor{Ink}{HTML}{19354D}
\definecolor{Cite}{HTML}{155B60}
\usepackage[colorlinks=true,linkcolor=Ink,citecolor=Cite,urlcolor=Cite,bookmarksnumbered=true,
  pdftitle={A quarter-logarithmic circulation criterion for the axisymmetric Navier--Stokes equations},
  pdfsubject={Two proofs by axial projections and axial wavelets}]{hyperref}
\usepackage{bookmark}
\newcommand{\proofpart}[2]{%
  \clearpage\phantomsection\bookmarksetup{startatroot}%
  \pdfbookmark[0]{Part #1. #2}{part:#1}%
  \markboth{Part #1. #2}{Part #1. #2}%
  \begin{center}\large\bfseries Part #1.\quad #2\end{center}\medskip}

\let\pa=\partial

\def\ot{\omega^\theta}

\def\dive{\mathop{\rm div}\nolimits}

\newcommand{\dd}{\,\mathrm d}
\newcommand{\R}{\mathbb R}
\newcommand{\cH}{\mathcal H}
\newcommand{\TV}{\operatorname{TV}}
\newcommand{\pair}[2]{\left\langle #1,#2\right\rangle}
\newcommand{\dx}{\dd x}
\newcommand{\dt}{\dd t}
\newcommand{\dr}{\dd r}
\newcommand{\dz}{\dd z}
\newcommand{\drho}{\dd\rho}
\newtheorem{theorem}{Theorem}[section]
\newtheorem{lemma}[theorem]{Lemma}
\newtheorem{prop}[theorem]{Proposition}
\theoremstyle{remark}\newtheorem{remark}[theorem]{Remark}
\numberwithin{equation}{section}
\allowdisplaybreaks[2]
\bookmarksetup{depth=3}
\makeatletter
\newcommand{\statementbookmark}[2]{%
  \ifnum\value{section}<3
    \bookmark[level=2,dest=\@currentHref]{#1 \thetheorem. #2}%
  \else\ifnum\value{section}>8
    \bookmark[level=2,dest=\@currentHref]{#1 \thetheorem. #2}%
  \else
    \bookmark[level=3,dest=\@currentHref]{#1 \thetheorem. #2}%
  \fi\fi}
\makeatother
\newcommand{\dlog}[1]{\,\frac{\mathrm d #1}{#1}}
\newcommand{\ur}{\left(\frac{u^r}{r}\right)}
\newcommand{\pot}[1]{\big(\partial_z\Delta_5^{-1}#1\big)}
\newcommand{\nse}[1]{\left(\partial_t+b\cdot\nabla-\Delta-\frac2r\partial_r\right)#1}

\begin{document}

\title[A quarter-logarithmic criterion for axisymmetric flow]{A quarter-logarithmic circulation criterion for the axisymmetric Navier--Stokes equations}

\author[X. Li]{Xingyu Li}
\address[X. Li]{Universit\`{a} degli Studi di Trieste, Dipartimento di Matematica, Informatica e Geoscienze, Italy.}
\email{xingyuli92@gmail.com}

\author[Y. Liu]{Yanlin Liu}
\address[Y. Liu]{School of Mathematical Sciences,
Laboratory of Mathematics and Complex Systems,
MOE, Beijing Normal University, 100875 Beijing, China.}
\email{liuyanlin@bnu.edu.cn}

\author[P. Zhang]{Ping Zhang}
\address[P. Zhang]{State Key Laboratory of Mathematical Sciences,
Academy of Mathematics \& Systems Science,
The Chinese Academy of Sciences, Beijing, 100190, China,
and School of Mathematical Sciences,
University of Chinese Academy of Sciences, Beijing 100049, China.}
\email{zp@amss.ac.cn}

\date{\today}

\begin{abstract}
Let $u$ be the maximal strong solution of the axisymmetric Navier--Stokes equations in $\R^3$ with divergence-free initial data $u_0\in H^2(\R^3)$ and $ru_0^\theta\in L^\infty$. We prove global regularity if for some $0<r_0<1$ and $0\le A<\infty$, the circulation $\Gamma=ru^\theta$ satisfies
$$
 |\Gamma(t,r,z)|\le A\left(\log\frac1r\right)^{-\gamma},
 \quad\forall\ 0<r<r_0,
$$
uniformly in $z$ and in time near the maximal time of existence, with $A<\infty$ and $\gamma>\frac{1}{4}$. At $\gamma=\frac{1}{4}$ it suffices that $A$ be smaller than an absolute constant. We give two proofs. The first uses
one-dimensional variational problems for $\Gamma$ and $\ot/r$. The second uses a convex functional of
wavelet coefficients taken in the axial variable.
\end{abstract}
\maketitle
\markboth{Axisymmetric Navier--Stokes equations}{A quarter-logarithmic circulation criterion}

\section{Introduction}\label{intro}
The Navier--Stokes equations describe the motion of a viscous incompressible fluid. With the viscosity normalized to one, the Cauchy problem in $\R^3$ reads
\begin{equation}\label{ns}
 \left\{\begin{aligned}
 &\pa_t u+(u\cdot\nabla)u-\Delta u+\nabla P=0,
       \qquad (t,x)\in(0,\infty)\times\R^3,\\
 &\dive u=0,\\
 &u|_{t=0}=u_0,
 \end{aligned}\right.
\end{equation}
where $u=(u^1,u^2,u^3)$ stands for the velocity field and $P$
the scalar pressure of the fluid, which guarantees the
divergence-free condition of $u$.

The systematic study of \eqref{ns} goes back to Leray's 1933 paper \cite{Leray33}.
Global regularity in three dimensions remains open for general smooth data.
It is known for data that are small in suitable norms and for certain classes of large data with special structure.

We consider axisymmetric solutions of the form
$$u(t,x)=u^r(t,r,z)e_r+u^\theta(t,r,z)e_\theta+u^z(t,r,z)e_z,$$
where $(r,\theta,z)$ denotes the cylindrical coordinates in $\R^3$
so that $x=(r\cos\theta,r\sin\theta,z)$,  and
$$e_r=(\cos\theta,\sin\theta,0),\ e_\theta=(-\sin\theta,\cos\theta,0),\ e_z=(0,0,1),\ r=\sqrt{x_1^2+x_2^2}.$$
For $r>0$, system \eqref{ns} becomes
\begin{equation}\label{cylindrical}
 \left\{\begin{aligned}
 &\pa_t u^r+(u^r\pa_r+u^z\pa_z)u^r
 -\left(\pa_r^2+\frac1r\pa_r+\pa_z^2-\frac1{r^2}\right)u^r
 -\frac{(u^\theta)^2}{r}+\pa_r P=0,\\
 &\pa_t u^\theta+(u^r\pa_r+u^z\pa_z)u^\theta
 -\left(\pa_r^2+\frac1r\pa_r+\pa_z^2-\frac1{r^2}\right)u^\theta
 +\frac{u^r u^\theta}{r}=0,\\
 &\pa_t u^z+(u^r\pa_r+u^z\pa_z)u^z
 -\left(\pa_r^2+\frac1r\pa_r+\pa_z^2\right)u^z+\pa_z P=0,\\
 &\pa_r u^r+\frac{u^r}{r}+\pa_z u^z=0,\\
 &u|_{t=0}=u_0.
 \end{aligned}\right.
\end{equation}

We write
\begin{equation}\label{quot}
 \begin{gathered}
 \omega=\nabla\times u,\qquad b=u^r e_r+u^z e_z,\\
 \Gamma=ru^\theta,\qquad
 J=\frac{\omega^r}{r}=-\frac{\partial_z\Gamma}{r^2},\qquad
 \Omega=\frac{\omega^\theta}{r}=\frac{\partial_z u^r-\partial_r u^z}{r}.
 \end{gathered}
\end{equation}
For a scalar function $f=f(r,z)$ independent of $\theta$,
$$
 \nabla f=e_r\partial_r f+e_z\partial_z f,\quad
 b\cdot\nabla f=u^r\partial_r f+u^z\partial_z f,\quad
 \Delta f=\partial_r^2 f+\frac1r\partial_r f+\partial_z^2 f.
$$
The equations for $\Gamma$, $J$ and $\Omega$ take the form
\begin{equation}\label{circeq}
\left(\partial_t+b\cdot\nabla-\Delta
+\frac2r\partial_r\right)\Gamma=0,
\end{equation}
\begin{equation}\label{eqJ}
\nse{J}=\operatorname{div}\mathbf G,
 \quad
 \mathbf G=\frac{\Gamma}{r}\left[\partial_z\ur e_r-\partial_r\ur e_z\right],
\end{equation}
and
\begin{equation}\label{introOmega}
\nse{\Omega}=\frac{\partial_z(\Gamma^2)}{r^4}.
\end{equation}

\subsection*{Notation}
The constant $C>0$ may change from line to line. Constants denoted by $C_0$ may also depend on the initial norms, $t_0$, $u(t_0)$ and, when finite, the maximal existence time $T$ of Theorem~\ref{main}. For $X,Y\ge0$ we write $X\sim Y$ if $C^{-1}Y\le X\le CY$. We denote the indicator of $E$ by $\mathbf1_E$ and set $x_+=\max\{x,0\}$.

We suppress the angular factor $2\pi$ in spatial integrals of axisymmetric functions. Unless a domain or measure is specified, we use
$$
 \dx=r\dr\dz,\qquad
 \|f\|_{L^p}=\|f\|_{L^p(\dx)},\qquad
 \|f(r)\|_{L^p_z}=\|f(r,\cdot)\|_{L^p(\R_z)},\qquad 1\le p\le\infty .
$$

\subsection*{Background and the pointwise criterion}
The maximum principle for \eqref{circeq} gives
\begin{equation}\label{maximum}
 \|\Gamma(t)\|_{L^\infty}\le\|\Gamma_0\|_{L^\infty}.
\end{equation}
The $L^\infty$ norm of the circulation is invariant
under the Navier--Stokes scaling
$$u_\lambda(t,x)=\lambda u(\lambda^2t,\lambda x),\quad
 P_\lambda(t,x)=\lambda^2P(\lambda^2t,\lambda x),\quad
 \Gamma_\lambda(t,r,z)=\Gamma(\lambda^2t,\lambda r,\lambda z),
 \quad \lambda>0.$$

In particular, if $u_0^\theta=0$, then $u^\theta=0$ for all times of existence. In this case Ladyzhenskaya \cite{Lady} and, independently, Ukhovskii and Yudovich \cite{UY} established global existence and uniqueness of regular solutions. Leonardi, M\'alek, Ne\v cas and Pokorn\'y \cite{LMNP} later gave a simpler proof.

A key feature of the case without swirl is that \eqref{introOmega} reduces to
\begin{equation}\label{otr}
\pa_t\Omega
 +(u^r\pa_r+u^z\pa_z)\Omega
 -\left(\Delta+\frac2r\pa_r\right)\Omega=0.
\end{equation}
Between positive times the $L^p$ norm of $\Omega$ is nonincreasing whenever finite, for $1\le p\le\infty$.

When $u_0^\theta$ is nonzero, the source in \eqref{introOmega} prevents us from applying the same argument.
One approach treats the swirl as a perturbation of a flow without swirl.
Several global existence results assume smallness of the initial swirl in a suitable norm,
with a threshold that may depend on other components of the data.
See, for example, \cite{CFZ,LZ,Liu,LiuZ,Wei,ZZ}.

Another approach imposes conditions on the solution itself. In view of \eqref{maximum}, it is natural to ask how much additional decay of $\Gamma$ near the symmetry axis suffices to ensure global regularity. In particular, one may consider pointwise bounds of the form
$$
 |\Gamma(t,r,z)|\le A\left(\log\frac1r\right)^{-\gamma}
$$
uniformly in $z$ and in time near the maximal time of existence.
Q.~S.~Zhang \cite[Theorem~1.1 and Remark~1.1]{QZ} gave a critical integral condition which includes $\gamma>2$.
Lei and Zhang \cite[Corollary~1.3]{LZ} reached $\gamma=2$.
Wei \cite{Wei} related the permissible size of $\Gamma$ on a cylinder to dimensionless quantities of the data and obtained $\gamma=\frac{3}{2}$.
Palasek \cite[Theorem~1.1]{Pal} obtained $\gamma=\frac{5}{4}$ using an axial trace estimate for $u^r/r$.
For a related trace estimate see Zhou \cite[Lemma~3]{Zhou}.
The size of $A$ matters at the endpoint. Wei's logarithmic corollary takes $A=1$, and Palasek's theorem takes a sufficiently small absolute $A$.
Shrinking the cylinder then allows any finite $A$ at a strictly larger exponent. See also \cite{CL,CSYT,CSTY,CFZ} for other kinds of regularity criteria.

\begin{theorem}\label{main}
\statementbookmark{Theorem}{The circulation criterion}
Let $u_0\in H^2(\R^3)$ be axisymmetric and divergence free, with $\Gamma_0\in L^\infty(\R^3)$. Denote by $T\in(0,\infty]$ the maximal existence time of the unique strong solution
$$
 u\in C([0,T);H^2(\R^3))\cap L^2_{\mathrm{loc}}([0,T);H^3(\R^3))
$$
of \eqref{ns}. Suppose that for some $t_0\in(0,T)$, $0<r_0<1$ and $0\le A<\infty$,
\begin{equation}\label{criterion}
 |\Gamma(t,r,z)|\le A\left(\log\frac1r\right)^{-\gamma}
 \quad (t_0\le t<T,\quad 0<r<r_0,\quad z\in\R).
\end{equation}
If $\gamma>\frac{1}{4}$, then $T=\infty$. There exists an absolute constant $\kappa>0$ such that the same conclusion holds for $\gamma=\frac{1}{4}$ and $A\le\kappa$.
\end{theorem}

\begin{remark}[Size of the cylinder]\label{rm:sequence}
For the constant $\kappa$ in Theorem~\ref{main}, both proofs require only that
\begin{equation}\label{smalldata}
 \sup_{\substack{t_0\le t<T\\0<r\le e^{-N},\ z\in\R}}|\Gamma(t,r,z)|
 \le \alpha(N),\qquad \alpha(N)=\kappa N^{-\frac{1}{4}}
\end{equation}
hold along an unbounded sequence of positive integers $N$. Indeed \eqref{criterion} implies \eqref{smalldata} whenever
$$
 e^{-N}<r_0,\qquad A N^{\frac{1}{4}-\gamma}\le\kappa .
$$
In particular, the coefficient is unrestricted when $\gamma>\frac{1}{4}$. At $\gamma=\frac{1}{4}$ shrinking the cylinder alone gives no gain in the coefficient. A useful consequence is that it suffices to have
$$
 \liminf_{\sigma\downarrow0}\left(\log\frac1\sigma\right)^{\frac{1}{4}}
   \sup_{\substack{t_0\le t<T\\0<r\le\sigma,\ z\in\R}}|\Gamma(t,r,z)|<\kappa .
$$
\end{remark}

\subsection*{Main ideas of the proofs}
Fix an integer $N$ satisfying \eqref{smalldata}. To see where two powers of $N$ are lost, test \eqref{eqJ} and \eqref{introOmega} with $J$ and $\Omega$, respectively. Integration by parts gives the source terms
$$
 \int\frac{\Gamma}{r}
 \left(\partial_r\ur\partial_z J-\partial_z\ur\partial_r J\right)\dx,
 \qquad -2\int\Gamma J\Omega\,\frac{\dx}{r^2}.
$$
On $e^{-3N}<r<e^{-N}$, Cauchy--Schwarz bounds the first term by $\|\nabla J\|_{L^2}$ times the square root of the integral below. Palasek \cite[Lemma~3.2]{Pal} estimates the axial derivative. Lemma~\ref{wl1.1} below treats the axial and radial derivatives together and gives
\begin{equation}\label{introtrace}
 \begin{aligned}
 \int_{e^{-3N}}^{e^{-N}}\!\!
 \left\|\Gamma\nabla\ur(r,\cdot)\right\|_{L^2_z}^2\frac{\dr}r
 &\le 2N\alpha(N)^2\sup_{r>0}\left\|\nabla\ur(r,\cdot)\right\|_{L^2_z}^2\\
 &\le CN\alpha(N)^2\|\partial_z\Omega\|_{L^2}^2 .
 \end{aligned}
\end{equation}
For the second integral, Cauchy--Schwarz along a radius gives, for $f=J,\Omega$,
\begin{gather*}
 \|f(r,\cdot)\|_{L^2_z}^2
 \le 2\|f(e^{-N},\cdot)\|_{L^2_z}^2+
 2\log\frac{e^{-N}}r\int_r^{e^{-N}}\!\!\|\partial_\sigma f(\sigma,\cdot)\|_{L^2_z}^2\sigma\dd\sigma,\\
 \int_{e^{-3N}}^{e^{-N}}\|f(r,\cdot)\|_{L^2_z}^2\frac{\dr}r
 \le 4N\|f(e^{-N},\cdot)\|_{L^2_z}^2+4N^2\|\partial_r f\|_{L^2}^2 .
\end{gather*}
Consequently
$$
 \left|\int_{e^{-3N}<r<e^{-N}}\Gamma J\Omega\,\frac{\dx}{r^2}\right|
 \le 4\alpha(N)\prod_{f=J,\Omega}
 \left(\sqrt N\,\|f(e^{-N},\cdot)\|_{L^2_z}+N\|\partial_r f\|_{L^2}\right).
$$
The product of the two derivative terms costs $\alpha(N)N^2$.
The two coefficients enter through their product. Indeed, if the two dissipation terms are $X^2,Y^2$ and the corresponding source bounds are $a_1XY,a_2XY$ with $a_1,a_2>0$, weighting the second inequality by $a_1/a_2$ gives
$$
 2a_1XY\le\sqrt{a_1a_2}\left(X^2+\frac{a_1}{a_2}Y^2\right).
$$
For $e^{-N}<r_0$, \eqref{criterion} gives $|\Gamma|\le A N^{-\gamma}$ on the annulus in \eqref{introtrace}. The table compares the powers of $N$ in the two source coefficients, with this bound for the circulation. It omits numerical constants and boundary terms. The last row gives the scaling before balancing the two equations. The product determines the smallness condition used below.
$$
\begin{array}{lccc}
 \toprule
 & J\text{ equation} & \Omega\text{ equation} & \text{Product}\\
 \midrule
 \text{Wei \cite{Wei}}& A N^{1-\gamma} & A N^{2-\gamma} & A^2N^{3-2\gamma}\\
 \text{Palasek \cite{Pal}}& A N^{\frac{1}{2}-\gamma} & A N^{2-\gamma} & A^2N^{\frac{5}{2}-2\gamma}\\
 \text{Theorem~\ref{main}}& A N^{\frac{1}{2}-\gamma} & A N^{-\gamma} & A^2N^{\frac{1}{2}-2\gamma}\\
 \bottomrule
\end{array}
$$
In the last row the gain of $N^2$ in the $\Omega$ equation comes from the choice of test function. It is obtained after integration in time and estimation of the transport terms. The last product equals $(A N^{\frac{1}{4}-\gamma})^2$. In the proofs we use only \eqref{smalldata} at a chosen $N$. The quantities to be made small are $\alpha(N)^2\sqrt N=\kappa^2$ in Part~I, after fixing the width parameter $K$ described below, and $\alpha(N)N^{\frac{1}{4}}=\kappa$ in Part~II. Neither proof requires the stronger bound $\alpha(n)$ on each smaller cylinder $r\le e^{-n}$, $n>N$.

The starting identities for both arguments are
\begin{equation}\label{primitive}
 r^2J=-\partial_z\Gamma,\qquad
 r^2\Gamma J=-\partial_z\!\left(\frac{\Gamma^2}{2}\right).
\end{equation}
In the cylinder of \eqref{smalldata}, integration over any axial interval gives
$$
 \left|r^2\int_{z_1}^{z_2}J\dz\right|\le 2\alpha(N),\qquad
 \left|r^2\int_{z_1}^{z_2}\Gamma J\dz\right|\le\frac{\alpha(N)^2}{2}.
$$
The same factor $r^2$ occurs in transport. Under the linear divergence-free drift $u^r=\beta(t)r$, $u^z=-2\beta(t)z$, an axial interval of length $s$ at radius $r$ moves to one of length $s/\lambda^2$ at radius $\lambda r$, where $\lambda$ is the radial stretch factor. Thus $r^2s$ is unchanged. Section~\ref{relation} proves the corresponding identities for the two tests.

\medskip\noindent\textbf{Part I. Approximation on each axial line.}\enspace
Fix $t,r$ with $r>0$. The bound on the integral of $\Gamma J$ suggests testing the $\Omega$ equation with a function of controlled axial variation. For $a>0$, let $g=\mathcal P_a\Omega$ be the unique function in $L^2_z$ satisfying
$$
 \frac12\|\Omega-g\|_{L^2_z}^2+\frac a{r^2}\TV_z(g)
 \le \frac12\|\Omega-h\|_{L^2_z}^2+\frac a{r^2}\TV_z(h)
 \qquad(h\in L^2_z).
$$
Here $\TV_z$ is total variation on the line, defined before \eqref{prox}. For $g\in H^1(\R_z)$ it equals $\int_\R|\partial_z g|\dz$. Lemma~\ref{line} gives a function $w$ satisfying
$$
 r^2(\Omega-\mathcal P_a\Omega)=\partial_z w,\qquad |w|\le a .
$$
Hence on every axial interval we have
$$
 \left|r^2\int_{z_1}^{z_2}(\Omega-\mathcal P_a\Omega)\dz\right|\le2a .
$$

To choose $a$, we use the cutoff $0\le\zeta_L\le1$ of Section~\ref{sec:obstacles} and set
$$
 \Gamma_L=\zeta_L\Gamma,\qquad J_L=-\frac{\partial_z\Gamma_L}{r^2}.
$$
For each $s\ge0$, we minimize $\frac12\int_\R|\partial_z h|^2\dz$ over functions $h$ between the two bounds defined just before \eqref{obst}. We take the pointwise least minimizer $H$. By \eqref{jcon}, for $r\le e^{-N}$ we have
$$
 |H-\Gamma_L|\le 2\alpha(N)e^{-s},\qquad
 |\Gamma_L^2-H^2|\le 8\alpha(N)^2e^{-s}.
$$
The second inequality follows from $|\Gamma_L|\le\alpha(N)$ and $|H|\le3\alpha(N)$. Integration by parts gives
$$
 \begin{aligned}
 \int_\R\Gamma_LJ_L\,\mathcal P_a\Omega\dz
 &=-\frac1{r^2}\int_\R H\partial_z H\,\mathcal P_a\Omega\dz\\
 &\quad+\frac1{2r^2}\int_\R(\Gamma_L^2-H^2)
                     \partial_z(\mathcal P_a\Omega)\dz .
 \end{aligned}
$$
With $a=2K\alpha(N)^2e^{-s}$ and $K>1$, the last term is bounded in absolute value by
$$
 \frac2K\,\frac a{r^2}\TV_z(\mathcal P_a\Omega).
$$
We take $\delta=\frac{1}{1000}$ and integrate against $e^{-\delta s}\left(\frac{\dr}{r}\right)\dt\dd s$. By \eqref{ktv}, this contribution is bounded
by $\frac{C}{K}$ times the projected energy in \eqref{vel:levels}. We take $K$
large to absorb it. To bound the integral involving $\partial_z H$, we use the derivative estimates of Section~\ref{sec:obstacles} and compare projections at different widths in Section~\ref{sec:velocity-obstacle}.

\medskip\noindent\textbf{Part II. Axial derivatives and wavelet lengths.}\enspace
In the second proof $s>0$ denotes a length. For the smooth, rapidly decreasing kernel $k_1$ chosen in Section~\ref{wavebegin}, write
$$
 k_s(y)=\frac1s k_1\left(\frac ys\right),\qquad
 W_s f(z)=\int_\R k_s(y)f(z-y)\dd y .
$$
Here $*$ denotes convolution in $z$. For $0<r\le e^{-N}$, \eqref{primitive} gives
$$
 \begin{gathered}
 r^2s\,W_sJ=-s(\partial_z k_s)*\Gamma,\qquad
 r^2s\,W_s(\Gamma J)=-\frac s2(\partial_z k_s)*\Gamma^2,\\
 r^2s\,\|W_s J\|_{L^\infty_z}\le C\alpha(N),\qquad
 r^2s\,\|W_s(\Gamma J)\|_{L^\infty_z}\le C\alpha(N)^2 .
 \end{gathered}
$$
Here $s\|\partial_z k_s\|_{L^1_z}=\|\partial_z k_1\|_{L^1_z}$. We pair $J$ with $N^{\frac{1}{4}}\Omega$ to balance the two source coefficients. Since $\int_0^\infty\frac{\dd s}{s}=\infty$, the uniform bounds above do not suffice to sum over all lengths. The convex functional of Section~\ref{wavebegin} weights each length according to the size of the local wavelet coefficients. It controls both the source and transport terms, as shown in Sections~\ref{sec:sources} and~\ref{wavetransport}.

\subsection*{Organization of the paper}
Section~\ref{common} gives the elliptic and trace estimates, the continuation criterion
and the radial slice bounds used in both proofs.
Part~I (Sections~\ref{firstinterval}--\ref{sec:velocity-obstacle}) proves Theorem~\ref{main} under \eqref{smalldata} using axial projections and obstacles for the circulation.
Part~II (Sections~\ref{wavebegin}--\ref{wavetransport}) gives a second proof under the same pointwise hypothesis using axial wavelets and an entropy estimate.
Either part can be read directly after Section~\ref{common}. In Part~I the first crossing includes the integrated dissipation in \eqref{record}. In Part~II it involves only the instantaneous energy in \eqref{w1.23}. In both proofs a uniform $L^2$ bound on $\Omega$ suffices for continuation. The two parts use independent notation for the auxiliary quantities.
Section~\ref{relation} compares the two tests under linear strain and estimates the projection residual in terms of axial wavelet coefficients.

\clearpage
\section{Some technical lemmas}\label{common}

\medskip\noindent\textbf{Recovery of the radial velocity.}
To recover $u^r/r$ from $\Omega$, write $r=|x'|$ with $x'\in\R^4$.
With $\Delta_5$ denoting the Laplacian in $\R^4\times\R$, we have
\begin{equation}\label{equrr}
 \Delta_5=\partial_r^2+\frac3r\partial_r+\partial_z^2
         =\Delta+\frac2r\partial_r,\qquad
 \Delta_5\ur=\partial_z\Omega.
\end{equation}

The second identity follows from $\Delta u=-\nabla\times\omega$, since
$$
 r\Delta_5\ur=(\Delta-r^{-2})u^r=\partial_z\omega^\theta=r\partial_z\Omega .
$$
On smooth compactly supported data, $\Delta_5^{-1}$ denotes convolution in $\R^5$ with the fundamental solution of $\Delta_5$ vanishing at infinity. The bulk norms below use the three-dimensional measure $\dx$ and traces use $\dz$.
\begin{lemma}[Elliptic estimates and axial trace]\label{wl1.1}
\statementbookmark{Lemma}{Elliptic estimates and axial trace}
One has $u^r/r=\partial_z\Delta_5^{-1}\Omega$. For $f,\partial_z f\in L^2(\dx)$,
\begin{equation}\label{ell}
 \begin{gathered}
 \|\pot{f}\|_{L^6}+\|\nabla\pot{f}\|_{L^2}\le C\|f\|_{L^2},\\
 \|\nabla^2\pot{f}\|_{L^2}+
 \left\|\frac{\partial_r\pot{f}}r\right\|_{L^2}+\|\nabla\pot{f}\|_{L^6}
 \le C\|\partial_z f\|_{L^2},\\
 \sup_{r\ge0}\|\nabla\pot{f}(r,\cdot)\|_{L^2_z}
 \le C\|\partial_z f\|_{L^2} .
 \end{gathered}
\end{equation}
We define $\partial_z\Delta_5^{-1} f$ by completion from smooth, compactly supported inputs.
When $rf\in L^2$, its gradient agrees with the one obtained by Fourier transformation in $\R^5$.
\end{lemma}
\begin{proof}
We derive inequalities for smooth axisymmetric functions $h=h(r,z)$ with sufficient decay. Integration in the physical measure yields
\begin{align}
 \int h\left(\Delta+\frac2r\partial_r\right)h\dx
 &=-\|\nabla h\|_{L^2}^2+2\int h\partial_r h\dr\dz
 =-\|\nabla h\|_{L^2}^2-\|h(0,\cdot)\|_{L^2_z}^2,\label{w1.16}\\
 \int\Delta h\,\frac{\partial_r h}r\dx
 &=\int\left(\partial_r^2 h\partial_r h+\frac{|\partial_r h|^2}r
       -\partial_z h\partial_r\partial_z h\right)\dr\dz\notag\\
 &=\left\|\frac{\partial_r h}r\right\|_{L^2}^2+
          \frac12\|\partial_z h(0,\cdot)\|_{L^2_z}^2 .\notag
\end{align}
Here $\partial_r h(0,z)=0$. Consequently, if $\Delta_5 h=\partial_z f$, testing with $h$ and $\Delta h$ gives
\begin{gather*}
 \|\nabla h\|_{L^2}^2+\|h(0,\cdot)\|_{L^2_z}^2
 =\int\partial_z h\, f\dx\le\|\nabla h\|_{L^2}\|f\|_{L^2},\\
 \|\Delta h\|_{L^2}^2+2\left\|\frac{\partial_r h}r\right\|_{L^2}^2
 +\|\partial_z h(0,\cdot)\|_{L^2_z}^2
 \le\|\Delta h\|_{L^2}\|\partial_z f\|_{L^2} .
\end{gather*}
The first two lines of \eqref{ell} now follow from $\|\nabla^2h\|_{L^2}=\|\Delta h\|_{L^2}$ and the Sobolev inequality in $\R^3$.
For the trace, integrate from $r$ to infinity and integrate by parts in $z$ to obtain
\begin{align*}
 \|\nabla h(r,\cdot)\|_{L^2_z}^2
 &=-2\int_r^\infty\!\int_\R
    \partial_\sigma h\,(\partial_\sigma^2h-\partial_z^2h)\dz\dd\sigma\\
 &\le C\left\|\frac{\partial_r h}r\right\|_{L^2}\|\nabla^2h\|_{L^2}.
\end{align*}
Apply these estimates first to $h=\partial_z\Delta_5^{-1}f$ for smooth compactly supported axisymmetric $f$, for which the Newton potential has the required decay. Cutoff and mollification give the general case by density in $\|f\|_{L^2}+\|\partial_z f\|_{L^2}$, including $\|rf\|_{L^2}$ when finite. The last inequality of \eqref{ell}, applied to differences of approximants, gives convergence of the gradient slices in $L^2_z$ uniformly for $r\ge0$. When $rf\in L^2$, the two gradient limits agree by Plancherel's theorem, since
$$
 \|\nabla\partial_z\Delta_5^{-1} f\|_{L^2(\R^5)}
 \le\|f\|_{L^2(\R^5)}=|\mathbb S^3|^{\frac{1}{2}}\|rf\|_{L^2}.
$$
At positive times $u^r/r$ and $\Omega$ are smooth and even across the axis, so \eqref{equrr} holds throughout $\R^5$. Both belong to $L^2(\R^5)$ since $u^r,r\Omega\in L^2(\dx)$. Fourier transformation of \eqref{equrr} therefore identifies the gradients of $u^r/r$ and $\partial_z\Delta_5^{-1}\Omega$. The two functions agree since both belong to $L^6(\dx)$.
\end{proof}

\begin{lemma}[See \cite{CFZ}]\label{continue}
\statementbookmark{Lemma}{Continuation from the azimuthal vorticity}
Suppose that $T<\infty$. If
$$
 \sup_{t_0\le t<T}\|\Omega(t)\|_{L^2}<\infty ,
$$
then the strong solution extends beyond $T$.
\end{lemma}

\begin{lemma}[The core and the radial slices]\label{radial}
\statementbookmark{Lemma}{The core and the radial slices}
Fix $t\in[t_0,T)$ and let $f$ be any scalar function with $\partial_r f,rf\in L^2$. Take its locally continuous representative in $r>0$ with values in $L^2_z$. For $0<r\le h$ one has
\begin{equation}\label{w1.27}
 \|f(r)\|_{L^2_z}\le C\sqrt{1+\log\left(\frac{h}{r}\right)}
     \left(\|\partial_r f\|_{L^2}+h^{-2}\|rf\|_{L^2}\right).
\end{equation}
If $N\ge1$ and $\|J(t)\|_{L^2}\le e^{\frac{5N}{2}}$, then for every $R>0$,
\begin{align}
 \int_0^R\|\Gamma(t,r,\cdot)\|_{L^\infty_z}^2\frac{\dr}r
 &\le 2R\|u(t)\|_{L^2}\|J(t)\|_{L^2}\le C_0R e^{\frac{5N}{2}}.\label{core-g}
\end{align}
In particular, $R=2e^{-3N}$ gives $R e^{\frac{5N}{2}}=2e^{-\frac{N}{2}}$.
Even with a logarithmic weight we have, for $i=1,2$,
\begin{equation}\label{w1.29}
 \int_0^{2e^{-3N}}\|\Gamma(t,r,\cdot)\|_{L^\infty_z}^i
          (1+|\log r|)\frac{\dr}r
 \le C_0N e^{-\frac{iN}{4}}.
\end{equation}
\end{lemma}

\begin{proof}
Averaging on $[h,2h]$ gives some $s$ in this interval with $\|f(s)\|_{L^2_z}\le Ch^{-2}\|rf\|_{L^2}$. Integrating $\partial_r f$ from $r$ to $s$ and applying Cauchy--Schwarz gives
$$
 \|f(r)\|_{L^2_z}\le Ch^{-2}\|rf\|_{L^2}
      +\sqrt{\log\left(\frac{s}{r}\right)}\,\|\partial_r f\|_{L^2}.
$$
This gives \eqref{w1.27}. At every $r>0$, one-dimensional integration in $z$ gives
$$
 \|\Gamma(t,r,\cdot)\|_{L^\infty_z}^2
 \le2\|\Gamma(r)\|_{L^2_z}\|\partial_z\Gamma(r)\|_{L^2_z}
 =2r^3\|u^\theta(r)\|_{L^2_z}\|J(r)\|_{L^2_z}.
$$
Integrate in $\frac{\dr}{r}$ and use $r^2\le Rr$ for $0<r<R$, followed by Cauchy--Schwarz in $r\dr$.
Since $\|u(t)\|_{L^2}\le\|u_0\|_{L^2}$, this proves \eqref{core-g}. For $j\ge0$, restrict to
$2^{-j}e^{-3N}<r<2^{1-j}e^{-3N}$. The measure in $\frac{\dr}{r}$ is $\log 2$, and the integral of $\|\Gamma(r)\|_{L^\infty_z}^2$ is bounded by $C_0 2^{-j}e^{-\frac{N}{2}}$. H\"older's inequality now gives the bound
$$
 C_0e^{-\frac{iN}{4}}\sum_{j\ge0}(1+N+j)2^{-\frac{ij}{2}}\le C_0 N e^{-\frac{iN}{4}}.
$$
This proves \eqref{w1.29}.
\end{proof}

\proofpart{I}{Axial projections and constraints on the circulation}

\section{Projection of the azimuthal vorticity}\label{firstinterval}
We prove Theorem~\ref{main} by contradiction. Suppose that $T<\infty$.
For $f\in\{J,\Omega\}$ and $t_0\le t<T$, put
$$
 E(f;t)=\sup_{t_0\le s\le t}\|f(s)\|_{L^2}^2+
       \int_{t_0}^t\left(\|\nabla f(s)\|_{L^2}^2+\|f(s,0,\cdot)\|_{L^2_z}^2\right)\dd s .
$$
By the regularity and slice continuity of $f$, $E(f;t)$ is continuous on $[t_0,T)$. Since $T$ is maximal, Lemma~\ref{continue} implies $\sup_{t_0\le t<T}\|\Omega(t)\|_{L^2}=\infty$, and hence
$$
 \lim_{t\uparrow T}\big(E(J;t)+E(\Omega;t)\big)=\infty .
$$
For each sufficiently large integer $N$ satisfying \eqref{smalldata},
let $t_N$ be the first time at which
\begin{equation}\label{record}
 E(J;t_N)+E(\Omega;t_N)=e^{5N},\qquad I=[t_0,t_N].
\end{equation}
In exponential error bounds $N^C$ denotes a fixed polynomial factor. Throughout Part~I, $\cH$ denotes a nonnegative error, allowed to vary
from line to line, such that
$$
 0\le\cH\le C_0 N^C e^{4.8N}=o(e^{5N}).
$$
We can absorb any fixed polynomial factor into this bound. In particular,
$\alpha(N)^{-1}\le N$ for large $N$ once $\kappa$ in \eqref{smalldata} is fixed.

\begin{lemma}[Estimates before projection]\label{before}
\statementbookmark{Lemma}{Estimates before projection}
For $f\in\{J,\Omega\}$ one has
\begin{gather}
 \int_I\|f\|_{L^2}^2\dt\le C_0e^{\frac{5N}{2}},\label{basic}\\
 \int_I\!\!\int_{e^{-3N}<r<e^{-N}} f^2\,\frac{\dx\dt}{r^2}
 \le C_0N^2 e^{5N} .\label{slice}
\end{gather}
If $g=g(t,r,z)$ satisfies
$\|g(t,r,\cdot)\|_{L^2_z}\le\|\Omega(t,r,\cdot)\|_{L^2_z}$ at each $t,r$, then
\begin{equation}\label{outside}
 \begin{gathered}
 \int_I\!\!\int_{r\notin(e^{-3N},e^{-N})}|\Gamma Jg|\,\frac{\dx\dt}{r^2}
 \le\cH,\\
 E(J;t_N)+\int_I\|\mathbf G\|_{L^2}^2\dt
 \le C\alpha(N)^2N\int_I\|\partial_z\Omega\|_{L^2}^2\dt+\cH .
 \end{gathered}
\end{equation}
\end{lemma}
\begin{proof}
Integrating by parts with finite cutoffs and bounding their errors by $L^2$ tails gives
$$
 \|f\|_{L^2}^2
 =\frac12\int f^2\partial_r(r^2)\dr\dz
 =-\int r f\partial_r f\dx\le\|rf\|_{L^2}\|\partial_r f\|_{L^2} .
$$
Since $r|f|\le|\omega|\le C|\nabla u|$ and
$2\int_I\|\nabla u\|_{L^2}^2\dt\le\|u_0\|_{L^2}^2$, we obtain
$$
 \int_I\|f\|_{L^2}^2\dt
 \le C\left(\int_I\|\nabla u\|_{L^2}^2\dt\right)^{\frac{1}{2}}
       \left(\int_I\|\partial_r f\|_{L^2}^2\dt\right)^{\frac{1}{2}}
 \le C_0 e^{\frac{5N}{2}}.
$$
For $0<r<1$, averaging over $1<s<2$ in the proof of \eqref{w1.27} gives
\begin{equation}\label{slicefull}
 \|f(r)\|_{L^2_z}^2\le C\|f\|_{L^2}^2+C(1+|\log r|)\|\partial_r f\|_{L^2}^2.
\end{equation}
This slice bound holds for any axisymmetric $H^1$ scalar, since the averaging argument uses
only $f$ and $\partial_r f$ in $L^2$.
Integrating in $\frac{\dr}{r}$ gives
$$
 \int_I\!\!\int_{e^{-3N}<r<e^{-N}} f^2\,\frac{\dx\dt}{r^2}
 \le CN\int_I\|f\|_{L^2}^2\dt+CN^2 E(f;t_N).
$$
For the contribution of $r<e^{-3N}$, \eqref{slicefull} and \eqref{w1.29} imply
\begin{align*}
 &\int_I\!\!\int_{r<e^{-3N}}|\Gamma Jg|\,\frac{\dx\dt}{r^2}\\
 &\quad\le\frac12\int_I\int_0^{e^{-3N}}\!\|\Gamma(r)\|_{L^\infty_z}
         \left(\|J(r)\|_{L^2_z}^2+\|\Omega(r)\|_{L^2_z}^2\right)\frac{\dr}r\dt\\
 &\quad\le C_0 N e^{-\frac{N}{4}}(e^{5N}+e^{\frac{5N}{2}})\le\cH .
\end{align*}
For $r>e^{-N}$ the bound is
$$
 \frac12 e^{2N}\|\Gamma_0\|_{L^\infty}
       \int_I(\|J\|_{L^2}^2+\|\Omega\|_{L^2}^2)\dt\le C_0 e^{4.5N}.
$$
For $\mathbf G$, use \eqref{ell}, \eqref{introtrace} and \eqref{core-g} to obtain
\begin{align*}
 \int_I\|\mathbf G\|_{L^2}^2\dt
 &\le C\big(N\alpha(N)^2+C_0 e^{-\frac{N}{2}}\big)\int_I\|\partial_z\Omega\|_{L^2}^2\dt\\
 &\quad+e^{2N}\|\Gamma_0\|_{L^\infty}^2\int_I\left\|\nabla\ur\right\|_{L^2}^2\dt\\
 &\le CN\alpha(N)^2\int_I\|\partial_z\Omega\|_{L^2}^2\dt+\cH .
\end{align*}
Testing \eqref{eqJ} with $J$ and using \eqref{w1.16} yields
\begin{align*}
 \frac12\frac{\dd}{\dd t}\|J\|_{L^2}^2+\|\nabla J\|_{L^2}^2+\|J(t,0,\cdot)\|_{L^2_z}^2
 &=-\int\mathbf G\cdot\nabla J\dx\\
 &\le\frac12\|\mathbf G\|_{L^2}^2+\frac12\|\nabla J\|_{L^2}^2 .
\end{align*}
Integration up to each time in $I$ proves \eqref{outside}.
\end{proof}

At fixed $t$ and $r>0$, all functions in the next construction depend
only on $z\in\R$. We write
$$
 \pair{f}{g}=\int_\R f(z)g(z)\dz,\qquad
 \TV_z(g)=
 \sup_{\substack{\phi\in C_c^\infty(\R)\\|\phi|\le1}}
        \int_\R g\,\partial_z\phi\dz .
$$
Thus $\TV_z(g)$ is the total mass of the variation measure
$|\partial_z g|$ if the distributional derivative is a finite measure,
and $+\infty$ otherwise. For $g\in H^1(\R_z)$ it equals
$\int_\R|\partial_z g|\dz$, possibly infinite.

Given $f\in L^2_z$ and $a>0$, we seek a function $g\in L^2_z$
satisfying
\begin{equation}\label{prox}
 \frac12\|f-g\|_{L^2_z}^2+\frac a{r^2}\TV_z(g)
 \le \frac12\|f-h\|_{L^2_z}^2+\frac a{r^2}\TV_z(h)
 \qquad\text{for every }h\in L^2_z .
\end{equation}
We write $\mathcal P_a f=g$ for this minimizer. The first term measures
the error in replacing $f$ by $g$, and the second penalizes axial
variation. This is the one-dimensional Rudin--Osher--Fatemi regularization.

To see the role of $a/r^2$, introduce the set
$$
 K_a=\big\{\xi\in L^2_z:\ \xi=\partial_z w
      \ \text{for some }w\in L^\infty_z\text{ with }|w|\le a\big\}.
$$
The next lemma shows that $r^2(f-\mathcal P_a f)\in K_a$. Thus the
same $a$ works at every radius in the following estimate,
$$
 w(z)-w(y)=r^2\int_y^z (f-\mathcal P_a f)(\sigma)\dd\sigma,
 \qquad |w(z)|\le a .
$$
Here and below we take the locally absolutely continuous representative of $w$.

\begin{lemma}[Contact and comparison of widths]\label{line}\label{sec:flatline}
\statementbookmark{Lemma}{Contact and comparison of widths}
Fix $r,a>0$ and $f\in L^2_z$. There is exactly one $g=\mathcal P_a f$
satisfying \eqref{prox}. The difference $v=f-g$ satisfies
$$
 r^2v\in K_a,\qquad
 \|r^2f-r^2v\|_{L^2_z}\le\|r^2f-\xi\|_{L^2_z}
                 \quad(\xi\in K_a).
$$
Thus $r^2v$ is the metric projection of $r^2f$ onto $K_a$.
If $f\in H^1(\R_z)$, then $g,v\in H^1(\R_z)$ and, for every $w$
with $\partial_z w=r^2v$ and $|w|\le a$,
\begin{equation}\label{contact}
 \begin{gathered}
 w\partial_z g=-a|\partial_z g|,\qquad
 v\partial_z g=(\partial_z v)(\partial_z g)=0\quad\text{a.e.},\\
 \mathcal V_a(f):=\pair{g}{v}
     =\frac a{r^2}\int_\R|\partial_z g|\dz .
 \end{gathered}
\end{equation}
For such $f$ and $\sigma>0$ we have
$$
 \mathcal P_a(\mathcal P_\sigma f)=\mathcal P_{a+\sigma}f.
$$
For $0<\sigma<a$,
\begin{equation}\label{nest}
 \begin{gathered}
 \pair{\mathcal P_a f}{\mathcal P_\sigma f-\mathcal P_a f}
   =\left(1-\frac{\sigma}{a}\right)\mathcal V_a(f),\\
 \|\mathcal P_\sigma f-\mathcal P_a f\|_{L^2_z}^2
 \le \|\mathcal P_\sigma f\|_{L^2_z}^2-\|\mathcal P_a f\|_{L^2_z}^2,
 \end{gathered}
\end{equation}
and the difference on the right satisfies
\begin{equation}\label{layer}
 \|\mathcal P_\sigma f\|_{L^2_z}^2-\|\mathcal P_a f\|_{L^2_z}^2
       =2\int_\sigma^a \mathcal V_s(f)\,\frac{\dd s}{s}.
\end{equation}
\end{lemma}

\begin{proof}
The set $K_a$ is convex and contains zero. It is closed since for any sequence $\partial_z w_n\to\xi$ in $L^2_z$ with $|w_n|\le a$, a weak-star limit $w$ of a subsequence in $L^\infty_z$ satisfies $|w|\le a$ and $\partial_z w=\xi$ in distributions.
For every $g\in L^2_z$ we have
\begin{equation}\label{flat:support}
 \sup_{\xi\in K_a}\pair{g}{\xi}=a\TV_z(g).
\end{equation}
Smooth compactly supported $w$ with $|w|\le a$ give the lower bound by the definition of total variation. Conversely, every $\partial_z w\in K_a$ can be approximated in $L^2_z$ by derivatives of such functions. Indeed, cut off $w$ by $\eta_L(z)=\eta\left(\frac{z}{L}\right)$ with $0\le\eta\le1$ smooth, compactly supported and equal to one near zero, then mollify with a nonnegative kernel. The $L^2_z$ error from differentiating the cutoff is bounded by $aL^{-\frac{1}{2}}\|\eta'\|_{L^2_z}$.

Let $r^2v$ be the metric projection of $r^2f$ onto $K_a$ and put $g=f-v$. The Hilbert space projection theorem and \eqref{flat:support} give
$$
 \pair{g}{\xi-r^2v}\le0\quad(\xi\in K_a),\qquad
 r^2\pair{g}{v}=a\TV_z(g).
$$
Since $a\TV_z(h)\ge r^2\pair{h}{v}$, expanding the square gives
$$
 \frac12\|f-h\|_{L^2_z}^2+\frac a{r^2}\TV_z(h)
 \ge\frac12\|f-g\|_{L^2_z}^2+\frac a{r^2}\TV_z(g)
    +\frac12\|h-g\|_{L^2_z}^2 .
$$
Thus $g$ is the unique minimizer in \eqref{prox}.

For two inputs $f_i$ at the same $r,a$, put $g_i=\mathcal P_a f_i$ and $v_i=f_i-g_i$. Adding the two projection inequalities gives $\pair{g_1-g_2}{v_1-v_2}\ge0$, hence
$$
 \|g_1-g_2\|_{L^2_z}^2+\|v_1-v_2\|_{L^2_z}^2\le\|f_1-f_2\|_{L^2_z}^2 .
$$
Both maps commute with axial translations, so difference quotients give $g,v\in H^1(\R_z)$ when $f\in H^1(\R_z)$.
Choose any $w$ such that $\partial_z w=r^2v$ and $|w|\le a$.
Integration by parts with the same cutoffs as in \eqref{flat:support} gives
$$
 0=a\|\partial_z g\|_{L^1_z}-r^2\pair{g}{v}
   =\int\big(a|\partial_z g|+w\partial_z g\big)\dz .
$$
The integrand is nonnegative. Where $\partial_z g\ne0$ we therefore
have $w=-a\operatorname{sgn}(\partial_z g)$. A Sobolev function has
zero derivative almost everywhere on each of its level sets. Thus,
up to null sets,
$$
 \{\partial_z g\ne0\}\subset\{|w|=a\}
 \subset\{\partial_z w=0\}=\{v=0\}\subset\{\partial_z v=0\}.
$$
This proves \eqref{contact}. In particular,
$\partial_z g=\partial_z f$ almost everywhere on $\{\partial_z g\ne0\}$.

We prove the semigroup identity on $\R$ by adding the two functions
in the contact relation. For the bounded interval version see
\cite[Proposition 10, p.~1290]{O}. Let $h=\mathcal P_\sigma f$ and
$g=\mathcal P_a h$. Choose
\begin{gather*}
 \partial_z w_\sigma=r^2(f-h),\qquad |w_\sigma|\le \sigma,\\
 \partial_z w_a=r^2(h-g),\qquad |w_a|\le a .
\end{gather*}
On $\{\partial_z g\ne0\}$ we have
$\partial_z g=\partial_z h=\partial_z f$ almost everywhere. Applying
\eqref{contact} to the two inputs $f$ and $h$ gives
\begin{gather*}
 (w_\sigma+w_a)\partial_z g=-(a+\sigma)|\partial_z g|,\\
 \partial_z(w_\sigma+w_a)=r^2(f-g),\qquad |w_\sigma+w_a|\le a+\sigma .
\end{gather*}
It follows that
$$
 \pair{g}{r^2(f-g)}=(a+\sigma)\TV_z(g)
            =\sup_{\xi\in K_{a+\sigma}}\pair{g}{\xi}.
$$
This is the projection inequality at width $a+\sigma$, so
$g=\mathcal P_{a+\sigma}f$.

If $0<\sigma<a$, keep $h=\mathcal P_\sigma f$ and now take
$g=\mathcal P_{a-\sigma}h=\mathcal P_a f$. Then
\begin{gather*}
 \pair{g}{h-g}=\frac{a-\sigma}{r^2}\|\partial_z g\|_{L^1_z}
            =\left(1-\frac{\sigma}{a}\right)\mathcal V_a(f)\ge0,\\
 \|h\|_{L^2_z}^2=\|g\|_{L^2_z}^2+2\pair{g}{h-g}+\|h-g\|_{L^2_z}^2 .
\end{gather*}
This proves \eqref{nest}.

Finally $\mathcal P_s f=s\mathcal P_1\left(\frac{f}{s}\right)$ by \eqref{prox}.
Contraction implies that $s\mapsto\mathcal P_s f$ is locally Lipschitz
in $L^2_z$ for $s>0$. Since $K_s=sK_1$, the projection inequality gives,
for $s+h>0$,
$$
 \pair{\mathcal P_s f}{\frac{f-\mathcal P_{s+h}f}{s+h}
                  -\frac{f-\mathcal P_s f}{s}}\le0.
$$
Taking quotients for both signs of $h$ gives, almost everywhere in $s$,
$$
 0=\pair{\mathcal P_s f}{\frac{\dd}{\dd s}
                \left(\frac{f-\mathcal P_s f}{s}\right)}
   =-\frac{1}{2s}\frac{\dd}{\dd s}\|\mathcal P_s f\|_{L^2_z}^2
     -\frac{1}{s^2}\mathcal V_s(f) .
$$
Integration in $s$ proves \eqref{layer}.
\end{proof}

The set $K_a$ is independent of the radius. We therefore differentiate
the projection inequality for $r^2 f$ at fixed $a$, using
$$
 \rho=\log r,\qquad \partial_\rho=r\partial_r,\qquad
 \drho=\frac{\dr}{r}.
$$
In the next two lemmas take $f\in\{J,\Omega\}$ and apply \eqref{prox}
at each $(t,r)$, with the same $a>0$. For the radial derivatives, write
$$
 g=\mathcal P_a f,\qquad v=f-g .
$$
Differentiating the projected quantity $r^2v$ gives $r^2(\partial_\rho+2)v$.
The same coefficient $2$ occurs in the radial part of $r^2\Delta_5$.
In \eqref{rad} this agreement will turn the cross terms into a total derivative and a term of fixed sign.
We define the extra radial dissipation and the energy of $g$ by
\begin{gather*}
 M_a=\pair{(\partial_\rho+2)g}{(\partial_\rho+2)v},\\
 \mathcal E_a(f)=\sup_{t\in I}\|g(t)\|_{L^2}^2+
  \int_I\left(\|\nabla g\|_{L^2}^2+\int_\R M_a\drho\right)\dt .
\end{gather*}
The quantities $M_a$ and $\mathcal V_a(f)$ depend on $t,r$, since
the pairing integrates only in $z$.

\begin{lemma}[Dissipation of the projection]\label{sec:flattransport}
\statementbookmark{Lemma}{Dissipation of the projection}
For each $a>0$ one has $M_a\ge0$ almost everywhere and, for $\tau\in I$,
\begin{equation}\label{flat:fulldiff}
 -\int_{t_0}^\tau\!\!\int g\left(\Delta+\frac2r\partial_r\right)f\dx\dt
 =\int_{t_0}^\tau\left(\|\nabla g\|_{L^2}^2+\int_\R M_a\drho\right)\dt .
\end{equation}
Moreover $\sup_{a>0}\mathcal E_a(f)<\infty$ on each fixed interval $I$.
\end{lemma}
\begin{proof}
At each $t\in I$, the map $\rho\mapsto e^{2\rho}f(t,e^\rho,\cdot)$ is smooth with values in $L^2_z$.
Its metric projection $r^2v$ onto $K_a$ and the residual $r^2g$
are locally Lipschitz in $\rho$ by the contraction estimate in the
proof of Lemma~\ref{line}.
Writing $(r^2v)(\rho)=e^{2\rho}v(t,e^\rho,\cdot)$ and likewise for
$r^2g$, use $(r^2v)(\rho+h)\in K_a$ as a competitor at $\rho$. Then
$$
 \pair{(r^2g)(\rho)}{(r^2v)(\rho+h)-(r^2v)(\rho)}\le0 .
$$
Adding the inequality with the two radii exchanged gives
$$
 \pair{(r^2g)(\rho+h)-(r^2g)(\rho)}
      {(r^2v)(\rho+h)-(r^2v)(\rho)}\ge0 .
$$
Divide the first inequality by $h$ of either sign and the second by
$h^2$. Letting $h\to0$, we find for almost every $\rho$
$$
 \pair{r^2g}{\partial_\rho(r^2v)}=0,\qquad
 \pair{\partial_\rho(r^2g)}{\partial_\rho(r^2v)}=r^4 M_a\ge0 .
$$
Since $\partial_\rho(r^2g)=r^2(\partial_\rho+2)g$ and likewise for $v$,
\begin{equation}\label{normal}
 \begin{gathered}
 \pair{g}{(\partial_\rho+2)v}=0,\\
 \pair{\partial_\rho g}{\partial_\rho v}
 =M_a-2\pair{\partial_\rho g}{v},\\
 \partial_\rho\mathcal V_a(f)=\pair{\partial_\rho g}{v}
    +\pair{g}{\partial_\rho v}=\pair{\partial_\rho g}{v}-2\mathcal V_a(f) .
 \end{gathered}
\end{equation}

In logarithmic coordinates,
$$
 r^2(\partial_r^2+3r^{-1}\partial_r)=\partial_\rho^2+2\partial_\rho,
 \qquad r\dr=r^2\drho .
$$
After integration by parts in $\rho$, the cross terms combine by \eqref{normal} as
$$
 -\pair{\partial_\rho g}{\partial_\rho v}+2\pair{g}{\partial_\rho v}
 =-M_a+2\pair{\partial_\rho g}{v}-4\mathcal V_a(f)
 =-M_a+2\partial_\rho\mathcal V_a(f).
$$
Thus for finite $\rho_1<\rho_2$,
\begin{equation}\label{rad}
 \begin{aligned}
 &\int_{\rho_1}^{\rho_2}\pair{g}{(\partial_\rho^2+2\partial_\rho)f}\drho\\
 &\quad=\left[\pair{g}{\partial_\rho f}+\|g\|_{L^2_z}^2
           +2\mathcal V_a(f)\right]_{\rho_1}^{\rho_2}\\
 &\qquad-\int_{\rho_1}^{\rho_2}(\|\partial_\rho g\|_{L^2_z}^2+M_a)\drho .
 \end{aligned}
\end{equation}
For the axial term \eqref{contact} gives
$$
 -\pair{g}{\partial_z^2 f}
 =\pair{\partial_z g}{\partial_z g+\partial_z v}
 =\|\partial_z g\|_{L^2_z}^2 .
$$

At the axis $f(r)\to f(0)$ and $\partial_\rho f(r)\to0$ in $L^2_z$.
Every $\phi\in C_c^\infty(\R)$ satisfies
$$
 \sup_{z\in\R}\left|\int_{-\infty}^z\phi(y)\dd y\right|
 \le\|\phi\|_{L^1_z}\le\frac a{r^2}
$$
for all sufficiently small $r$. Hence $\phi\in K_{a/r^2}$.
By the projection property,
$$
 \|g(r)\|_{L^2_z}
 =\inf_{\xi\in K_{\frac{a}{r^2}}}\|f(r)-\xi\|_{L^2_z}
 \le \|f(r)-f(0)\|_{L^2_z}+\|f(0)-\phi\|_{L^2_z}.
$$
Density gives $g(r)\to0$ in $L^2_z$. Also
$0\le \mathcal V_a(f)\le\|g\|_{L^2_z}\|f\|_{L^2_z}$, so the lower boundary term in
\eqref{rad} tends to zero. The trace bounds on $I$ give dominated
convergence in time. For the upper boundary,
$$
 \int_I\int_0^\infty
    \big(\|f\|_{L^2_z}^2+\|\partial_\rho f\|_{L^2_z}^2\big)\drho\dt
 \le\int_I\big(\|f\|_{L^2}^2+\|\partial_r f\|_{L^2}^2\big)\dt ,
$$
since $0<\rho<\infty$ corresponds to $1<r<\infty$.
Along a sequence $\rho_2\to\infty$ the boundary term tends to zero
in $L^1(I)$. The left side of \eqref{rad} is absolutely integrable
in time by Cauchy--Schwarz in the physical measure and regularity of
$f$. Monotone convergence of the dissipation proves \eqref{flat:fulldiff}.
Contraction now gives
$$
 \mathcal E_a(f)\le\sup_I\|f\|_{L^2}^2+
 \int_I\|f\|_{L^2}\left\|\left(\Delta+\frac2r\partial_r\right)f\right\|_{L^2}\dt .
$$
The right side is finite by smoothness and the Cartesian Hessian bound
$\|r^{-1}\partial_r f\|_{L^2}\le\|\nabla^2f\|_{L^2}$ for axisymmetric scalars.

The same boundary argument at each fixed $t$, choosing the outer radii
at that time, gives
$$
 \|\nabla g(t)\|_{L^2}^2+\int_\R M_a(t,r)\drho
 \le \|f(t)\|_{L^2}
        \left\|\left(\Delta+\frac2r\partial_r\right)f(t)\right\|_{L^2}.
$$
The derivatives computed off the axis are also the weak derivatives on
$\R^3$. In testing a first derivative against $\varphi\in C_c^\infty(\R^3)$
on $r>\varepsilon$, the boundary term is bounded by
$C_\varphi\varepsilon\|g(t,\varepsilon,\cdot)\|_{L^2_z}$, which tends to
zero. In particular, $g(t),v(t)\in H^1(\R^3)$.

We will integrate these estimates over the width. The map
$(t,r,a)\mapsto r^2v/a$ is continuous in $L^2_z$ since it is the projection
of $r^2f/a$ onto $K_1$. Taking difference quotients with step $\frac{1}{n}$
in $\rho$ and $z$ gives measurable representatives of the derivatives
in $L^2_z$, with the limit set to zero where it fails to exist. For each
$t,a$ these limits give the derivatives for almost every $r$.
Moreover, contraction gives $\|g(t)-g(t')\|_{L^2}\le\|f(t)-f(t')\|_{L^2}$,
so the supremum in $\mathcal E_a(f)$ can be taken over a countable dense
subset of $I$. Thus $a\mapsto\mathcal E_a(f)$ is measurable.
\end{proof}

The identity \eqref{layer} expresses differences of squared norms
as integrals of $\mathcal V_a(f)$ over the width. For each $a$, we
bound the integral of $\mathcal V_a(f)$ in $\rho,t$ by the energies
at $a$ and $\frac{a}{2}$.

\begin{lemma}[Control by two neighboring widths]\label{Kestimate}
\statementbookmark{Lemma}{Control by two neighboring widths}
For every $a>0$,
\begin{equation}\label{k}
 \int_I\int_\R \mathcal V_a(f)\drho\dt
 \le C\left(\mathcal E_a(f)+\sqrt{\mathcal E_a(f)\mathcal E_{\frac{a}{2}}(f)}\right).
\end{equation}
\end{lemma}

\begin{proof}
Use the semigroup identity to split $f-g$ at the intermediate width,
$$
 g=\mathcal P_a f,\qquad h=\mathcal P_{\frac{a}{2}}f,\qquad
 g=\mathcal P_{\frac{a}{2}}h,\qquad f-g=(f-h)+(h-g).
$$
By \eqref{contact} and \eqref{nest},
\begin{gather*}
 r^2(f-h),\,r^2(h-g)\in K_{\frac{a}{2}},\\
 \pair{g}{r^2(f-h)}=\pair{g}{r^2(h-g)}
 =\frac{r^2}2\mathcal V_a(f)=\frac a2\TV_z(g)
 =\sup_{\xi\in K_{\frac{a}{2}}}\pair{g}{\xi} .
\end{gather*}
Both differences attain the same supremum. We can therefore repeat
the two difference quotient estimates preceding \eqref{normal} with
$v$ replaced by either $h-g$ or $f-h$. In particular,
$$
 \pair{g}{(\partial_\rho+2)(h-g)}=0 .
$$
The two nonnegative pairings add up to $M_a$,
\begin{align*}
 M_a
 &=\pair{(\partial_\rho+2)g}{(\partial_\rho+2)(h-g)}
   +\pair{(\partial_\rho+2)g}{(\partial_\rho+2)(f-h)}\\
 &\ge\pair{(\partial_\rho+2)g}{(\partial_\rho+2)(h-g)} .
\end{align*}
Differentiating $\mathcal V_a(f)=2\pair{g}{h-g}$ now gives
\begin{align*}
 2\mathcal V_a(f)+\partial_\rho\mathcal V_a(f)
 &=2\pair{\partial_\rho g}{h-g}\\
 &=\pair{(\partial_\rho+2)g}{(\partial_\rho+2)(h-g)}
        -\pair{\partial_\rho g}{\partial_\rho(h-g)}\\
 &\le M_a+\|\partial_\rho g\|_{L^2_z}^2
             -\pair{\partial_\rho g}{\partial_\rho h}.
\end{align*}
Integrate in $\rho,t$ as in \eqref{rad}. The boundary term $\mathcal V_a(f)$ vanishes in the same limits. Since $|\partial_\rho g|^2\drho=|\partial_r g|^2r\dr$ and likewise for $h$, Cauchy--Schwarz bounds the last integral in absolute value by $\sqrt{\mathcal E_a(f)\mathcal E_{\frac{a}{2}}(f)}$, proving \eqref{k}.
\end{proof}

In the transport term, $v\partial_z g=0$ removes the contribution of
$u^z$ to the interaction of $v$ and $g$. For the remaining term we can
either keep $v$ or use $r^2v=\partial_z w$ to transfer a derivative
to $u^r/r$. The latter choice gives the factor $|w|\le a$.
\begin{lemma}[Projected transport]\label{sec:twotransport}
\statementbookmark{Lemma}{Projected transport}
Let $\chi\in C_c^\infty((0,\infty))$ be a radial cutoff. At fixed time
take $f\in\{J,\Omega\}$ and $a>0$. Write
$$
 g=\mathcal P_a f,\qquad v=f-g,\qquad
 \partial_z w=r^2v,\qquad |w|\le a ,
$$
where $w$ is chosen measurably in $(r,z)$. With the linear functional
$\mathcal T_\chi$ defined in \eqref{twoforms} below, we have
\begin{equation}\label{transport}
 \int\chi g\, b\cdot\nabla f\dx
 =-\frac12\int (\partial_\rho\chi)\frac{u^r}{r}g^2\dx
   +\mathcal T_\chi\ur .
\end{equation}
For a scalar function $W$ we have two equivalent formulas
\begin{equation}\label{twoforms}
 \begin{aligned}
 \mathcal T_\chi(W)
 &:=-\int r^2 Wv\partial_\rho(\chi g)\drho\dz\\
 &=\int w\big(\partial_z W\,\partial_\rho(\chi g)
              -(\partial_\rho W)\chi\,\partial_z g\big)\drho\dz .
 \end{aligned}
\end{equation}
Here $W\in L^6$ and $\nabla W\in L^2$ on a cylinder
$\{r_1<r<r_2,\ z\in\R\}$ with $0<r_1<r_2<\infty$ and
$\operatorname{supp}\chi\subset(r_1,r_2)$. The two expressions
on the right of \eqref{twoforms} remain equal when $g$ is fixed and
$v,w$ are replaced by
$$
 v_\sigma=f-\mathcal P_\sigma f,\qquad
 \partial_z w_\sigma=r^2v_\sigma,\qquad |w_\sigma|\le\sigma,\qquad
 0<\sigma\le a .
$$
\end{lemma}

\begin{proof}
Since $\operatorname{div}b=0$, substituting $f=g+v$ and using $v\partial_z g=0$ gives
\begin{align*}
 \int\chi g\, b\cdot\nabla f\dx
 &=\frac12\int\chi b\cdot\nabla(g^2)\dx-\int v b\cdot\nabla(\chi g)\dx\\
 &=-\frac12\int(\partial_\rho\chi)\frac{u^r}{r}g^2\dx
    -\int v\frac{u^r}{r}\partial_\rho(\chi g)\dx .
\end{align*}
Axial cutoffs can be removed here by the $L^2$ bounds for $g,v$ and
boundedness of the velocity at each time. To prove the second equality
in \eqref{twoforms}, we show the distributional identity
\begin{equation}\label{flat:jac}
 \partial_\rho(w\chi\,\partial_z g)
 -\partial_z\big(w\partial_\rho(\chi g)\big)
 =-(\partial_z w)\partial_\rho(\chi g) .
\end{equation}
For smooth functions the difference between the two sides is
$\chi(\partial_z g)\partial_\rho w$. We prove the cancellation by
radial difference quotients without taking a radial derivative of $w$.

First, a measurable choice of $w$ is given by
\begin{gather*}
 F(r,z)=r^2\int_0^z v(r,y)\dd y,\qquad
 \sup_z F(r,z)-\inf_z F(r,z)\le2a,\\
 w(r,z)=F(r,z)-\frac12\big(\sup_y F(r,y)+\inf_y F(r,y)\big).
\end{gather*}
The oscillation bound follows from $r^2v\in K_a$. The supremum and infimum
can be taken over rational heights by continuity. Joint measurability in
$t,r,z,a$ follows from the $L^2_z$ continuity of $r^2v/a$ established
in the proof of Lemma~\ref{sec:flattransport}.

We prove \eqref{flat:jac} for all the widths in the statement at once.
Fix $0<\sigma\le a$ and write
$$
 m=\partial_z w_\sigma=r^2(f-\mathcal P_\sigma f),\qquad
 D_h\xi(\rho,z)=\frac{\xi(\rho+h,z)-\xi(\rho,z)}h .
$$
For $\sigma=a$ take $w_a=w$. For $\sigma<a$ the semigroup identity gives
$g=\mathcal P_{a-\sigma}(\mathcal P_\sigma f)$, so
$\partial_z g=\partial_z\mathcal P_\sigma f$ almost everywhere on
$\{\partial_z g\ne0\}$ by \eqref{contact}. Thus in either case
$$
 w_\sigma\partial_z g=-\sigma|\partial_z g|,\qquad
 \big(w_\sigma(\rho+h,z)-w_\sigma(\rho,z)\big)\partial_z g(\rho,z)\ge0
$$
almost everywhere for each $h$, since $|w_\sigma|\le\sigma$.

For $0\le\psi\in C_c^\infty(\R^2)$ the integral
$\int\psi(\partial_z g)D_h w_\sigma\drho\dz$ is therefore
nonnegative for $h>0$ and nonpositive for $h<0$.
Integrating by parts in $z$ and shifting the difference quotient gives
$$
 \int\psi(\partial_z g)D_h w_\sigma\drho\dz
 =\int w_\sigma D_{-h}\big(g\partial_z\psi\big)\drho\dz
   -\int\psi g D_h m\drho\dz .
$$
By Lemma~\ref{sec:flattransport}, $g,m\in H^1_{\rm loc}(\R^2_{\rho,z})$.
The two quotients on the right converge in $L^2$ on a fixed compact
neighborhood of the support of $\psi$, which contains the support of
$D_{-h}(g\partial_z\psi)$ for small $|h|$. The right side thus has
the same limit from both directions. The signs force this limit to be
zero. By linearity the conclusion holds for every smooth compactly
supported $\psi$.

Replace $\psi$ by $\chi\psi$ in this limit and set $G=\chi g$. Then
$$
 \begin{aligned}
 0&=\int\big(w_\sigma\partial_\rho(G\partial_z\psi)
                   -\psi G\partial_\rho m\big)\drho\dz\\
  &=\int\big[w_\sigma\big((\partial_z\psi)\partial_\rho G
                 -(\partial_\rho\psi)\partial_z G\big)
                 +\psi m\partial_\rho G\big]\drho\dz .
 \end{aligned}
$$
In the second line we integrated the term with $\partial_\rho m$
by parts in $\rho$ and the mixed derivative of $\psi$ by parts in $z$,
using $\partial_z w_\sigma=m$. This proves \eqref{flat:jac} with
$w_\sigma$ in place of $w$ on the whole plane.

Testing \eqref{flat:jac} with $W$ gives \eqref{twoforms}. More precisely,
with $\eta_L$ as in the proof of \eqref{flat:support}, first test
with smooth approximants of $\eta_L W$ on a slightly smaller
cylinder still containing $\operatorname{supp}\chi$ in its radial range.
The derivatives in \eqref{twoforms} are paired with $L^2$ functions.
On this cylinder $v\in L^3$ by the $H^1$ bounds, so the first form
is continuous in $W$ in $L^6$. Here the measures $\dx$ and $\drho\dz$
are comparable. By H\"older with exponents $3,6,2$, the error due to
the derivative of $\eta_L$ is bounded by
$$
 C_\chi a L^{-\frac{2}{3}}\|W\|_{L^6(r_1<r<r_2)}\,
        \|\partial_\rho(\chi g)\|_{L^2(\drho\dz)}
 \longrightarrow0\qquad(L\to\infty).
$$

The same estimates apply to $v_\sigma,w_\sigma$, since
$v_\sigma\in H^1(\R^3)$ and $|w_\sigma|\le\sigma$.
\end{proof}

We now test the $\Omega$ equation by $\mathcal P_a\Omega$.
The second form in \eqref{twoforms} uses $\drho=\frac{\dr}{r}$. To avoid
integrating this weight all the way to the axis we split the transport
term with a smooth radial cutoff $0\le\chi\le1$ satisfying
$$
 \chi=0\ \ (r\le e^{-12N}),\qquad
 \chi=1\ \ (r\ge e^{-10N}),\qquad
 |\partial_\rho\chi|\le \frac{C}{N} .
$$

\begin{prop}[Projected vorticity estimate]\label{flat:projected}
\statementbookmark{Proposition}{Projected vorticity estimate}
For each $a>0$, take $f=\Omega$ and $g=\mathcal P_a\Omega$ in
\eqref{twoforms}. Then
\begin{equation}\label{test}
 \begin{aligned}
 \mathcal E_a(\Omega)
 &\le C\sup_{\tau\in I}
 \left|\int_{t_0}^\tau\!\!\int\Gamma J\,\mathcal P_a\Omega\frac{\dx\dt}{r^2}\right|\\
 &\quad+C\sup_{\tau\in I}\left|\int_{t_0}^\tau\mathcal T_\chi\ur\dt\right|+\cH .
 \end{aligned}
\end{equation}
The constants and error bound are uniform in the width.
\end{prop}

\begin{proof}
Write $v=\Omega-g$. We first show
\begin{gather}
 \int_I\int_{r>e^{-12N}}(\Omega^2+g^2+v^2)\frac{\dx\dt}{r^2}
 \le C_0 N^2 e^{5N},\label{coarse}\\
 \int_I\!\int|\partial_\rho\chi|^2g^2\frac{\dx\dt}{r^2}
 \le C \mathcal E_a(\Omega)+C_0 e^{\frac{5N}{2}}.\label{collar}
\end{gather}
Indeed, contraction reduces \eqref{coarse} to $\Omega$. For $r>1$
use $r^{-2}\le1$ and \eqref{basic}. On $e^{-12N}<r<1$, \eqref{slicefull}
gives, for $f=\Omega$ or $f=g$,
$$
 \int_{e^{-12N}}^1\|f(r)\|_{L^2_z}^2\,\frac{\dr}{r}
 \le C N\|f\|_{L^2}^2+C N^2\|\partial_r f\|_{L^2}^2 .
$$
For $\Omega$ use \eqref{basic} and \eqref{record}. For $g$ the
additional factor $N^{-2}$ from $|\partial_\rho\chi|^2$ gives
\begin{align*}
 \int_I\!\int|\partial_\rho\chi|^2g^2\frac{\dx\dt}{r^2}
 &\le C\int_I\left(N^{-1}\|g\|_{L^2}^2+\|\partial_r g\|_{L^2}^2\right)\dt\\
 &\le C_0 N^{-1}e^{\frac{5N}{2}}+C \mathcal E_a(\Omega).
\end{align*}

For this $\chi$ the identities \eqref{transport}--\eqref{twoforms}
with $W=u^r/r$ follow by first multiplying $\chi$ by a radial cutoff
equal to one on $r<L$ and zero for $r>2L$, with uniformly bounded
$\rho$-derivative. The extra differentiated terms in \eqref{transport}
and the first line of \eqref{twoforms} are bounded by
$$
 C\left\|\frac{u^r}{r}\right\|_{L^\infty}
 \left(\int_{r>L}g^2\dx+\|v\|_{L^2}\|g\|_{L^2(r>L)}\right).
$$
For the undifferentiated cutoff, use
$\left(u^r/r\right)\partial_\rho g=u^r\partial_r g$ with bounded $u^r$.
In the second form apply Cauchy--Schwarz with the bounds
\begin{gather*}
 \int_I\int_{r>e^{-12N}}\left|\nabla\ur\right|^2\frac{\dx\dt}{r^2}
 \le e^{24N}\int_I\left\|\nabla\ur\right\|_{L^2}^2\dt <\infty,\\
 \int_I\int\left(|\partial_\rho(\chi g)|^2+
                   r^2|\chi\,\partial_z g|^2\right)\frac{\dx\dt}{r^2}
 \le C \mathcal E_a(\Omega)+ C_0 e^{\frac{5N}{2}}
\end{gather*}
by \eqref{ell} and \eqref{collar}. The extra term in which the outer
cutoff is differentiated tends to zero by \eqref{coarse} and the
$L^2$ tail of $r^{-1}\partial_z\left(u^r/r\right)$. This justifies the limit
on the fixed smooth interval $I$.

We estimate the first term in \eqref{transport} and the integral of
$(1-\chi)g\,b\cdot\nabla\Omega$ using only \eqref{record}.
The integral of $g^2$ over $r<e^{-10N}$ will be small because the
measure $r\dr$ absorbs the logarithm in \eqref{slicefull}. The Sobolev inequality and \eqref{ell} give
$$
 \sup_I\left\|\frac{u^r}{r}\right\|_{L^6}
 \le C\sup_I\|\Omega\|_{L^2}\le C e^{\frac{5N}{2}}.
$$
For a smooth radial cutoff $\zeta$ equal to one for $r\le1$ and zero for $r\ge2$, the div--curl identity and Sobolev's inequality give
$$
 \|b\|_{L^6(r<1)}\le C\|\nabla(\zeta b)\|_{L^2}
 \le C\big(\|\Omega\|_{L^2}+\|u_0\|_{L^2}\big),
$$
since $\nabla\times b=r\Omega e_\theta$ and $\operatorname{div}b=0$.
Integrating \eqref{slicefull} against $r\dr$ and using contraction and \eqref{basic}, we obtain
$$
 \|g\|_{L^2(I;L^2(r<e^{-10N}))}
 \le \|\Omega\|_{L^2(I;L^2(r<e^{-10N}))}
 \le C_0 e^{-10N}\sqrt{N} e^{\frac{5N}{2}}.
$$
To estimate the corresponding $L^3$ norm, use
$\partial_z w=r^2(\Omega-g)$ and \eqref{contact} on each line to obtain
$$
 \int (\Omega-g)g|g|\dz
 =-\frac2{r^2}\int w|g|\partial_z g\dz
 =\frac{2a}{r^2}\int |g||\partial_z g|\dz\ge0.
$$
The integration by parts follows by using the cutoffs in
\eqref{flat:support}, since $g\in H^1(\R_z)\subset L^\infty_z$.
By H\"older,
$$
 \|g(r)\|_{L^3_z}^3\le \int\Omega g|g|\dz
 \le\|\Omega(r)\|_{L^3_z}\|g(r)\|_{L^3_z}^2 .
$$
Interpolation and Sobolev embedding yield
\begin{align*}
 \|g\|_{L^2(I;L^3(r<e^{-10N}))}
 &\le\|\Omega\|_{L^2(I;L^2(r<e^{-10N}))}^{\frac{1}{2}}
        \|\Omega\|_{L^2(I;L^6)}^{\frac{1}{2}}\\
 &\le C_0 e^{-5N}N^{\frac{1}{4}} e^{\frac{5N}{2}}.
\end{align*}
Using $\frac{1}{6}+\frac{1}{3}+\frac{1}{2}=1$ and $\sup_I\|g\|_{L^2}\le e^{\frac{5N}{2}}$, we obtain
\begin{align*}
 &\int_I\!\!\int\left(|\partial_\rho\chi|\,\frac{|u^r|}r g^2+
             |(1-\chi)g\, b\cdot\nabla\Omega|\right)\dx\dt\\
 &\quad\le C\left(\sup_I\left\|\frac{u^r}{r}\right\|_{L^6}
             +\sup_I\|b\|_{L^6(r<1)}\right)\|g\|_{L^2(I;L^3(r<e^{-10N}))}\\
 &\qquad\quad\times\left(\|g\|_{L^2(I;L^2)}
                   +\|\nabla\Omega\|_{L^2(I;L^2)}\right)\\
 &\quad\le C_0 N^{\frac{1}{4}} e^{-5N}e^{\frac{15N}{2}}
     = C_0 N^{\frac{1}{4}} e^{\frac{5N}{2}}\le\cH .
\end{align*}

At fixed $r$, the projection inequality reads
$$
 \pair{g(t)}{r^2v(t+h)-r^2v(t)}\le0\qquad(t,t+h\in I).
$$
Taking difference quotients for both signs of $h$ as in
\eqref{normal} gives $\pair{g}{\partial_t v}=0$. Hence
$$
 \pair{g}{\partial_t\Omega}
 =\pair{g}{\partial_t g}=\frac12\partial_t\|g\|_{L^2_z}^2 .
$$
The differentiation holds a.e. and the integrals can be taken in
$r$ by contraction and the $L^2$ bound for $\partial_t\Omega$ on $I$.
Test \eqref{introOmega} with $g$ and apply \eqref{flat:fulldiff},
\eqref{transport} and the cutoff estimates to obtain
\begin{align*}
 &\frac12\|g(\tau)\|_{L^2}^2+
  \int_{t_0}^\tau\left(\|\nabla g\|_{L^2}^2+\int_\R M_a\drho\right)\dt\\
 &\qquad\le \frac12\|g(t_0)\|_{L^2}^2
      -2\int_{t_0}^\tau\!\!\int\Gamma Jg\frac{\dx\dt}{r^2}
      -\int_{t_0}^\tau\mathcal T_\chi\ur\dt+\cH .
\end{align*}
The initial term is at most $\frac12\|\Omega(t_0)\|_{L^2}^2$. Take the
supremum over $\tau$ for the energy and $\tau=t_N$ for the dissipation.
This proves \eqref{test}.
\end{proof}

\section{Approximating the circulation between two obstacles}\label{sec:obstacles}

The identity $J=-r^{-2}\partial_z\Gamma$ suggests approximating $\Gamma$
on each axial line and then differentiating the approximation in $z$.
We prescribe a lower and an upper bound at each height. These bounds
are the two \emph{obstacles}. Among all functions between them, we
choose one with the smallest integral of the squared axial derivative.
We first localize $\Gamma$ so that this choice can be made on a finite
interval.

\medskip
\noindent\textbf{Localization.}
Fix the interval $I$ in \eqref{record}. Choose
$\zeta\in C^\infty([0,\infty))$, $0\le\zeta\le1$, equal to $1$ on
$[0,1]$ and zero on $[2,\infty)$. For $L\ge1$ put
$$
 \zeta_L=\zeta\left(\frac{\sqrt{r^2+z^2}}L\right),\qquad
 \Gamma_L=\zeta_L\Gamma,\qquad J_L=-\frac{\partial_z\Gamma_L}{r^2}.
$$
Differentiating the cutoff contributes to both $J_L$ and the
equation for $\Gamma_L$. By \eqref{circeq},
$$
 J_L-J=(\zeta_L-1)J-\frac{\Gamma}{r^2}\partial_z\zeta_L ,
$$
\begin{align*}
 Q&:=\left(\partial_t+b\cdot\nabla-\Delta+\frac2r\partial_r\right)\Gamma_L\\
 &=\Gamma\left(b\cdot\nabla-\Delta+\frac2r\partial_r\right)\zeta_L
        -2\nabla\Gamma\cdot\nabla\zeta_L .
\end{align*}
Since $|\partial_r\zeta_L|\le Cr/L^2$ and
$|\nabla\zeta_L|+L|\nabla^2\zeta_L|\le \frac{C}{L}$,
$$
 \frac{|Q|}{r^2}
 \le C\left(\frac{|u|}{L}+\frac1{L^2}\right)\frac{|\Gamma|}{r^2}
      +\frac{C}{L^2}\frac{|\partial_r\Gamma|}{r}+\frac C L |J| .
$$
In $L^2(\dx\dt)$ on $I$, the three fields
$$
 \frac{\Gamma}{r^2}=\frac{u^\theta}{r},\qquad
 \frac{\partial_r\Gamma}{r}=\frac{u^\theta}{r}+\partial_r u^\theta,\qquad J
$$
are bounded, and $u$ is bounded in $L^\infty$. Thus $Q/r^2\to0$ and
$J_L\to J$ in $L^2(\dx\dt)$. For $r>e^{-3N}$ we have $r^{-2}<e^{6N}$.
Using also $|\Gamma_L|\le|\Gamma|\le\|\Gamma_0\|_{L^\infty}$ and dominated
convergence, choose $L$ so that
\begin{equation}\label{approx}
 \begin{gathered}
 \int_I\left(\|J_L-J\|_{L^2}^2+\left\|\frac{Q}{r^2}\right\|_{L^2}^2\right)\dt\le1,\\
 \int_I\int_{e^{-3N}<r<e^{-N}}|\Gamma J-\Gamma_L J_L|^2\frac{\dx\dt}{r^2}\le1 .
 \end{gathered}
\end{equation}
In particular, by contraction on each axial line, uniformly in $a>0$,
\begin{align*}
 &\int_I\int_{e^{-3N}<r<e^{-N}}|\Gamma J-\Gamma_L J_L|\,
        |\mathcal P_a\Omega|\frac{\dx\dt}{r^2}\\
 &\qquad\le\left(\int_I\int_{e^{-3N}<r<e^{-N}}
               |\Omega|^2\frac{\dx\dt}{r^2}\right)^{\frac{1}{2}}
 \le C_0 Ne^{\frac{5N}{2}}\le\cH .
\end{align*}

\noindent\textbf{Choice of the bounds.}
For a width $d>0$ one might first try $\Gamma_L-d$ and $\Gamma_L+d$.
To see what this misses, take any twice differentiable function $F$.
The chain rule gives
$$
 \left(\partial_t+b\cdot\nabla-\Delta+\frac2r\partial_r\right)F(\Gamma_L)
 = F'(\Gamma_L)Q-F''(\Gamma_L)|\nabla\Gamma_L|^2 .
$$
Let $H$ stand for the minimizing function. Where $H$ touches the
lower bound, upward variations are allowed. The first variation gives
$-\partial_z^2 H\ge0$ there. At the upper bound it gives the opposite sign
(Lemma~\ref{sec:curved}). We need the term
$$
 (-\partial_z^2H)\big(-F''(\Gamma_L)|\nabla\Gamma_L|^2\big)
$$
to contribute to dissipation at both bounds. The choices $F(x)=x\pm d$
give zero. We therefore choose $F''>0$ for the lower bound and $F''<0$
for the upper bound. The curvature here is with respect to the \emph{value} $x$ of
$\Gamma_L$. No convexity in the height $z$ is required of $\Gamma_L$.

To compare successive widths we use a single family of maps. Set
$$
 M=16(1+\|\Gamma_0\|_{L^\infty}),\qquad
 \phi(x)=1-\frac{x^2}{M^2},
$$
$$
 F_\tau(x)=M\tanh\left(\operatorname{arctanh}\frac{x}{M}
                       +\frac{\tau}{M}\right),\qquad |x|<M,\quad\tau\in\R .
$$
Then
$$
 F_0(x)=x,\qquad \partial_\tau F_\tau(x)=\phi(F_\tau(x)),\qquad
 F_{\tau+\sigma}=F_\tau\circ F_\sigma .
$$
Primes on $F_\tau$ and $\phi$ denote derivatives in $x$. We have
$$
 F_\tau'(x)=\frac{\phi(F_\tau(x))}{\phi(x)},\qquad
 F_\tau''(x)=\frac{2(x-F_\tau(x))}{M^2\phi(x)}F_\tau'(x).
$$
For $|x|\le \frac{M}{4}$ and $|\tau|\le2$, integrating
$0<\partial_\tau F_\tau\le1$ gives
$$
 |F_\tau(x)|\le |x|+|\tau|\le \frac{3M}{8},\qquad
 \partial_\tau F_\tau(x)\ge 1-\left(\frac{3}{8}\right)^2 .
$$
Thus $F_\tau(x)-x$ has the sign of $\tau$, and the second derivative
has the opposite sign. We obtain
\begin{equation}\label{flow}
 \begin{gathered}
 c|\tau|\le |F_\tau(x)-x|\le|\tau|,\qquad c\le F_\tau'(x)\le C,\\
 F_{-d}''(x)\ge\frac{c d}{M^2},\qquad
 F_d''(x)\le-\frac{c d}{M^2}\qquad(0<d\le2).
 \end{gathered}
\end{equation}

\medskip
\noindent\textbf{The constrained Dirichlet integral.}
Take $N$ large enough that $\alpha(N)\le1$. Fix $(t,r)$ and a level
$s\ge0$. Throughout this section $d=2\alpha(N)e^{-s}$ is the width.
The lower and upper obstacles are the functions
$$
 O_-(z)=F_{-d}(\Gamma_L(t,r,z)),\qquad
 O_+(z)=F_d(\Gamma_L(t,r,z)).
$$
Since $|\Gamma_L|\le \frac{M}{16}$, they satisfy
$$
 \Gamma_L-d\le O_- \le \Gamma_L-cd
 <\Gamma_L+cd\le O_+\le\Gamma_L+d .
$$
Call $g$ admissible if it lies in the class
$$
 \mathcal A=\{g\in H^1_{\rm loc}(\R_z):\
       \partial_z g\in L^2_z,\quad O_-(z)\le g(z)\le O_+(z)
           \ \text{for all }z\}.
$$
We take the continuous representative on each line. A \emph{minimizer}
is a function $H$ satisfying
\begin{equation}\label{obst}
 H\in\mathcal A,\qquad
 \frac12\int_\R|\partial_z H|^2\dz
 \le\frac12\int_\R|\partial_z g|^2\dz
 \quad\text{for every }g\in\mathcal A .
\end{equation}
We choose the \emph{least} minimizer, that is, $H(z)\le\widetilde H(z)$
for every $z$ and every other minimizer $\widetilde H$.
The sets $\{H=O_-\}$ and $\{H=O_+\}$ are the lower and upper
\emph{contact sets}, respectively. We approximate $J_L$ by
$$
 j(t,r,z;s)=-\frac{\partial_z H(t,r,z;s)}{r^2}.
$$
Here $\partial_s j$ differentiates with respect to the level at fixed $t,r,z$.

\begin{lemma}[The two obstacles and their contact sets]\label{sec:curved}
\statementbookmark{Lemma}{The two obstacles and their contact sets}
Problem \eqref{obst} has a least minimizer $H$. It belongs to
$C^{1,1}_{\rm loc}(\R_z)$ and is locally Lipschitz in $(t,r,s)$ with values
in $L^\infty_z$. One has
\begin{equation}\label{jcon}
 \|j\|_{L^2_z}\le\|J_L\|_{L^2_z},\qquad |H-\Gamma_L|\le d,\qquad
 j\big|_{s=0}=0\quad (r<e^{-N}).
\end{equation}
On every line on which $H$ is nonconstant,
$\|H\|_{L^\infty_z}\le\|\Gamma_L\|_{L^\infty_z}$. The density
$\lambda=-\partial_z^2 H=r^2\partial_z j$ is bounded on each line and
satisfies, up to null sets,
$$
 \{\lambda>0\}\subset\{H=O_-\},\qquad
 \{\lambda<0\}\subset\{H=O_+\}.
$$
Moreover,
\begin{equation}\label{hs}
 |\partial_s H|\le d\phi(H),\qquad
 \partial_s H=\operatorname{sgn}(\lambda)d\phi(H)
           \quad\text{a.e. on }\{\lambda\ne0\}.
\end{equation}
\end{lemma}

\begin{proof}
\emph{Existence and selection.}
Since the obstacles are constant for $|z|\ge2L$, we may minimize on $[-3L,3L]$ with free endpoints and extend by constants. Every minimizer is constant on each exterior tail, since this extension costs no energy.
The admissible set on the interval is closed and convex in $H^1(-3L,3L)$ and contains $\Gamma_L$. The obstacles bound the $L^2$ norm, so the direct method gives a minimizer in \eqref{obst}.

Strict convexity in the derivative implies that any two minimizers $H_1,H_2$ differ by a constant. If it is nonzero, their midpoint is a minimizer with
$$
 O_-+\frac{|H_1-H_2|}2
 \le\frac{H_1+H_2}2\le O_+-\frac{|H_1-H_2|}2 .
$$
The midpoint admits arbitrary small variations of either sign, so
$\partial_z^2(H_1+H_2)=0$. Boundedness forces both functions to be
constant. In this case every constant in
$[\sup_z O_-(z),\inf_z O_+(z)]$ minimizes the integral, so we take
$H=\sup_z O_-(z)$. On a line admitting no such constant, the
minimizer is unique.

\emph{Bounds on each line.}
The competitor $\Gamma_L$ gives
$$
 r^4\|j\|_{L^2_z}^2=\|\partial_z H\|_{L^2_z}^2
 \le\|\partial_z\Gamma_L\|_{L^2_z}^2=r^4\|J_L\|_{L^2_z}^2 .
$$
The obstacles imply $|H-\Gamma_L|\le d$. For $r<e^{-N}$, \eqref{smalldata}
gives
$$
 |\Gamma_L|\le\alpha(N),\qquad
 M\left|\operatorname{arctanh}\frac{\Gamma_L}{M}\right|
 \le2\alpha(N).
$$
At $s=0$ this means $O_-\le0\le O_+$. The least minimizer has zero
energy, so $j|_{s=0}=0$, even if the least constant is negative.
On a nonconstant line, clip $H$ to the range of the data,
$$
 g=\max\left\{\inf_z\Gamma_L,\,\min\{H,\sup_z\Gamma_L\}\right\}.
$$
Since each admissible interval contains $\Gamma_L(z)$, also
$g\in\mathcal A$. We have $|\partial_z g|\le|\partial_z H|$ a.e.
Thus $g=H$ by uniqueness and $\|H\|_{L^\infty_z}\le\|\Gamma_L\|_{L^\infty_z}$.

\emph{Sign and regularity at contact.}
For a nonnegative $\xi\in C_c^\infty(\R)$ supported in $\{H<O_+\}$, the variation $H+\varepsilon\xi$ is admissible for small $\varepsilon>0$. On $\{H>O_-\}$ we may instead use $H-\varepsilon\xi$. The first variation of \eqref{obst} therefore gives, in distributions,
$$
 \lambda=-\partial_z^2H\ge0\quad\text{on }\{H<O_+\},\qquad
 \lambda\le0\quad\text{on }\{H>O_-\}.
$$
Thus $H$ is affine on each interval where $O_-<H<O_+$.
At a point $z_0$ of lower contact, $H$ is concave nearby since
$H(z_0)<O_+(z_0)$. For the left and right derivatives $\partial_z^- H$
and $\partial_z^+ H$, concavity and $H-O_-\ge0$ give
$$
 \partial_z^- H(z_0)\ge\partial_z^+ H(z_0),\qquad
 \partial_z^- H(z_0)\le \partial_z O_-(z_0)\le\partial_z^+ H(z_0).
$$
All three slopes agree. At upper contact the inequalities reverse
and $\partial_z H=\partial_z O_+$.

To bound the change of slope, work in an interval meeting only the
lower obstacle. If $z_1<z_2$ enclose any contacts, let $x_1,x_2$
be the first and last in $[z_1,z_2]$. Affinity off the contact set yields
$$
 |\partial_z H(z_2)-\partial_z H(z_1)|
  =|\partial_z O_-(x_2)-\partial_z O_-(x_1)|
  \le \|\partial_z^2 O_-\|_{L^\infty_z}(z_2-z_1).
$$
With no intervening contact the left side vanishes. The same estimate
holds with $O_+$ near upper contact. The strict gap between the two
bounds makes these neighborhoods a cover. Thus $H\in C^{1,1}_{\rm loc}$
and
$$
 \operatorname{supp}\lambda\subset[-3L,3L],\qquad
 \|\lambda\|_{L^\infty_z}
 \le\max\{\|\partial_z^2 O_-\|_{L^\infty_z},\|\partial_z^2 O_+\|_{L^\infty_z}\}.
$$
These bounds are locally uniform in the parameters. The two distributional
signs now give the asserted inclusions almost everywhere.

\emph{Comparison and parameter dependence.}
Let $\widetilde H$ be the least minimizer for a second pair
$\widetilde O_-,\widetilde O_+$. If $O_\pm\le\widetilde O_\pm$, then
$$
 O_-\le\min(H,\widetilde H)\le O_+,\qquad
 \widetilde O_-\le\max(H,\widetilde H)\le\widetilde O_+ .
$$
Interchanging the two functions on $\{H>\widetilde H\}$ gives
\begin{align*}
 &\|\partial_z\min(H,\widetilde H)\|_{L^2_z}^2+
   \|\partial_z\max(H,\widetilde H)\|_{L^2_z}^2\\
 &\qquad=\|\partial_z H\|_{L^2_z}^2+\|\partial_z\widetilde H\|_{L^2_z}^2 .
\end{align*}
Each term on the left attains its respective minimum. By the least
choice, $H\le\min(H,\widetilde H)$, so $H\le\widetilde H$.
Translating both bounds by the same constant translates the least
minimizer by that constant. Applying comparison in both directions yields
$$
 \|H-\widetilde H\|_{L^\infty_z}
 \le\max_{\pm}\|O_\pm-\widetilde O_\pm\|_{L^\infty_z}.
$$
Since $\Gamma_L$ is smooth with compact spatial support and $d$ depends
smoothly on $s$, this proves the local Lipschitz bound for $H$ in
$(t,r,s)$. Taking scalar
difference quotients at each $z$ and using Fubini gives almost everywhere
partial derivatives in $(t,r,s,z)$.

\emph{Comparison at two widths.}
Apply the preceding comparison to widths $d,\widetilde d$ on the
same line. It gives $\|H-\widetilde H\|_{L^\infty_z}\le|d-\widetilde d|$
since $|\partial_\tau F_\tau|\le1$. To recover the factor $\phi(H)$
in \eqref{hs}, we need the following sharper bounds for
$\beta=|d-\widetilde d|$,
\begin{equation}\label{tube}
 F_{-\beta}(H)\le \widetilde H\le F_\beta(H).
\end{equation}
The composition identity for $F_\tau$ gives
$$
 \begin{gathered}
 F_\beta(H)\ge F_{\beta-d}(\Gamma_L)\ge F_{-\widetilde d}(\Gamma_L),\\
 F_\beta(F_d(\Gamma_L))=F_{\beta+d}(\Gamma_L)\ge F_{\widetilde d}(\Gamma_L).
 \end{gathered}
$$
On any component of $\{\widetilde H>F_\beta(H)\}$,
$$
 \begin{aligned}
 &\widetilde H>F_{-\widetilde d}(\Gamma_L)
       \ \Longrightarrow\ \partial_z^2 \widetilde H\ge0 ,\\
 &H<F_d(\Gamma_L)
       \ \Longrightarrow\ \partial_z^2 H\le0 .
 \end{aligned}
$$
Since $F_\beta'\ge0$, $F_\beta''\le0$, we obtain
$$
 \partial_z^2 F_\beta(H)=
 F_\beta''(H)|\partial_z H|^2+
 F_\beta'(H)\partial_z^2 H\le0 .
$$
Thus the positive difference on that component is convex. On a bounded
interval it vanishes at both endpoints, which is impossible. On a
half-line it vanishes at the finite endpoint and is constant on the
exterior tail, again impossible. On the whole line $\widetilde H$
would be bounded and convex, hence constant. The least choice would give
$$
 \widetilde H=\sup_z F_{-\widetilde d}(\Gamma_L(z))
                 \le\sup_z F_\beta(H(z)),
$$
contradicting strict inequality everywhere since the supremum on the
right is attained. Exchanging the widths and applying $F_{-\beta}$
gives the other inequality of \eqref{tube}.

For $\widetilde d=2\alpha(N)e^{-(s+h)}$ we have
$$
 \lim_{h\to0}\frac{\beta}{|h|}=d,\qquad
 \lim_{\beta\downarrow0}\frac{F_{\pm\beta}(H)-H}{\beta}=\pm\phi(H).
$$
Hence \eqref{tube} implies $|\partial_s H|\le d\phi(H)$. At contact the
derivative of $H-O_\pm$ vanishes almost everywhere on its zero set. Thus
$$
 \partial_s H=
 \begin{cases}
   \partial_s O_-= d\phi(H)&\text{a.e. on }\{H=O_-\},\\
   \partial_s O_+=-d\phi(H)&\text{a.e. on }\{H=O_+\}.
 \end{cases}
$$
The signs of $\lambda$ now give \eqref{hs}.
\end{proof}

We specify representatives before varying the parameters.
The function $j=-r^{-2}\partial_z H$ is continuous in $(t,r,z,s)$ for $r>0$.
For two choices of the parameters $(t,r,s)$, one-dimensional interpolation gives
$$
 \|\partial_z(H-\widetilde H)\|_{L^\infty_z}^2
 \le C\|H-\widetilde H\|_{L^\infty_z}
       \|\partial_z^2(H-\widetilde H)\|_{L^\infty_z}.
$$
As the parameters approach one another the first factor tends to zero and the second stays locally bounded, by the proof of Lemma~\ref{sec:curved}.
We may therefore take $\lambda$ to be the limit of
$$
 -n\big(\partial_z H\left(z+\frac{1}{n}\right)-\partial_z H(z)\big)
$$
where it exists, and zero elsewhere. Since $\partial_z H$ is locally Lipschitz in $z$, this choice is jointly measurable and agrees with $-\partial_z^2 H$ almost everywhere on each axial line.

\medskip
\noindent\textbf{Which bound enters a variation?}
We vary one parameter $y\in\{t,r,s\}$ at a time, keeping the others fixed. We write $H(y,z)$ and $O_\pm(y,z)$ to display this dependence. Put
$$
 \lambda_+=\max\{\lambda,0\},\qquad
 \lambda_-=\max\{-\lambda,0\}.
$$
By Lemma~\ref{sec:curved},
$$
 \lambda_+(H-O_-)=0,\qquad \lambda_-(O_+-H)=0,\qquad
 \lambda=\lambda_+-\lambda_- .
$$
For example, if $\lambda(y,z)>0$, then
$$
 H(y,z)=O_-(y,z),\qquad H(y+h,z)\ge O_-(y+h,z).
$$
For $\lambda(y,z)<0$ the upper bound gives the reversed inequality.
In both cases the sign is taken at $y$, even if $H(y+h,z)$ no longer
touches that bound. This lets us differentiate the smooth obstacles
without differentiating a contact set.

We measure the contribution of both contacts to the variation in $s$ by
$$
 \mathcal D(t,r;s)=\frac{d}{r^2}\int_\R\phi(H)|\partial_z j|\dz .
$$
\begin{lemma}[Variations of the constrained Dirichlet integral]\label{curve:var}
\statementbookmark{Lemma}{Variations of the constrained Dirichlet integral}
For each parameter $y$ described above one has
\begin{equation}\label{var}
 \begin{gathered}
 \frac12\partial_y\|\partial_z H\|_{L^2_z}^2
    =\int_\R(\lambda_+\partial_y O_- -\lambda_-\partial_y O_+)\dz ,\\
 \frac12\partial_y^2\|\partial_z H\|_{L^2_z}^2
   \ge\|\partial_y\partial_z H\|_{L^2_z}^2
   +\int_\R(\lambda_+\partial_y^2 O_- -\lambda_-\partial_y^2 O_+)\dz .
 \end{gathered}
\end{equation}
The first identity holds almost everywhere and the second inequality
holds in distributions on the interior of the parameter interval. In particular,
\begin{equation}\label{kprime}
 \frac12\partial_s\|j\|_{L^2_z}^2=\mathcal D,\qquad
 \partial_s\mathcal D\ge\|\partial_s j\|_{L^2_z}^2-C\mathcal D .
\end{equation}
\end{lemma}
\begin{proof}
Suppress $z$ in the arguments. The contact identities above yield
$$
 \begin{aligned}
 &\lambda_+(y)\big(H(y+h)-H(y)\big)
      \ge\lambda_+(y)\big(O_-(y+h)-O_-(y)\big),\\
 &\lambda_-(y)\big(H(y+h)-H(y)\big)
      \le\lambda_-(y)\big(O_+(y+h)-O_+(y)\big).
 \end{aligned}
$$
Expanding the square and integrating by parts in $z$ therefore gives
\begin{align*}
 &\frac12\big(\|\partial_z H(y+h)\|_{L^2_z}^2-
                     \|\partial_z H(y)\|_{L^2_z}^2\big)\\
 &\quad=\int_\R\lambda(y)\big(H(y+h)-H(y)\big)\dz
        +\frac12\|\partial_z H(y+h)-\partial_z H(y)\|_{L^2_z}^2\\
 &\quad\ge\int_\R\lambda_+(y)\big(O_-(y+h)-O_-(y)\big)\dz\\
 &\qquad-\int_\R\lambda_-(y)\big(O_+(y+h)-O_+(y)\big)\dz
       +\frac12\|\partial_z H(y+h)-\partial_z H(y)\|_{L^2_z}^2 .
\end{align*}
There are no boundary terms since $\partial_z H$ vanishes on the tails.
On compact parameter intervals the two obstacle terms
are bounded by $C|h|$ by the local bound for $\|\lambda\|_{L^1_z}$.
Here $C$ may depend on $I,L$ and the compact parameter interval.
The inequality based at $y+h$ gives the reverse bound, so
$$
 \left|\|\partial_z H(y+h)\|_{L^2_z}^2-
          \|\partial_z H(y)\|_{L^2_z}^2\right|\le C|h| .
$$
Discard the nonnegative square in the lower bound. At a point of
differentiability, division by $h>0$ gives a lower bound on the
derivative in the limit, and division by $h<0$ gives the same
expression as an upper bound. This proves the first identity in
\eqref{var}.

For the second variation the square must be retained. A formal second derivative of the minimum could involve the motion of the contact sets. Instead we use both competitors at the same base point $y$, with $\lambda_\pm$ fixed at $y$, and take the symmetric difference
$$
 \Delta_h^2 g(y)=\frac{g(y+h)+g(y-h)-2g(y)}{h^2}.
$$
Adding the two bounds at $h,-h$ and testing with
$0\le\xi\in C_c^\infty$ in the parameter interval yields
\begin{align*}
 &\frac12\sum_{\pm}\int \xi(y)
  \left\|\frac{\partial_z H(y\pm h)-\partial_z H(y)}{h}\right\|_{L^2_z}^2\dd y\\
 &\quad\le\frac12\int \|\partial_z H(y)\|_{L^2_z}^2\,\Delta_h^2\xi(y)\dd y\\
 &\qquad-\int\xi(y)\int_\R
       \big(\lambda_+(y)\Delta_h^2 O_-(y)
                -\lambda_-(y)\Delta_h^2 O_+(y)\big)\dz\,\dd y .
\end{align*}
The right side converges with $\Delta_h^2$ replaced by $\partial_y^2$, since the obstacle derivatives are locally bounded and $\lambda$ has uniformly bounded support on compact parameter sets.
Choosing $\xi=1$ on a smaller interval bounds both difference quotients in $L^2(\dd y\dz)$ there.
Testing against smooth functions identifies their weak limits as $\pm\partial_y\partial_z H$. In particular,
$$
 \int \xi(y)\|\partial_y\partial_z H\|_{L^2_z}^2\dd y
 \le \liminf_{h\to0}\frac12\sum_\pm\int \xi(y)
       \left\|\frac{\partial_z H(y\pm h)-\partial_z H(y)}{h}\right\|_{L^2_z}^2\dd y .
$$
This proves the second line of \eqref{var}. The estimates are locally uniform in the other parameters, so the weak derivatives are locally square integrable in all variables.

For $y=s$, $\partial_s d=-d$. Substitution in \eqref{var} gives
\begin{align*}
 \frac12\partial_s\|j\|_{L^2_z}^2
  &=\frac1{r^4}\int_\R
      (\lambda_+\partial_s O_- -\lambda_-\partial_s O_+)\dz\\
  &=\frac d{r^4}\int_\R|\lambda|\phi(H)\dz=\mathcal D .
\end{align*}
Since $\partial_s O_\pm=\mp d\phi(O_\pm)$ and $\phi(H)\ge c>0$,
$$
 |\partial_s^2 O_\pm|
 \le d|\phi(O_\pm)|+d^2|\phi'(O_\pm)|\,|\phi(O_\pm)|\le Cd,
$$
$$
 \partial_s\mathcal D\ge\|\partial_s j\|_{L^2_z}^2-
    \frac{Cd}{r^4}\int_\R|\lambda|\dz
 \ge\|\partial_s j\|_{L^2_z}^2-C\mathcal D .
$$
Together with the first variation in $s$, this proves \eqref{kprime}.
\end{proof}

We now combine the radial variation in \eqref{var} with the axial diffusion of $\Gamma_L$.
For fixed $s$ the cutoff gives $j=0$ at large $r$. At small $r$,
$|\Gamma_L|\le C(I)r^2$ and $0$ is admissible as soon as $|\Gamma_L|\le \frac{d}{2}$.
Also $j=0$ for $|z|>3L$. Hence $j$ is supported in a compact set
away from the axis. Define the energy including its contact contribution by
\begin{equation}\label{js}
 \begin{aligned}
 \mathcal F_s
   &=\sup_{t\in I}\|j(t)\|_{L^2}^2+\int_I\|\nabla j\|_{L^2}^2\dt\\
   &\quad+\frac{2\alpha(N)e^{-s}}{M^2}\int_I\int
    |\partial_z j|\,|\nabla\Gamma_L|^2\frac{\dx\dt}{r^2}.
 \end{aligned}
\end{equation}

\begin{prop}[Dissipation at a fixed obstacle width]\label{sec:curved-energy}
\statementbookmark{Proposition}{Dissipation at a fixed obstacle width}
For each time and level, define the transport functional on
$W\in H^1_{\rm loc}((0,\infty)\times\R)$ by the first line of
\begin{equation}\label{Jpair}
 \begin{aligned}
 \mathcal J_s(W)
 &:=\int H\big((\partial_z W)\partial_\rho j
                         -(\partial_\rho W)\partial_z j\big)\drho\dz\\
 &=\int W\big((\partial_\rho H)\partial_z j+r^2j\partial_\rho j\big)\drho\dz .
 \end{aligned}
\end{equation}
In the second line, $\partial_\rho H$ is multiplied by
$\partial_z j=-r^{-2}\partial_z^2H$, which vanishes off the contact
sets by Lemma~\ref{sec:curved}. For every $s\ge0$,
\begin{equation}\label{jtest}
 \mathcal F_s\le C_0+C\sup_{\tau\in I}
 \left|\int_{t_0}^\tau\mathcal J_s\ur\dt\right| .
\end{equation}
\end{prop}

\begin{proof}
In the axial variable the contact sets give an equality. On $\{H=O_\pm\}$, tangency gives $\partial_z(H-O_\pm)=0$. This derivative is locally Lipschitz in $z$, so its derivative vanishes almost everywhere on its zero set. Consequently
$$
 \partial_z^2H=\partial_z^2O_\pm\quad\text{a.e. on }\{H=O_\pm\}.
$$
Since $\lambda=-\partial_z^2H$ and $\lambda_\pm$ are supported on the corresponding contact sets, we get
$$
 \int_\R(\lambda_+\partial_z^2O_--\lambda_-\partial_z^2O_+)\dz
 =\int_\R\lambda\,\partial_z^2H\dz=-\|\partial_z^2H\|_{L^2_z}^2 .
$$
Combining this identity with \eqref{var} in $t,r$ gives, in distributions,
\begin{align*}
 &\frac12\left(\partial_t-\partial_r^2+\frac1r\partial_r\right)
             \|\partial_z H\|_{L^2_z}^2
       +\|\partial_r\partial_z H\|_{L^2_z}^2+\|\partial_z^2 H\|_{L^2_z}^2\\
 &\qquad\le\int_\R\lambda_+
   \left(\partial_t-\Delta+\frac2r\partial_r\right)O_-\dz
   -\int_\R\lambda_-
   \left(\partial_t-\Delta+\frac2r\partial_r\right)O_+\dz .
\end{align*}
The two chain rules and the curvature bounds in \eqref{flow} give
$$
 \left(\partial_t-\Delta+\frac2r\partial_r\right)O_\pm
 =F_{\pm d}'(\Gamma_L)(Q-b\cdot\nabla\Gamma_L)
     -F_{\pm d}''(\Gamma_L)|\nabla\Gamma_L|^2 ,
$$
$$
 \lambda_+ F_{-d}''(\Gamma_L)-\lambda_- F_d''(\Gamma_L)
 \ge\frac{c d}{M^2}(\lambda_++\lambda_-)=\frac{c d}{M^2}|\lambda| .
$$
On $\{H=O_\pm\}$ one has $\nabla H=F_{\pm d}'(\Gamma_L)\nabla\Gamma_L$
almost everywhere, so
$$
 \big(\lambda_+F_{-d}'(\Gamma_L)-\lambda_-F_d'(\Gamma_L)\big)\nabla\Gamma_L
    =\lambda\nabla H .
$$
Bounding the coefficient of $Q$ by $C|\lambda|$ yields
\begin{equation}\label{localenergy}
 \begin{aligned}
 &\frac12\left(\partial_t-\partial_r^2+\frac1r\partial_r\right)
                          \|\partial_z H\|_{L^2_z}^2
 +\|\partial_r\partial_z H\|_{L^2_z}^2+\|\partial_z^2 H\|_{L^2_z}^2\\
 &\qquad+\frac{c d}{M^2}\int_\R|\lambda||\nabla\Gamma_L|^2\dz\\
 &\qquad\le -\int_\R\lambda\, b\cdot\nabla H\dz
       +C\int_\R|\lambda||Q|\dz .
 \end{aligned}
\end{equation}
We may test \eqref{localenergy} by $r^{-3}$ using a smooth compactly
supported weight equal to $r^{-3}$ near the support of $j$. In particular
$$
 \frac12\int_0^\infty \|\partial_z H\|_{L^2_z}^2\frac{\dr}{r^3}
 =\frac12\|j\|_{L^2}^2,\qquad
 \int_0^\infty \|\partial_z^2 H\|_{L^2_z}^2\frac{\dr}{r^3}
   =\|\partial_z j\|_{L^2}^2 .
$$
Two integrations by parts and $\partial_z H=-r^2j$ give
\begin{align*}
 &\frac12\int_0^\infty\left(-\partial_r^2+\frac1r\partial_r\right)
               \|\partial_z H\|_{L^2_z}^2\frac{\dr}{r^3}\\
 &\qquad=\frac{-12+4}2\int_0^\infty\|\partial_z H\|_{L^2_z}^2\frac{\dr}{r^5}
 =-4\int_0^\infty \|j\|_{L^2_z}^2\frac{\dr}{r},
\end{align*}
\begin{align*}
 &\int_0^\infty\|\partial_r\partial_z H\|_{L^2_z}^2\frac{\dr}{r^3}
 =\int_0^\infty r\,\left\|\partial_r j+\frac{2j}{r}\right\|_{L^2_z}^2\dr\\
 &\qquad=\|\partial_r j\|_{L^2}^2+4\int_0^\infty\|j\|_{L^2_z}^2\frac{\dr}{r}
    +2\int_0^\infty\partial_r\|j\|_{L^2_z}^2\dr .
\end{align*}
The last integral vanishes, leaving exactly $\|\partial_r j\|_{L^2}^2$
in the sum. The cutoff error satisfies
$$
 C\int |\lambda||Q|\,\frac{\dr\dz}{r^3}
 = C\int |\partial_z j|\frac{|Q|}{r^2}\dx
 \le \frac14\|\partial_z j\|_{L^2}^2+C\left\|\frac{Q}{r^2}\right\|_{L^2}^2 .
$$

To obtain \eqref{Jpair}, move $\partial_z,\partial_\rho$ off $W$ and use
$$
 -\partial_z(H\partial_\rho j)+\partial_\rho(H\partial_z j)
   =(\partial_\rho H)\partial_z j-(\partial_z H)\partial_\rho j .
$$
To identify the transport term in \eqref{localenergy}, use
$\lambda=r^2\partial_z j$, $\partial_z H=-r^2j$ and $\dr=r\drho$.
Then
$$
 \int\lambda\, b\cdot\nabla H\frac{\dr\dz}{r^3}
 =\int\left(\frac{u^r}{r}(\partial_\rho H)\partial_z j
              -\frac12 r^2u^z\partial_z(j^2)\right)\drho\dz .
$$
The divergence condition $\partial_z(r^2 u^z)=-\partial_\rho(ru^r)$
changes the second term into
\begin{align*}
 -\frac12\int r^2u^z\partial_z(j^2)\drho\dz
 &=-\frac12\int\partial_\rho(ru^r)j^2\drho\dz\\
 &=\int \frac{u^r}{r}\,r^2 j\partial_\rho j\drho\dz .
\end{align*}
Thus the sum equals $\mathcal J_s\left(u^r/r\right)$ by the second line of
\eqref{Jpair}. These integrations by parts follow by local smooth approximation.
Indeed, $\partial_z H$ is bounded on the compact support of $j$ since $\partial_z^2H$ is bounded and $\partial_z H$ vanishes on the tails. Thus $j$ is bounded there for fixed $s,I,L$. By \eqref{var}, $j\in H^1_{\rm loc}$, and $H$ is locally Lipschitz.
The mixed derivatives of $j$ cancel in distributions, and both $(\partial_\rho H)\partial_z j$ and $r^2j\partial_\rho j$ belong to $L^2$ on this support. This also justifies approximation of $W$ in $H^1_{\rm loc}$.

Substituting $\lambda=r^2\partial_z j$ in \eqref{localenergy} yields
$$
 \frac12\frac{\dd}{\dd t}\|j\|_{L^2}^2+\frac34\|\nabla j\|_{L^2}^2
 +\frac{c d}{M^2}\int |\partial_z j||\nabla \Gamma_L|^2\frac{\dr\dz}{r}
 \le-\mathcal J_s\ur+C\left\|\frac{Q}{r^2}\right\|_{L^2}^2 .
$$
The time derivative is understood in distributions. The integrated
quantity is continuous by the Lipschitz estimate for $\|\partial_z H\|_{L^2_z}^2$ and compact
radial support at a fixed level. The initial value satisfies
$$
 \|j(t_0)\|_{L^2}\le\|J_L(t_0)\|_{L^2}
 \le \|J(t_0)\|_{L^2}+C\left\|\frac{\Gamma(t_0)}{r^2}\right\|_{L^2}
$$
uniformly in $L\ge1$. Integrate up to each $\tau\in I$ for the supremum
and up to $t_N$ for the dissipation. By \eqref{approx} this proves
\eqref{jtest}. The compact support and local regularity bounds used in
the integrations by parts may depend on $I,L,s$. Only the initial norm
and the integral of $\left\|Q/r^2\right\|_{L^2}^2$ enter the constant $C_0$ here.

To integrate in $s$, we also need jointly measurable spatial derivatives.
For the spatial derivatives of $H$ and $j$, take limits of difference quotients in $r$ and $z$ with step $\frac{1}{n}$, assigning zero where a limit fails to exist.
For each fixed $s$ these representatives give the weak derivatives almost everywhere, by \eqref{var} and absolute continuity on almost every coordinate line.
Time continuity of $\|j(t)\|_{L^2}^2$ allows the supremum in \eqref{js} to be taken over a countable dense subset of $I$.
Thus $s\mapsto\mathcal F_s$ is measurable.

To check finiteness before summing in $s$, use the first line of
\eqref{Jpair}. On a constant line $j=0$, so $\partial_\rho j$ and
$\partial_z j$ vanish almost everywhere on the union of those lines.
On every other line $|H|\le\|\Gamma(t,r,\cdot)\|_{L^\infty_z}$ and hence
\begin{align*}
 &\int_I\left|\mathcal J_s\ur\right|\dt\\
 &\qquad\le
 \left(\int_I\int\|\Gamma(t,r,\cdot)\|_{L^\infty_z}^2
                 \left|\nabla\ur\right|^2\frac{\dx\dt}{r^2}\right)^{\frac{1}{2}}
 \left(\int_I\|\nabla j\|_{L^2}^2\dt\right)^{\frac{1}{2}}.
\end{align*}
The first factor is finite by $\|\Gamma(t,r,\cdot)\|_{L^\infty_z}\le r\|u(t)\|_{L^\infty}$
and \eqref{ell}. Young's inequality in \eqref{jtest} gives
$\sup_{s\ge0}\mathcal F_s<\infty$ for this fixed interval, with no
uniformity in $N$ required here.
\end{proof}

In the second form of \eqref{Jpair}, the term $j\partial_\rho j$
requires a bound on $\int j^2\drho\dz$, since \eqref{js} controls
$\int|\partial_\rho j|^2\drho\dz$ after time integration. For
$(\partial_\rho H)\partial_z j$ we need a bound on the contact sets.
We obtain both estimates after integration in $s$ with weight
$e^{-\delta s}$, where $\delta=\frac{1}{1000}$. Set
$$
 F_*=\int_0^\infty e^{-\delta s}\mathcal F_s\dd s,\qquad
 K_*=\int_0^\infty e^{-\delta s}\int_I\!\int_\R \mathcal D\drho\dt\,\dd s .
$$
Here $\rho=\log r$ and
$\mathcal D=\mathcal D(t,e^\rho;s)$ is the contact integral in
\eqref{kprime}.

\begin{prop}[Summation over the obstacle widths]\label{curve:sum}
\statementbookmark{Proposition}{Summation over the obstacle widths}
The weighted mass and the contact integral satisfy
\begin{equation}\label{kstar}
 K_*+\int_0^\infty e^{-\delta s}\int_I\int j^2\frac{\dx\dt}{r^2}\,\dd s
 \le C F_*+\cH ,
\end{equation}
\begin{equation}\label{contactfinal}
 2\alpha(N)\int_0^\infty e^{-(1+\delta)s}
 \int_I\int\left(1+\frac{|\partial_\rho H|}{M}\right)
         |\partial_z j|\frac{\dx\dt}{r^4}\,\dd s
 \le C F_* .
\end{equation}
\end{prop}
\begin{proof}
Every nonconstant line has $r\ge c(I,\alpha(N))e^{-\frac{s}{2}}$ with $0<c(I,\alpha(N))\le1$, since
$|\Gamma_L|\le C(I)r^2$ and $0$ is admissible for $|\Gamma_L|\le \frac{d}{2}$.
At the contacts the gap estimate in \eqref{flow} gives
\begin{align*}
 c d\int_\R|\partial_z j|\dz
 &\le\int_\R(\Gamma_L-H)\partial_z j\dz
 =r^2\int_\R (J_L-j)j\dz\\
 &\le 2r^2\|J_L\|_{L^2_z}^2 .
\end{align*}
Thus $\mathcal D+\|j\|_{L^2_z}^2\le C\|J_L\|_{L^2_z}^2$ on this range, and both
terms vanish on constant lines. For fixed $I,L$ the right side is bounded up
to $r=0$ and vanishes for $r>2L$. With $\rho=\log r$ this gives
$$
 \int_I\int_\R\left(\mathcal D+\|j\|_{L^2_z}^2\right)\drho\dt
 \le C(I,L)\int_{c(I,\alpha(N))e^{-\frac{s}{2}}}^{2L}\frac{\dr}{r}
 \le C(I,L,\alpha(N))(1+s) .
$$
In particular $K_*<\infty$ before we estimate it in terms of $F_*$.

Integrate \eqref{kprime} against $e^{-\delta s}$ using a smooth cutoff $\xi$
equal to $1$ on $[2\eta,S]$, increasing from $0$ on $[\eta,2\eta]$ and
decreasing to $0$ on $[S,S+1]$ with bounded derivative there.
Integration by parts gives
$$
 \int_0^\infty \xi e^{-\delta s}\|\partial_s j\|_{L^2_z}^2\dd s
 \le (C+\delta)\int_0^\infty\xi e^{-\delta s} \mathcal D\dd s
       -\int_0^\infty (\partial_s\xi) e^{-\delta s} \mathcal D\dd s .
$$
The contribution of $\partial_s\xi$ at the lower end is nonpositive.
After integration in $\rho,t$ the upper contribution tends to zero as
$S\to\infty$ by the preceding linear growth bound. Fatou's lemma as
$S\to\infty$, $\eta\downarrow0$ gives
\begin{equation}\label{dot}
 \int_0^\infty e^{-\delta s}\int_I\int|\partial_s j|^2
            \frac{\dx\dt}{r^2}\,\dd s\le C K_* .
\end{equation}

It remains to bound $K_*$ by $F_*$. The estimate \eqref{dot} controls $\partial_s j$ in terms of $K_*$, whereas the energy controls $\partial_\rho j$. We pair these derivatives using the inequality
$$
 (\partial_s H)(\rho)\,q\le d\phi(H(\rho))|q|
 \quad(q\in\R).
$$
There is equality for $q=\partial_z j(\rho)$. For $q=\partial_z j(\rho+h)$ both coefficients are still evaluated at $\rho$, so we need only account for the change in $\phi(H)$ separately. This avoids differentiating the contact sets. Translating the weight $r^{-2}=e^{-2\rho}$ will give the factor $2$ in the identity below.
Fix $(t,s)$ outside a null set. We vary $\rho$ at this
fixed width, writing $j(\rho)=j(t,e^\rho,z;s)$ and similarly for $H$. By \eqref{hs},
\eqref{var} and Fubini, for almost every $\rho$,
$$
 \begin{gathered}
 |\partial_s H|\le d\phi(H),\qquad
 (\partial_s H)\partial_z j=d\phi(H)|\partial_z j|,\\
 \partial_s H\in H^1_{\rm loc}(\R_z),\qquad
 \partial_z\partial_s H=-r^2\partial_s j .
 \end{gathered}
$$
The last identity follows by commuting weak derivatives of $H$.
In the contact identity keep $\partial_s H$ at the original radius.
For either sign of $h$ we have
$$
 \begin{aligned}
 &d\phi(H(\rho+h))|\partial_z j(\rho+h)|-d\phi(H(\rho))|\partial_z j(\rho)|\\
 &\quad\ge \partial_s H(\rho)\,\partial_z\big(j(\rho+h)-j(\rho)\big)\\
 &\qquad{}+d\big[\phi(H(\rho+h))-\phi(H(\rho))\big]|\partial_z j(\rho+h)|.
 \end{aligned}
$$
Indeed the difference between the two sides is
$d\phi(H(\rho))|\partial_z j(\rho+h)|-\partial_s H(\rho)\partial_z j(\rho+h)\ge0$.
Integrate with weight $r^{-2}=e^{-2\rho}$ in $\drho\dz$. The
integration by parts in $z$ has no boundary term since both copies of
$j$ vanish on the tails. In the terms containing $|\partial_z j(\rho+h)|$
translate $\rho+h$ back to $\rho$. We obtain
\begin{align*}
 (e^{2h}-1)\int_\R\mathcal D\drho
 &\ge\int\big(j(\rho+h)-j(\rho)\big)\partial_s j(\rho)\drho\dz\\
 &\quad+d e^{2h}\int\big[\phi(H(\rho))-\phi(H(\rho-h))\big]
                \frac{|\partial_z j|}{r^2}\drho\dz .
\end{align*}
By \eqref{var} and compact support at fixed $s$,
$$
 \frac{j(\rho+h)-j(\rho)}{h}\longrightarrow\partial_\rho j
 \quad\text{in }L^2(\drho\dz),\qquad
 \partial_s j\in L^2(\drho\dz)
$$
where the second assertion follows from \eqref{dot}.
On the compact support of $\partial_z j$ the quotients of
$\phi(H)$ are uniformly bounded by Lemma~\ref{sec:curved}.
They converge almost everywhere to $\phi'(H)\partial_\rho H$.
Dominated convergence therefore applies in the last integral.
Division by $h$ gives opposite inequalities for $h>0$ and $h<0$.
Both sides have two-sided limits, so
$$
 2\int_\R\mathcal D\drho
 =\int(\partial_\rho j)\partial_s j\drho\dz
 +d\int\phi'(H)(\partial_\rho H)\frac{|\partial_z j|}{r^2}\drho\dz .
$$
In particular, the first term involves only the two derivatives controlled by \eqref{js} and \eqref{dot}. The second is supported on the contacts, where the curvature term in \eqref{js} is available.
We use $|\phi'(H)|\le \frac{C}{M}$ and, on $\{\partial_z j\ne0\}$,
$|\partial_\rho H|\le Cr|\nabla\Gamma_L|$.
We estimate the two terms separately after integrating in $t,s$. Since
$\partial_\rho j=r\partial_r j$, \eqref{js} and \eqref{dot} give
\begin{align*}
 &\int_0^\infty e^{-\delta s}\int_I\int
     |\partial_\rho j|\,|\partial_s j|\frac{\dx\dt}{r^2}\,\dd s\\
 &\quad\le
    \left(\int_0^\infty e^{-\delta s}\int_I\|\partial_r j\|_{L^2}^2\dt\dd s\right)^{\frac{1}{2}}
    \left(\int_0^\infty e^{-\delta s}\int_I\int
          |\partial_s j|^2\frac{\dx\dt}{r^2}\dd s\right)^{\frac{1}{2}}
    \le C\sqrt{F_*K_*}.
\end{align*}
The bound $\phi(H)\ge c$ in the definition of $\mathcal D$ gives
$$
 2\alpha(N)\int_0^\infty e^{-(1+\delta)s}\int_I\int
              |\partial_z j|\frac{\dx\dt}{r^4}\dd s\le C K_* .
$$
Consequently, by Cauchy--Schwarz and \eqref{js},
\begin{align*}
 &\frac{2\alpha(N)}M\int_0^\infty e^{-(1+\delta)s}\int_I\int
          |\partial_\rho H|\,|\partial_z j|\frac{\dx\dt}{r^4}\dd s\\
 &\qquad\le C\sqrt{K_*}
 \left(\frac{2\alpha(N)}{M^2}\int_0^\infty e^{-(1+\delta)s}
     \int_I\int|\partial_z j||\nabla\Gamma_L|^2\frac{\dx\dt}{r^2}\,\dd s\right)^{\frac{1}{2}}
 \le C\sqrt{F_*K_*}.
\end{align*}
Combining the two estimates yields
$$
 2K_*\le C\sqrt{F_*K_*},\qquad K_*\le C F_* .
$$
The last two bounds on the contact integrals now give \eqref{contactfinal}.

Finally, \eqref{jcon}, \eqref{approx} and \eqref{basic} imply
$$
 \int_I\int |j(t,r,z;0)|^2\frac{\dx\dt}{r^2}
 \le e^{2N}\int_I\|J_L\|_{L^2}^2\dt
 \le C_0 e^{2N}(1+e^{\frac{5N}{2}})\le\cH .
$$
Since $\partial_s\|j\|_{L^2_z}^2=2\mathcal D$, integration by parts
in $s$ gives
$$
 \int_0^\infty e^{-\delta s}\int_I\int j^2\frac{\dx\dt}{r^2}\,\dd s
 =\frac1\delta\int_I\int |j(t,r,z;0)|^2\frac{\dx\dt}{r^2}
       +\frac2\delta K_* .
$$
The boundary term at infinity vanishes by the linear growth bound
at the start of the proof. This proves \eqref{kstar}.
\end{proof}

\section{Velocity recovery and closure of the first proof}
\label{sec:velocity-obstacle}
At each projection width we have two ways to estimate the transport
terms. In \eqref{twoforms} and \eqref{Jpair} the derivatives fall either
on $u^r/r$ or on the other factors in the integrals. We shall use the
first choice for the part of the velocity with a controlled gradient
and the second for the part with a pointwise bound on $r^2\left(u^r/r\right)$.
We use the representation of $u^r/r$ and the bounds in Lemma~\ref{wl1.1} throughout this section.

Fix a nonnegative even $\varphi\in C_c^\infty(-1,1)$ with integral one.
For $h>0$ let
$$
 \varphi_h(z)=\frac1h\varphi\left(\frac zh\right),\qquad
 S_h g(r,z)=(\varphi_h*_z g)(r,z)=\int_\R\varphi(y)g(r,z-hy)\dd y ,
$$
where $*_z$ denotes convolution in $z$. For any width $a>0$ choose
$w_a$ as in Lemma~\ref{line}, so that
$$
 \partial_z w_a=r^2(\Omega-\mathcal P_a\Omega),\qquad |w_a|\le a .
$$
For $0<\sigma<a$ we therefore have
$$
 r^2(\mathcal P_\sigma\Omega-\mathcal P_a\Omega)
   =\partial_z(w_a-w_\sigma),\qquad |w_a-w_\sigma|\le a+\sigma .
$$
In the next lemma the first estimate uses this last bound when $f$ is
the difference of the two projections. The second gains a factor of
$\varepsilon^2$ from the averaging length $\varepsilon r$.

\begin{lemma}[Averaging at a fraction of the radius]\label{kernel}
\statementbookmark{Lemma}{Averaging at a fraction of the radius}
Suppose $f,\partial_z f\in L^2$ and
$$
              r^2 f=\partial_z w,\qquad w\in L^\infty .
$$
For $0<\varepsilon\le1$ we have
\begin{gather}
 \|r^2S_{\varepsilon r}\pot{f}\|_{L^\infty}
 \le C\varepsilon^{-2}\|w\|_{L^\infty},\label{low}\\
 \int_\R\!\int_\R |\nabla[(1-S_{\varepsilon r})\pot{f}]|^2\drho\dz
 \le C\varepsilon^2\|\partial_z f\|_{L^2}^2 .\label{high}
\end{gather}
Here $\rho=\log r$ and $\nabla=(\partial_r,\partial_z)$ on scalars.
\end{lemma}

\begin{proof}
First suppose $w$ is smooth and compactly supported away from $r=0$.
Lift $r=|x'|$ to four horizontal variables. In $\R^4\times\R$,
$$
 \Delta_5\pot{f}=\partial_z^2\left(\frac{w}{|x'|^2}\right).
$$
The Newton kernel is a constant multiple of
$\Phi(x',z)=(|x'|^2+z^2)^{-\frac{3}{2}}$.
We transfer both derivatives in the sense of distributions. In particular, near the singularity we use
$$
 \varphi_{\varepsilon r}*_z\partial_z^2\Phi
 =(\partial_z^2\varphi_{\varepsilon r})*_z\Phi .
$$
The right side is locally integrable, as verified below. This identity retains the full distributional derivative at the origin. We obtain
$$
 \left|S_{\varepsilon r}\pot{f}(r,z)\right|\le C \|w\|_{L^\infty}
 \int_{\R^4\times\R}\frac{1}{|y'|^2}
   \left|(\varphi_{\varepsilon r}*_z\partial_z^2\Phi)
              (x'-y',z-\zeta)\right|\dd y'\dd\zeta .
$$
For $x'\ne y'$, placing both derivatives on $\varphi_{\varepsilon r}$ or on $\Phi$ and applying Young's inequality in $z$ gives
$$
 \|(\varphi_{\varepsilon r}*_z\partial_z^2\Phi)(x'-y',\cdot)\|_{L^1_z}
 \le C\min\left\{\frac{1}{(\varepsilon r)^2|x'-y'|^2},
                         \frac{1}{|x'-y'|^4}\right\}.
$$
Since $|x'|=r$, scaling and local integrability at the two distinct singularities in $\R^4$ give
$$
 \int_{|y'|\le2r}\frac{\dd y'}{|y'|^2|x'-y'|^2}\le C,\qquad
 \int_{|y'|>2r}\frac{\dd y'}{|y'|^2|x'-y'|^4}\le Cr^{-2}.
$$
Using the first kernel bound on $|y'|\le2r$ and the second outside gives \eqref{low} since $1+\varepsilon^{-2}\le2\varepsilon^{-2}$.

For general $w$, first cut off in $r$ by $0\le\eta\le1$ smooth and compactly supported in $(0,\infty)$, then in $z$ by $\beta_L(z)=\beta\left(\frac{z}{L}\right)$ with $0\le\beta\le1$ smooth, compactly supported and equal to one near zero. For fixed $\eta$,
$$
 \|r^{-2}\eta(\partial_z^i\beta_L)w\|_{L^2}
 \le C_\eta L^{\frac{1}{2}-i}\|w\|_{L^\infty},\qquad i=1,2 .
$$
Hence $r^{-2}\partial_z(\eta\beta_L w)\to\eta f$ in $L^2$ together with its axial derivative as $L\to\infty$. Mollifying on each fixed support before taking this limit and then exhausting $(0,\infty)$ gives smooth approximants without increasing $\|w\|_{L^\infty}$.
By \eqref{ell} the potentials converge in $L^6$. So do their averages, since $S_{\varepsilon r}$ is an $L^6_z$ contraction at every $r$. Passing to an almost everywhere convergent subsequence proves \eqref{low}.

To prove \eqref{high} we estimate axial translations.
For a general function $g$ with $\partial_z g(r,\cdot)\in L^2_z$, we have
$$
 \|g(r,\cdot-hy)-g(r,\cdot)\|_{L^2_z}
   \le |hy|\,\|\partial_z g(r,\cdot)\|_{L^2_z}.
$$
For smooth $g$, differentiation of the averaging length $\varepsilon r$
and the identity $\int y\varphi(y)\dd y=0$ give
\begin{align*}
 &\partial_z[(1-S_{\varepsilon r})g]=(1-S_{\varepsilon r})\partial_z g,\\
 &\partial_r[(1-S_{\varepsilon r})g]=(1-S_{\varepsilon r})\partial_r g\\
 &\qquad+\varepsilon\int y\varphi(y)
 [\partial_z g(r,z-\varepsilon r y)-\partial_z g(r,z)]\dd y .
\end{align*}
Consequently
$$
 \|\nabla[(1-S_{\varepsilon r})g](r,\cdot)\|_{L^2_z}
 \le C\varepsilon r
 \left(\|\partial_r\partial_z g(r,\cdot)\|_{L^2_z}
       +\|\partial_z^2 g(r,\cdot)\|_{L^2_z}\right).
$$
Square and integrate in $\frac{\dr}{r}$, then take $g=\pot{f}$ by approximation. The second derivative estimate in \eqref{ell} gives \eqref{high}.
\end{proof}

We choose the projection width in \eqref{prox} to decrease at the same rate
as the obstacle width in \eqref{obst}. Fix $K>1$ independently
of $N$. As in Section~\ref{sec:obstacles}, take $\delta=\frac{1}{1000}$.
At level $s\ge0$ choose the width $a$ and define the total projected
energy $Y$ by
\begin{equation}\label{vel:levels}
 \begin{gathered}
 a=2K\alpha(N)^2e^{-s},\qquad
 Y=\int_0^\infty e^{-\delta s}
       \mathcal E_a(\Omega)\dd s .
 \end{gathered}
\end{equation}
Thus, if $\mathcal P_a\Omega$ is the test at level $s$, then
$\mathcal P_{ae^{-n}}\Omega$ is the test at level $s+n$.
On $r<e^{-N}$, \eqref{jcon} gives $|\Gamma_L^2-H^2|/a\le\frac{4}{K}$.
The factor $e^{-s}$ in the numerator cancels the one in $a$, so the gain in Lemma~\ref{vel:source} is uniform in $s$.

For a function $g$ of $(s,t,r,z)$ and a spatial
region $A$, set
$$
 \|g\|_{*,A}^2=\int_0^\infty e^{-\delta s}\int_I\!\!\int_A
    |g|^2\frac{\dx}{r^2}\dt\dd s,\qquad
 \|g\|_*=\|g\|_{*,\R^3}.
$$

\begin{prop}[Velocity at the tested level]\label{vel:decomp}
\statementbookmark{Proposition}{Velocity at the tested level}
For each $s\ge0$ and integer $k\ge0$ put
$$
 f_{s,k}=\mathcal P_{ae^{-k-1}}\Omega-\mathcal P_{ae^{-k}}\Omega,\qquad
 W_k=S_{re^{-\frac{k}{8}}}\pot{f_{s,k}} .
$$
The average $W_k$ depends on $s$ through $f_{s,k}$. In this section
$V$ denotes the remainder, also depending on $s$, in
$$
 \frac{u^r}r=V+\sum_{k=0}^\infty W_k .
$$
Then
\begin{gather*}
 \|\nabla V\|_{*,\,e^{-12N}<r<e^{-N}}\le C\sqrt{NY},\\
 |r^2W_k|\le C a e^{-\frac{3k}{4}},\qquad
 \|\nabla W_k\|_{*,\,e^{-12N}<r<e^{-N}}
 \le C e^{\frac{\delta k}{2}}\sqrt{NY} .
\end{gather*}
Moreover, for $n\ge0$,
\begin{gather*}
 \int_0^\infty e^{-\delta s}a\int_I\!\!\int
       |\partial_z\mathcal P_a\Omega|\frac{\dx}{r^4}\dt\dd s
 \le CY,\\
 \|\mathcal P_{ae^{-n}}\Omega-\mathcal P_a\Omega\|_*
 \le C\sqrt n\,e^{\frac{\delta n}{2}}\sqrt Y .
\end{gather*}
\end{prop}

\begin{proof}
A shift of level from $s$ to $s+n$ gives, for $n\ge0$,
$$
 \int_0^\infty e^{-\delta s}\mathcal E_{ae^{-n}}(\Omega)\dd s
 =e^{\delta n}\int_n^\infty e^{-\delta v}
     \mathcal E_{2K\alpha(N)^2e^{-v}}(\Omega)\dd v
 \le e^{\delta n}Y .
$$
By \eqref{contact} and \eqref{k}, Cauchy--Schwarz and the preceding
bound with $n=\log 2$,
\begin{equation}\label{ktv}
 \begin{aligned}
 &\int_0^\infty e^{-\delta s}a\int_I\!\!\int
       |\partial_z\mathcal P_a\Omega|\frac{\dx\dt}{r^4}\dd s\\
 &\quad=\int_0^\infty e^{-\delta s}\int_I\!\!\int_\R
             \mathcal V_a(\Omega)\drho\dt\dd s\\
 &\quad\le C\left(Y+
 \sqrt{Y}\left[\int_0^\infty e^{-\delta s}
               \mathcal E_{\frac{a}{2}}(\Omega)\dd s\right]^{\frac{1}{2}}\right)
 \le C(1+2^{\frac{\delta}{2}})Y .
 \end{aligned}
\end{equation}
The contact identities \eqref{nest} and \eqref{layer} imply
$$
 \begin{aligned}
 \|\mathcal P_{ae^{-n}}\Omega-\mathcal P_a\Omega\|_{L^2_z}^2
 &\le\|\mathcal P_{ae^{-n}}\Omega\|_{L^2_z}^2-\|\mathcal P_a\Omega\|_{L^2_z}^2\\
 &=2\int_0^n\mathcal V_{ae^{-y}}(\Omega)\dd y .
 \end{aligned}
$$
Integrate in $(s,t,\rho)$ with weight $e^{-\delta s}$. Applying
\eqref{ktv} after the shift $s\mapsto s+y$ gives
\begin{equation}\label{flatdiff}
 \|\mathcal P_{ae^{-n}}\Omega-\mathcal P_a\Omega\|_*^2
   \le CY\int_0^n e^{\delta y}\dd y\le C n e^{\delta n}Y .
\end{equation}

The decomposition rests on the telescoping identity
\begin{equation}\label{parts}
 \Omega=\mathcal P_a\Omega+\sum_{k=0}^\infty
          \big(\mathcal P_{ae^{-k-1}}\Omega-\mathcal P_{ae^{-k}}\Omega\big).
\end{equation}
Indeed $\mathcal P_a\Omega\to\Omega$ in $L^2_z$ on every line as $a\downarrow0$,
by comparison in \eqref{prox} with compactly supported smooth functions
dense in $L^2_z$. The derivative bound
$\|\partial_z \mathcal P_a\Omega\|_{L^2_z}\le\|\partial_z\Omega\|_{L^2_z}$ gives weak convergence of the
derivatives and, by lower semicontinuity, convergence of their norms.
Thus the derivatives converge strongly as well. Integrating the squared
norms in $r\dr\dt$ is justified by domination by
$4(\|\Omega\|_{L^2_z}^2+\|\partial_z\Omega\|_{L^2_z}^2)$.

For the first term in \eqref{parts}, the trace bound in \eqref{ell} and the logarithmic length $11N$ of the annulus give
$$
 \|\nabla \pot{\mathcal P_a\Omega}\|_{*,\,e^{-12N}<r<e^{-N}}^2
 \le CN\int_0^\infty e^{-\delta s}
     \int_I\|\partial_z\mathcal P_a\Omega\|_{L^2}^2\dt\dd s
 \le CNY .
$$
The consecutive differences $f_{s,k}$ satisfy
\begin{gather*}
 r^2 f_{s,k}=\partial_z(w_{ae^{-k}}-w_{ae^{-k-1}}),\qquad
 |w_{ae^{-k}}-w_{ae^{-k-1}}|\le(1+e^{-1})a e^{-k},\\
 \begin{aligned}
 &\int_0^\infty e^{-\delta s}\int_I\|\partial_z f_{s,k}\|_{L^2}^2\dt\dd s\\
 &\quad\le 2\int_0^\infty e^{-\delta s}
       \big(\mathcal E_{ae^{-k}}(\Omega)+\mathcal E_{ae^{-k-1}}(\Omega)\big)\dd s
 \le C e^{\delta k}Y .
 \end{aligned}
\end{gather*}
The loss $e^{\delta k}$ prevents direct summation of the trace estimate.
For a general averaging length $\varepsilon r$, \eqref{low} and \eqref{high} give
$$
 \begin{gathered}
 |r^2 S_{\varepsilon r}\pot{f_{s,k}}|\le C a e^{-k}\varepsilon^{-2},\\
 \|\nabla[(1-S_{\varepsilon r})\pot{f_{s,k}}]\|_*
     \le C\varepsilon e^{\frac{\delta k}{2}}\sqrt Y .
 \end{gathered}
$$
Taking $\varepsilon=e^{-\frac{k}{8}}$ as in the definition of $W_k$ makes both bounds summable in $k$. In particular,
$$
 \|\nabla(\pot{f_{s,k}}-W_k)\|_*
          \le C e^{-(\frac{1}{8}-\frac{\delta}{2})k}\sqrt Y .
$$
Define
$$
 V=\pot{\mathcal P_a\Omega}+\sum_{k\ge0}(\pot{f_{s,k}}-W_k),\qquad
 \frac{u^r}r=V+\sum_{k\ge0}W_k .
$$
As $\frac{1}{8}-\frac{\delta}{2}>0$, the preceding bounds imply
\begin{equation}\label{vreg}
 \|\nabla V\|_{*,\,e^{-12N}<r<e^{-N}}
     \le C\left(\sqrt N+\sum_{k\ge0}e^{-(\frac{1}{8}-\frac{\delta}{2})k}\right)
                   \sqrt Y\le C\sqrt{NY}.
\end{equation}
For $W_k$, \eqref{low} and the triangle inequality give
\begin{equation}\label{wpiece}
\begin{gathered}
 |r^2 W_k|\le C a e^{-k}e^{\frac{k}{4}}=C a e^{-\frac{3k}{4}},\\
 \begin{aligned}
 \|\nabla W_k\|_{*,\,e^{-12N}<r<e^{-N}}
 &\le\|\nabla \pot{f_{s,k}}\|_{*,\,e^{-12N}<r<e^{-N}}
          +\|\nabla(\pot{f_{s,k}}-W_k)\|_*\\
 &\le C\sqrt N\,e^{\frac{\delta k}{2}}\sqrt Y .
 \end{aligned}
\end{gathered}
\end{equation}

To justify passage to the limit in the two transport integrals, start from
$$
 \pot{\mathcal P_{ae^{-m}}\Omega}=
   \pot{\mathcal P_a\Omega}+\sum_{k=0}^{m-1}(\pot{f_{s,k}}-W_k)
                    +\sum_{k=0}^{m-1}W_k,\qquad m\in\mathbb N .
$$
The bound \eqref{vreg} holds uniformly for the sum of the first two
terms on the right.
By \eqref{ell} and \eqref{parts}, with $N$ fixed,
$$
 \|\nabla(\ur-\pot{\mathcal P_{ae^{-m}}\Omega})\|_{*,\,e^{-12N}<r<e^{-N}}^2
 \le C e^{24N}
     \int_0^\infty e^{-\delta s}\int_I\|\Omega-\mathcal P_{ae^{-m}}\Omega\|_{L^2}^2\dt\dd s
 \longrightarrow 0.
$$
This identifies the gradient of the sum in the original pairings.
For $V$ we use only the gradient formula in \eqref{twoforms},
interpreted by continuity from the finite sums. The estimate for the
truncated velocity in the proof of Proposition~\ref{vel:transport} below justifies this limit.
For each fixed $s$ the potentials also converge in $L^2(I;L^6(\dx))$
by \eqref{ell}. The bound on $r^2 W_k$ gives local convergence of the series of averages.
No estimate of the sum of the separate gradient norms of $W_k$ is required.
\end{proof}

\begin{prop}[The two transport estimates]\label{vel:transport}\label{sec:transport-obstacle}
\statementbookmark{Proposition}{The two transport estimates}
For fixed $K,M$ and all sufficiently large $N$,
\begin{gather}
 F_*\le C\alpha(N)^2NY+\cH,\label{Fbound}\\
 \int_0^\infty e^{-\delta s}\sup_{\tau\in I}
 \left|\int_{t_0}^\tau\mathcal T_\chi\ur\dt\right|\dd s
 \le C K\alpha(N)^2\sqrt N\,Y+\cH .\label{newtransport}
\end{gather}
Here we use
$$
 F_*=\int_0^\infty e^{-\delta s}\mathcal F_s\dd s,\qquad
 g=\mathcal P_a\Omega\quad\text{in }\mathcal T_\chi
$$
with $\mathcal F_s$ as in \eqref{js} and $a$ as in \eqref{vel:levels}.
The constants $C$ are independent of $K$ and $M$.
\end{prop}

\begin{proof}
We first localize to the annulus where \eqref{vreg} applies.
Multiply the cutoff $\chi$ from \eqref{test} by a fixed smooth
function of $e^Nr$ with values in $[0,1]$, equal to one on $[0,\frac{1}{2}]$
and zero on $[1,\infty)$.
The product $\chi_1$ satisfies
$$
 \chi_1=\chi\quad(r\le \frac{e^{-N}}{2}),\qquad
 \chi_1=0\quad(r\ge e^{-N}),\qquad
 |\partial_\rho\chi_1|\le C .
$$
By \eqref{basic} and \eqref{ell},
\begin{equation}\label{vel:outer}
 \begin{aligned}
 &\int_I\!\!\int_{r>\frac{e^{-N}}{2}}
    \big(|\mathcal P_a\Omega|^2+|\nabla \ur|^2\big)\frac{\dx\dt}{r^2}\\
 &\qquad\le 4e^{2N}\int_I\big(\|\Omega\|_{L^2}^2+\|\nabla \ur\|_{L^2}^2\big)\dt
 \le C_0 e^{(2+\frac{5}{2})N}\le\cH .
 \end{aligned}
\end{equation}
Use \eqref{collar} where $\partial_\rho\chi$ is supported.
For $\chi_1$, the new contribution to the derivative is supported in
$\{r>e^{-N}/2\}$ and is controlled by \eqref{vel:outer}. Together with
$$
 \partial_\rho(\chi_1\mathcal P_a\Omega)
  =\chi_1 r\partial_r\mathcal P_a\Omega+(\partial_\rho\chi_1)\mathcal P_a\Omega
$$
and the definition of $Y$, these estimates give
\begin{equation}\label{testnorm}
 \begin{gathered}
 \|\partial_\rho(\chi_1\mathcal P_a\Omega)\|_*
  +\|\partial_\rho(\chi\mathcal P_a\Omega)\|_*
  +\|r\partial_z\mathcal P_a\Omega\|_*
  \le C\sqrt{Y+\cH}.
 \end{gathered}
\end{equation}

\smallskip
\noindent\emph{Estimate of the transport in the circulation equation.}
Let $H$ be the least minimizer in \eqref{obst} at width
$2\alpha(N)e^{-s}$, so that $j=-r^{-2}\partial_z H$.
For any radial cutoff $\zeta$ define
$$
 \mathcal J_s^\zeta(W)
   =\int\zeta H\big(\partial_z W \partial_\rho j-(\partial_\rho W)\partial_z j\big)\drho\dz .
$$
The first identity in \eqref{Jpair} gives
$$
 \mathcal J_s\ur=\mathcal J_s^{1-\chi_1}\ur+\mathcal J_s^{\chi_1}\ur .
$$
We specify how the series of Proposition~\ref{vel:decomp} enters
both transport integrals. On $\operatorname{supp}\chi_1$ we have
$|H|\le3\alpha(N)$ and $|w_a|\le2K\alpha(N)^2$. Put
$R_m=\left(u^r/r\right)-\pot{\mathcal P_{ae^{-m}}\Omega}$. By Cauchy--Schwarz,
the gradient formula in \eqref{twoforms}, \eqref{js} and \eqref{testnorm},
\begin{align*}
 &\int_0^\infty e^{-\delta s}\int_I
  \big(|\mathcal J_s^{\chi_1}(R_m)|+|\mathcal T_{\chi_1}(R_m)|\big)\dt\dd s\\
 &\quad\le C\left(\alpha(N)\sqrt{F_*}
           +K\alpha(N)^2\sqrt{Y+\cH}\right)
      \|\nabla R_m\|_{*,\,e^{-12N}<r<e^{-N}}\longrightarrow0 .
\end{align*}
The same bound applies to the difference between $V$ and its
partial sums. This justifies expanding finite sums first and passing
to the limit uniformly in the upper time endpoint, for fixed $N,L$.

On each line where $H$ is nonconstant, Lemma~\ref{sec:curved} gives
$$
 |H|\le\|\Gamma_L(r,\cdot)\|_{L^\infty_z}
        \le\|\Gamma(r,\cdot)\|_{L^\infty_z}.
$$
On the set of constant lines $\partial_z j=\partial_\rho j=0$ almost everywhere.
For the inner part, \eqref{ell} gives
\begin{align*}
 &\int_I\!\!\int_{r<e^{-10N}} \|\Gamma(t,r,\cdot)\|_{L^\infty_z}^2|\nabla \ur|^2\frac{\dx\dt}{r^2}\\
 &\quad\le C\int_I\|\partial_z\Omega\|_{L^2}^2
            \left(\int_0^{e^{-10N}} \|\Gamma(t,r,\cdot)\|_{L^\infty_z}^2\frac{\dr}r\right)\dt\\
 &\quad\le C_0 e^{-10N}e^{\frac{5N}{2}}e^{5N}\le\cH .
\end{align*}
Here we used \eqref{core-g}. On $r>e^{-N}/2$ use \eqref{vel:outer}
and $|\Gamma|\le\|\Gamma_0\|_{L^\infty}$. In view of
\begin{gather*}
 |\partial_z W \partial_\rho j-(\partial_\rho W)\partial_z j|
 \le |\nabla W|\,(|\partial_\rho j|^2+r^2|\partial_z j|^2)^{\frac{1}{2}},\\
 \int_I\!\!\int(|\partial_\rho j|^2+r^2|\partial_z j|^2)\frac{\dx\dt}{r^2}
 =\int_I\|\nabla j\|_{L^2}^2\dt ,
\end{gather*}
Cauchy--Schwarz and \eqref{js} give
$$
 \sup_{\tau\in I}\left|
          \int_{t_0}^\tau\mathcal J_s^{1-\chi_1}\ur\dt\right|
 \le C\sqrt{\cH\mathcal F_s} .
$$

On $\operatorname{supp}\chi_1$ the obstacle constraint gives
$|H|\le\alpha(N)+2\alpha(N)e^{-s}\le3\alpha(N)$. By \eqref{vreg},
\begin{align*}
 &\int_0^\infty e^{-\delta s}\sup_{\tau\in I}
       \left|\int_{t_0}^\tau\mathcal J_s^{\chi_1}(V)\dt\right|\dd s\\
 &\quad\le 3\alpha(N)\|\nabla V\|_{*,\,e^{-12N}<r<e^{-N}}
     \left(\int_0^\infty e^{-\delta s}
        \int_I\|\nabla j\|_{L^2}^2\dt\dd s\right)^{\frac{1}{2}}
 \le C\alpha(N)\sqrt{NY F_*}.
\end{align*}
For the remaining terms, integrate by parts in $z$ and $\rho$ to remove both derivatives from $W_k$.
Since $\partial_z H=-r^2j$ and $\partial_\rho\partial_z=\partial_z\partial_\rho$,
\begin{align*}
 \mathcal J_s^{\chi_1}(W_k)
 &=\int W_k\big[-\partial_z(\chi_1 H \partial_\rho j)+\partial_\rho (\chi_1 H \partial_z j)\big]\drho\dz\\
 &=\int W_k\big[\chi_1 r^2 j \partial_\rho j+
               \chi_1(\partial_\rho H)\partial_z j+(\partial_\rho \chi_1)H\partial_z j\big]\drho\dz .
\end{align*}
The cancellation holds in distributions by local $H^1$ approximation
as in \eqref{Jpair}. The first inequality in \eqref{wpiece} now gives
\begin{align*}
 &\int_I|\mathcal J_s^{\chi_1}(W_k)|\dt\\
 &\quad\le C a e^{-\frac{3k}{4}}
  \left(\int_I\!\!\int|j \partial_\rho j|\frac{\dx\dt}{r^2}+
          \int_I\!\!\int (|\partial_\rho H|+\alpha(N))\frac{|\partial_z j|}{r^4}\dx\dt\right).
\end{align*}
For the first term use $a\le 2K\alpha(N)^2$ and \eqref{kstar} to obtain
\begin{align*}
 &\int_0^\infty e^{-\delta s}a\int_I\!\!\int |j \partial_\rho j|\frac{\dx\dt}{r^2}\dd s\\
 &\quad\le 2K \alpha(N)^2\|j\|_*\|\partial_\rho j\|_*
 \le C K \alpha(N)^2 (F_*+\cH)^{\frac{1}{2}}F_*^{\frac{1}{2}}.
\end{align*}
For the second term retain the full dependence on $s$ in
$a=2K\alpha(N)^2e^{-s}$. By \eqref{contactfinal},
\begin{align*}
 &\int_0^\infty e^{-\delta s}a\int_I\!\!\int (|\partial_\rho H|+\alpha(N))\frac{|\partial_z j|}{r^4}\dx\dt\dd s\\
 &\quad\le 2K\alpha(N)^2(M+\alpha(N))\int_0^\infty e^{-(1+\delta)s}\\
 &\hspace{35mm}{}\times\int_I\!\!\int\left(1+\frac{|\partial_\rho H|}M\right)\frac{|\partial_z j|}{r^4}\dx\dt\dd s\\
 &\quad\le C K \alpha(N)(M+\alpha(N))F_* .
\end{align*}
Thus the contact term in \eqref{js} controls the derivative of $H$
which appears after transferring the derivatives of $W_k$.

Summing the geometric series in $e^{-\frac{3k}{4}}$, applying
\eqref{jtest} and using Cauchy--Schwarz in $s$, we obtain
\begin{align*}
 F_*&\le C\alpha(N)\sqrt{NY F_*}+C\sqrt{\cH F_*}+\cH\\
    &\quad+C K\alpha(N)^2\sqrt{(F_*+\cH)F_*}
          +C K\alpha(N)(M+\alpha(N))F_* .
\end{align*}
Here we first estimate the finite sums in the velocity decomposition
and then pass to the limit by Proposition~\ref{vel:decomp}. For fixed $K,M$,
take $N$ large enough that
$$
 C K\alpha(N)(M+2\alpha(N))\le \frac14 .
$$
Since $\sqrt{(F_*+\cH)F_*}\le F_*+\sqrt{\cH F_*}$, it follows that
$$
 \frac34 F_*
 \le C\big(\alpha(N)\sqrt{NY}+\sqrt{\cH}\big)\sqrt{F_*}+\cH
 \le \frac14 F_*+C\alpha(N)^2NY+\cH .
$$
This proves \eqref{Fbound} with an absolute leading constant.

\smallskip
\noindent\emph{Estimate of the transport in the $\Omega$ equation.}
First use the second formula of \eqref{twoforms} with
$g=\mathcal P_a\Omega$ and cutoff $\chi-\chi_1$, removing the outer
cutoff as in the proof of \eqref{test}. Since
$|w_a|\le a\le2K\alpha(N)^2$, we get
\begin{align*}
 &\int_0^\infty e^{-\delta s}\int_I|\mathcal T_{\chi-\chi_1}\ur|\dt\dd s\\
 &\quad\le C K \alpha(N)^2
       \|\nabla \ur\|_{*,\,r>\frac{e^{-N}}{2}}
       \big(\|\partial_\rho [(\chi-\chi_1)\mathcal P_a\Omega]\|_*+
               \|r\partial_z\mathcal P_a\Omega\|_*\big)\\
 &\quad\le C K \alpha(N)^2\sqrt{\cH}\sqrt{Y+\cH}.
\end{align*}
Here the last line follows from \eqref{vel:outer} and \eqref{testnorm}.
For the part containing $V$, the same representation gives
\begin{align*}
 &\int_0^\infty e^{-\delta s}\int_I|\mathcal T_{\chi_1}(V)|\dt\dd s\\
 &\quad\le C K \alpha(N)^2\|\nabla V\|_{*,\,e^{-12N}<r<e^{-N}}
      \big(\|\partial_\rho (\chi_1\mathcal P_a\Omega)\|_*+
               \|r\partial_z\mathcal P_a\Omega\|_*\big)\\
 &\quad\le C K \alpha(N)^2\sqrt{NY}\sqrt{Y+\cH}.
\end{align*}

For $W_k$, the gradient estimate in \eqref{wpiece} grows like
$e^{\frac{\delta k}{2}}$. To compensate, we use the smaller bound
$|w_\sigma|\le\sigma$ at width $\sigma=ae^{-k-1}$, splitting
$$
 \Omega-\mathcal P_a\Omega
   =(\mathcal P_\sigma\Omega-\mathcal P_a\Omega)
       +(\Omega-\mathcal P_\sigma\Omega).
$$
In the first term of the split we keep $W_k$ undifferentiated. In
the second term we use $\partial_z w_\sigma=r^2(\Omega-\mathcal P_\sigma\Omega)$.
The last assertion of Lemma~\ref{sec:twotransport} then gives
\begin{align*}
 \mathcal T_{\chi_1}(W_k)
 &=-\int r^2 W_k(\mathcal P_\sigma\Omega-\mathcal P_a\Omega)
               \partial_\rho(\chi_1\mathcal P_a\Omega)\drho\dz\\
 &\quad+\int w_\sigma
   \big((\partial_z W_k)\partial_\rho(\chi_1\mathcal P_a\Omega)
         -(\partial_\rho W_k)\chi_1\partial_z\mathcal P_a\Omega\big)\drho\dz .
\end{align*}
Indeed $\mathcal P_a\Omega=\mathcal P_{a-\sigma}\mathcal P_\sigma\Omega$
and the contact relations give
$$
 w_\sigma=-\sigma\operatorname{sgn}(\partial_z\mathcal P_a\Omega)
   \quad\text{a.e. on }\{\partial_z\mathcal P_a\Omega\ne0\}.
$$
This is precisely the cancellation used to prove \eqref{flat:jac}.
To check admissibility, the $L^6$ contraction of $S_{re^{-\frac{k}{8}}}$ and \eqref{ell} give $\|W_k\|_{L^6}\le C\|f_{s,k}\|_{L^2}$. On $0<r_1<r<r_2<\infty$, \eqref{high} and $\dx=r^2\drho\dz$ give
$$
 \|\nabla W_k\|_{L^2(r_1<r<r_2)}
 \le C\|f_{s,k}\|_{L^2}+Cr_2e^{-\frac{k}{8}}\|\partial_z f_{s,k}\|_{L^2}.
$$

Integrate the absolute value of the first term in $t,s$ with weight
$e^{-\delta s}$. By \eqref{wpiece}, \eqref{flatdiff} and
\eqref{testnorm}, the resulting integral is bounded by
\begin{align*}
 &C K \alpha(N)^2 e^{-\frac{3k}{4}}
      \|\mathcal P_\sigma\Omega-\mathcal P_a\Omega\|_*
      \|\partial_\rho(\chi_1\mathcal P_a\Omega)\|_*\\
 &\quad\le C K \alpha(N)^2 e^{-\frac{3k}{4}}\sqrt{k+1}\,e^{\frac{\delta(k+1)}{2}}
        \sqrt Y\sqrt{Y+\cH}.
\end{align*}
Since $|w_\sigma|\le ae^{-k-1}\le2K\alpha(N)^2e^{-k-1}$,
the integral of the absolute value of the second term is bounded by
\begin{align*}
 &C K \alpha(N)^2 e^{-k-1}
     \|\nabla W_k\|_{*,\,e^{-12N}<r<e^{-N}}
     \big(\|\partial_\rho(\chi_1\mathcal P_a\Omega)\|_*+
                 \|r\partial_z\mathcal P_a\Omega\|_*\big)\\
 &\quad\le C K \alpha(N)^2 e^{-k-1+\frac{\delta k}{2}}
             \sqrt{NY}\sqrt{Y+\cH}.
\end{align*}
Thus the factor $e^{-k-1}$ from $w_\sigma$ offsets the growth
$e^{\frac{\delta k}{2}}$ of $\nabla W_k$. Since $\delta=\frac{1}{1000}$,
\begin{equation}\label{summable}
 \sum_{k\ge0}\sqrt{k+1}\,e^{-\frac{3k}{4}+\frac{\delta(k+1)}{2}}<\infty,\qquad
 \sum_{k\ge0}e^{-k-1+\frac{\delta k}{2}}<\infty .
\end{equation}
Summing both bounds and adding the earlier estimates gives
$$
 \int_0^\infty e^{-\delta s}\int_I|\mathcal T_\chi\ur|\dt\dd s
 \le C K \alpha(N)^2\big(\sqrt{\cH}+\sqrt{NY}\big)\sqrt{Y+\cH}.
$$
Using $\sqrt{\cH Y}\le(\cH+Y)/2$ and including polynomial multiples
of $\cH$ in the same error proves \eqref{newtransport}.
\end{proof}

It remains to estimate the work of the source in the $\Omega$
equation. For a function $g$ for which the integral is finite, put
$$
 \mathcal W_\tau(g)=\int_{t_0}^\tau\int_{e^{-3N}<r<e^{-N}}
     \Gamma Jg\frac{\dx}{r^2}\dt .
$$
\begin{lemma}[The projected source]\label{vel:source}
\statementbookmark{Lemma}{The projected source}
With the widths in \eqref{vel:levels} we have
\begin{equation}\label{work}
 \int_0^\infty e^{-\delta s}\sup_{\tau\in I}
      |\mathcal W_\tau(\mathcal P_a\Omega)|\dd s
 \le C\left(\alpha(N)^2\sqrt N+\frac1K\right)Y+\cH .
\end{equation}
\end{lemma}
\begin{proof}
If we estimated $H^2\partial_z\mathcal P_a\Omega$ directly using $|H|\le3\alpha(N)$, the coefficient of $a|\partial_z\mathcal P_a\Omega|$ would be
$$
 \frac{9\alpha(N)^2}{a}=\frac{9e^s}{2K}.
$$
The weight $e^{-\delta s}$ cannot absorb this growth. We keep the derivative on a projection of fixed width comparable to $K\alpha(N)^2$ and pair the difference of the two projections with $Hj$.
Since $e^{-\delta s}\ge e^{-\delta}$ on $[0,1]$, \eqref{ktv}
gives a fixed comparison level $s_0\in[0,1]$ with
$$
 \bar a=2K\alpha(N)^2e^{-s_0},\qquad
 \bar a\int_I\!\!\int\frac{|\partial_z\mathcal P_{\bar a}\Omega|}{r^4}
                  \dx\dt\le C Y .
$$
For this fixed $\bar a$, \eqref{nest} and \eqref{layer} imply
$$
 \|\mathcal P_a\Omega-\mathcal P_{\bar a}\Omega\|_{L^2_z}^2
 \le 2\int_{\min(s,s_0)}^{\max(s,s_0)}
             \mathcal V_{2K\alpha(N)^2e^{-v}}(\Omega)\dd v .
$$
Interchanging the $s$ and $v$ integrals gives the following weight for almost every $v\ge0$
$$
 \begin{cases}
 \displaystyle\int_0^v e^{-\delta s}\dd s\le 1\le e^\delta e^{-\delta v},
             &0\le v<s_0,\\
 \displaystyle\int_v^\infty e^{-\delta s}\dd s=\delta^{-1}e^{-\delta v},
             &v>s_0.
 \end{cases}
$$
Renaming $v$ as $s$ after this integration and applying \eqref{ktv}, we obtain
$$
 \|\mathcal P_a\Omega-\mathcal P_{\bar a}\Omega\|_*^2
 \le 2(e^\delta+\delta^{-1})
    \int_0^\infty e^{-\delta s}\int_I\!\!\int_\R
                   \mathcal V_a(\Omega)\drho\dt\dd s\le CY .
$$

On $e^{-3N}<r<e^{-N}$ recall from \eqref{jcon} and the choice of
width in \eqref{vel:levels} that
$$
 |\Gamma_L|\le\alpha(N),\qquad |H|\le3\alpha(N),\qquad
 |\Gamma_L^2-H^2|\le 8\alpha(N)^2e^{-s}=\frac{4a}K .
$$
For each fixed $(s,t,r)$ we use
$$
 \Gamma_L J_L=-\frac{\partial_z(\Gamma_L^2)}{2r^2},\qquad
 H j=-\frac{\partial_z(H^2)}{2r^2}.
$$
Integrating by parts on the axial line yields
\begin{align*}
 &\int_\R \Gamma_LJ_L\mathcal P_a\Omega\dz
   =\frac1{2r^2}\int_\R \Gamma_L^2\partial_z\mathcal P_a\Omega\dz\\
 &\quad=\frac1{2r^2}\int_\R
         \big[(\Gamma_L^2-H^2)\partial_z\mathcal P_a\Omega+
             H^2\partial_z\mathcal P_{\bar a}\Omega\big]\dz\\
 &\qquad+\int_\R H j\,(\mathcal P_a\Omega-\mathcal P_{\bar a}\Omega)\dz .
\end{align*}
There is no boundary contribution since $H$ is bounded and
$\mathcal P_a\Omega,\mathcal P_{\bar a}\Omega\in H^1(\R_z)$ tend
to zero at both ends. By Cauchy--Schwarz and \eqref{kstar},
\begin{align*}
 &\int_0^\infty e^{-\delta s}\int_I\!\!\int_{e^{-3N}<r<e^{-N}}
 |H j\,(\mathcal P_a\Omega-\mathcal P_{\bar a}\Omega)|\frac{\dx\dt}{r^2}\dd s\\
 &\quad\le 3\alpha(N)\|j\|_*\|\mathcal P_a\Omega-\mathcal P_{\bar a}\Omega\|_*
 \le C\alpha(N)\sqrt{(F_*+\cH)Y}.
\end{align*}
In the terms containing $\partial_z\mathcal P_a\Omega$ and
$\partial_z\mathcal P_{\bar a}\Omega$ use, respectively, the bound on
$|\Gamma_L^2-H^2|$ and the estimate
$$
 |H|^2\le9\alpha(N)^2=\frac{9e^{s_0}\bar a}{2K}
 \le\frac{9e\bar a}{2K}\qquad (0\le s_0\le1).
$$
Thus \eqref{ktv} and the choice of $\bar a$ give
\begin{align*}
 &\int_0^\infty e^{-\delta s}\int_I\!\!\int_{e^{-3N}<r<e^{-N}}
   \big(|\Gamma_L^2-H^2|\,|\partial_z\mathcal P_a\Omega|
        +H^2|\partial_z\mathcal P_{\bar a}\Omega|\big)
        \frac{\dx\dt}{2r^4}\dd s\\
 &\quad\le\frac2K\int_0^\infty e^{-\delta s}a\int_I\!\!\int
        \frac{|\partial_z\mathcal P_a\Omega|}{r^4}\dx\dt\dd s\\
 &\qquad+\frac{9e}{4K\delta}\bar a\int_I\!\!\int
        \frac{|\partial_z\mathcal P_{\bar a}\Omega|}{r^4}\dx\dt
 \le \frac C K Y .
\end{align*}
These absolute bounds apply on every subinterval $[t_0,\tau]$.
By \eqref{approx} and \eqref{Fbound},
\begin{align*}
 &\int_0^\infty e^{-\delta s}\sup_{\tau\in I}
             |\mathcal W_\tau(\mathcal P_a\Omega)|\dd s\\
 &\quad\le C\alpha(N)\sqrt{(F_*+\cH)Y}+\frac C K Y+\cH\\
 &\quad\le C\left(\alpha(N)^2\sqrt N+\frac1K\right)Y+\cH .
\end{align*}
In the last line we used $2\alpha(N)\sqrt{\cH Y}\le \alpha(N)^2Y+\cH$.
\end{proof}

\begin{proof}[Completion of the first proof of Theorem~\ref{main}]
Combining \eqref{test}, \eqref{outside}, \eqref{newtransport} and \eqref{work},
$$
 Y\le C\left((1+K)\alpha(N)^2\sqrt N+\frac1K\right) Y+\cH .
$$
First take $K$ large, then choose $\kappa$ in \eqref{smalldata} small enough that
$$
 \frac{C}{K}\le\frac14,\qquad
 C(1+K)\alpha(N)^2\sqrt N=C(1+K)\kappa^2\le\frac14 .
$$
Now take $N$ sufficiently large along the sequence in \eqref{smalldata}, in particular for \eqref{Fbound}. The cutoff size $L$ in \eqref{approx} may depend on $I$ and $N$. Its choice affects none of the constants multiplying $Y$. Absorbing $\frac{Y}{2}$ and
using \eqref{Fbound} and \eqref{work} once more gives
\begin{equation}\label{close}
 Y+F_*+\int_0^\infty e^{-\delta s}\sup_{\tau\in I}|\mathcal W_\tau(\mathcal P_a\Omega)|\dd s
 \le \cH .
\end{equation}

It remains to replace $\mathcal P_a\Omega$ in the source by $\Omega$.
We need only one sufficiently narrow projection. For $s\in[20N,20N+1]$ removing the weight costs at most $e^{\delta(20N+1)}$. The resulting exponent satisfies $4.8+20\delta<5$. The width is then small enough to absorb the factor $e^{9N}e^{\frac{5N}{2}}$ in the error estimate below.
By \eqref{close} there is a level $s$ in this interval for which
$$
 \sup_{\tau\in I}|\mathcal W_\tau(\mathcal P_a\Omega)|
   \le e^{\delta(20N+1)}\cH,\qquad
 a=2K\alpha(N)^2e^{-s}\le e^{-20N},
$$
where the last inequality holds for sufficiently large $N$.
Fix this width and take $w_a$ with
$$
 \partial_z w_a=r^2(\Omega-\mathcal P_a\Omega),\qquad |w_a|\le e^{-20N}.
$$
Since $\partial_z\Gamma=-r^2J$,
$$
 \partial_z\left(\frac{\Gamma J}{r^2}\right)=-J^2+\frac{\Gamma\partial_z J}{r^2}.
$$
Both $J$ and $\Gamma$ tend to zero at the ends of each axial line.
Integrating by parts in $z$ gives
$$
 \mathcal W_\tau(\Omega-\mathcal P_a\Omega)=
 -\int_{t_0}^\tau\int_{e^{-3N}<r<e^{-N}}
 w_a\left(-J^2+\frac{\Gamma \partial_z J}{r^2}\right)\frac{\dx}{r^2}\dt .
$$
Consequently,
\begin{align*}
 |\mathcal W_\tau(\Omega-\mathcal P_a\Omega)|
 &\le e^{-20N}\int_I\!\!\int_{e^{-3N}<r<e^{-N}}\left(J^2+\frac{|\Gamma \partial_z J|}{r^2}\right)\frac{\dx\dt}{r^2}\\
 &\le C_0 e^{-20N}\left(N^2 e^{5N}+e^{9N}e^{\frac{5N}{2}}\right)\le\cH .
\end{align*}
Here we used \eqref{slice}, Cauchy--Schwarz and
\begin{gather*}
 \int_I\!\!\int\Gamma^2\frac{\dx\dt}{r^2}
   =\int_I\|u^\theta(t)\|_{L^2}^2\dt\le T\|u_0\|_{L^2}^2,\\
 \int_I\!\!\int_{e^{-3N}<r<e^{-N}} |\partial_z J|^2\frac{\dx\dt}{r^6}
   \le e^{18N}E(J;t_N).
\end{gather*}
Testing \eqref{introOmega} with $\Omega$ gives
\begin{align*}
 &\frac12\|\Omega(\tau)\|_{L^2}^2+\int_{t_0}^\tau
   \big(\|\nabla\Omega\|_{L^2}^2+\|\Omega(t,0,\cdot)\|_{L^2_z}^2\big)\dt\\
 &\qquad=\frac12\|\Omega(t_0)\|_{L^2}^2-2\int_{t_0}^\tau\!\!\int
                       \Gamma J\Omega\frac{\dx}{r^2}\dt .
\end{align*}
Use \eqref{outside} with $g=\Omega$, then use
$$
 \int_I \|\partial_z\Omega\|_{L^2}^2\dt \le E(\Omega;t_N) .
$$
Since
$e^{\delta(20N+1)}e^{4.8N}=e^{4.82N+\delta}$, we have
\begin{gather*}
 E(\Omega;t_N)\le C\sup_{\tau\in I}|\mathcal W_\tau(\Omega)|+\cH
 \le C_0 N^C e^{4.82N},\\
 E(J;t_N)\le C\alpha(N)^2N E(\Omega;t_N)+\cH\le C_0 N^C e^{4.82N}.
\end{gather*}
By \eqref{record} this gives the contradiction
$$
 1=e^{-5N}\big(E(J;t_N)+E(\Omega;t_N)\big)
 \le C_0N^C e^{-0.18N}\longrightarrow0 .
$$
This contradiction completes the first proof of Theorem~\ref{main}.
\end{proof}

\proofpart{II}{An entropy for axial wavelets}

\section{Wavelet coefficients and their entropy}\label{wavebegin}
We give a second proof of Theorem~\ref{main} by contradiction. Suppose that $T<\infty$ and fix $0<\kappa\le1$.
Take $N$ sufficiently large in \eqref{smalldata} and put
\begin{equation}\label{w1.20}
 V=N^{\frac{1}{4}}\Omega,\qquad \ell=r+e^{-6N}.
\end{equation}
The shift makes $\frac{1}{\ell}$ bounded down to $r=0$ for each fixed $N$.
The circulation bound is
\begin{equation}\label{w1.21}
 |\Gamma|\le\alpha(N)=\frac{\kappa}{N^{\frac{1}{4}}}
       \qquad(0<r\le e^{-N},\ t_0\le t<T).
\end{equation}
In Part~II, the constants $c,C$ in the estimates are independent
of $\kappa$. We may choose $N$ after fixing $\kappa$.
With $\mathbf G$ as in \eqref{eqJ}, the two equations become
\begin{equation}\label{w1.22}
 \begin{aligned}
 &\nse J=\operatorname{div}\mathbf G,\\
 &\nse V=-\frac{2N^{\frac{1}{4}}\Gamma J}{r^2}.
 \end{aligned}
\end{equation}
To see the reason for this choice of $V$, substitute
$\Omega=N^{-\frac{1}{4}}V$ into \eqref{introtrace}. On $e^{-3N}<r<e^{-N}$ the factor multiplying $\|\partial_z V\|_{L^2}$
in the resulting estimate for $\|\mathbf G\|_{L^2}$ matches the bound
on $N^{\frac{1}{4}}|\Gamma|$ in the second equation, up to a numerical constant,
$$
 \frac{\sqrt N\,\alpha(N)}{N^{\frac{1}{4}}}=N^{\frac{1}{4}}\alpha(N)=\kappa .
$$

\medskip\noindent\textbf{The first crossing.}\enspace
At $t_0$ the quadratic energy satisfies
$$
 \|J(t_0)\|_{L^2}^2+\|V(t_0)\|_{L^2}^2
 =\|J(t_0)\|_{L^2}^2+\sqrt N\|\Omega(t_0)\|_{L^2}^2
 \le C_0\sqrt N<e^{5N}.
$$
If the energy reaches $e^{5N}$, let $t_1<T$ be the first such time
and put $I=[t_0,t_1]$. We sum over the two inputs $f=J,V$.
Since $J,V\in C(I;L^2)$, the supremum is attained at $t_1$.
We write
\begin{equation}\label{w1.23}
 \begin{gathered}
 \sup_{t\in I}\sum_{f=J,V}\|f(t)\|_{L^2}^2
 =\|J(t_1)\|_{L^2}^2+\|V(t_1)\|_{L^2}^2=e^{5N},\\
 H=e^{5N}+e^{4N}\int_I\|\nabla u\|_{L^2}^2\dt
    +\sum_{f=J,V}\int_I
   \left(\|\nabla f\|_{L^2}^2+\|f(t,0,\cdot)\|_{L^2_z}^2\right)\dt .
 \end{gathered}
\end{equation}
In Part~II we integrate in time over $I$ unless another
interval is indicated. For a space-time field the norm without a
subscript is
$$
 \|f\|^2=\int_I\|f(t)\|_{L^2}^2\dt=\int_I\!\!\int |f|^2\dx\dt .
$$
We call $e^{-3N}<r<e^{-N}$ the principal annulus.
$J$ and $V$ are smooth and
even in $r$ across the axis. Higher Sobolev norms on $I$ are used only
to justify limits. They do not enter the bounds that exclude a crossing.

\begin{lemma}[Bounds at the first crossing]\label{wl1.3}
\statementbookmark{Lemma}{Bounds at the first crossing}
For $f=J,V$ and all sufficiently large $N$,
\begin{gather}
 \|J(t_0)\|_{L^2}^2+\|V(t_0)\|_{L^2}^2+e^{4N}\int_I\|\nabla u\|_{L^2}^2\dt
 \le e^{-\frac{N}{2}}H,\label{w1.32}\\
 \left\|\frac{f}{\ell}\right\|^2\le CN^2 H,\qquad
 \|\mathbf G\|^2\le C(\kappa^2+e^{-\frac{N}{16}})H .\label{w1.33}
\end{gather}
Moreover,
\begin{equation}\label{w1.34}
 \begin{aligned}
 &\int_{r\notin(e^{-3N},e^{-N})}|\mathbf G|^2\dx\dt\\
 &\quad+\int_I\int_{r\notin(e^{-3N},e^{-N})}
 \|\Gamma(r)\|_{L^\infty_z}\|J(r)\|_{L^2_z}\|V(r)\|_{L^2_z}\frac{\dr}r\dt
 \le e^{-\frac{N}{16}}H .
 \end{aligned}
\end{equation}
\end{lemma}
\begin{proof}
Since $2\int_I\|\nabla u\|_{L^2}^2\dt\le\|u_0\|_{L^2}^2$ and $H\ge e^{5N}$,
we obtain \eqref{w1.32}. For $f=J,V$ we have
$r|f|\le N^{\frac{1}{4}}|\omega|\le CN^{\frac{1}{4}}|\nabla u|$, so
\begin{equation}\label{rf}
 \|rf\|^2\le C\sqrt N\int_I\|\nabla u\|_{L^2}^2\dt
          \le C_0\sqrt N e^{-5N}H .
\end{equation}
For $0<R\le h$, integrating the square of \eqref{w1.27} against $r\dr$ gives
$$
 \|\mathbf1_{\{r<R\}}f\|_{L^2}
 \le CR\sqrt{1+\log\left(\frac{h}{R}\right)}
       \left(\|\nabla f\|_{L^2}+h^{-2}N^{\frac{1}{4}}\|\nabla u\|_{L^2}\right).
$$
Take $R=h=1$, use $\|rf\|_{L^2}$ on $r\ge1$ and interpolate between $L^2$ and $L^6$ using Sobolev's inequality. Taking also $h=e^{-N}$ gives, for $e^{-5N}\le R\le e^{-3N}$,
\begin{equation}\label{w1.28}
 \begin{gathered}
 \|f\|_{L^2}+\|f\|_{L^3}\le C(\|\nabla f\|_{L^2}+N^{\frac{1}{4}}\|\nabla u\|_{L^2}),\\
 \|\mathbf1_{\{r<R\}}f\|_{L^2}
 \le C R\sqrt N(\|\nabla f\|_{L^2}+N^{\frac{1}{4}} e^{2N}\|\nabla u\|_{L^2}).
 \end{gathered}
\end{equation}
To estimate $\frac{f}{\ell}$, split the integral at $r=e^{-6N}$ and write
\begin{align*}
 \int_0^{e^{-N}}\left(1+\log\frac{e^{-N}}r\right)\frac{r\dr}{(r+e^{-6N})^2}
 &\le e^{12N}\int_0^{e^{-6N}}\left(1+\log\frac{e^{-N}}r\right)r\dr\\
 &\quad+\int_{e^{-6N}}^{e^{-N}}\left(1+\log\frac{e^{-N}}r\right)\frac{\dr}r
 \le CN^2 .
\end{align*}
For $r>e^{-N}$ we have $\frac{1}{\ell}\le e^{2N}r$. Thus
\eqref{w1.27}, \eqref{w1.32} and \eqref{rf} yield
$$
 \begin{aligned}
 \left\|\frac{f}{\ell}\right\|^2
 &\le CN^2\left(\|\nabla f\|^2+\sqrt N e^{4N}\int_I\|\nabla u\|_{L^2}^2\dt\right)
          +e^{4N}\|rf\|^2\\
 &\le CN^2 H .
 \end{aligned}
$$
On the principal annulus, \eqref{introtrace} gives
$$
 \int_{e^{-3N}<r<e^{-N}}|\Gamma\nabla\ur|^2\frac{\dx\dt}{r^2}
 \le C\alpha(N)^2\sqrt N\int_I\|\partial_z V\|_{L^2}^2\dt
 \le C\kappa^2 H .
$$
For $r<e^{-3N}$ use \eqref{ell} for $\nabla\left(u^r/r\right)$ and
\eqref{w1.27} with $h=e^{-N}$ for $J,V$. Apply \eqref{w1.29} with $i=2$
to the first term in \eqref{w1.34} and with $i=1$ to the second.
The resulting bound on their sum over $r<e^{-3N}$ is
$$
 C_0N e^{-\frac{N}{4}}\int_I\left(\|\nabla J\|_{L^2}^2+\|\nabla V\|_{L^2}^2+
                  \sqrt N e^{4N}\|\nabla u\|_{L^2}^2\right)\dt .
$$
For $r>e^{-N}$, use \eqref{maximum}, $r^{-4}\le e^{4N}$ and
$$
 r\left|\nabla\ur\right|\le|\nabla u^r|+\frac{|u^r|}{r}\le C|\nabla u|
$$
together with the bound on $r|f|$ above. This gives the upper bound
$$
 C_0\sqrt N e^{4N}\int_I\|\nabla u\|_{L^2}^2\dt .
$$
Use \eqref{w1.32} to absorb the polynomial factors.
\end{proof}

Near the axis we also need the drift itself. Split it according to
the support of the vorticity in the Biot--Savart formula,
$$
 b^{\rm in}=\nabla\times(-\Delta)^{-1}
       (\mathbf1_{\{r<e^{-3N}\}}\omega^\theta e_\theta),
 \qquad b^{\rm out}=b-b^{\rm in}.
$$
Then
\begin{equation}\label{w1.35}
 \sup_{t\in I}\|b^{\rm in}\|_{L^6}\le Ce^{-\frac{N}{2}},\qquad
 \sup_{t\in I}\|b^{\rm out}\|_{L^\infty(r<2e^{-5N})}\le C_0e^{\frac{9N}{2}}.
\end{equation}
Indeed, Sobolev and Plancherel give
$$
 \|b^{\rm in}\|_{L^6}\le C\|\mathbf1_{\{r<e^{-3N}\}}\omega^\theta\|_{L^2}
 \le Ce^{-3N}\|\Omega\|_{L^2}\le Ce^{-\frac{N}{2}}.
$$
Since $-\Delta b=\nabla\times(\omega^\theta e_\theta)$,
$b^{\rm out}$ is harmonic on $r<e^{-3N}$. At any point with
$r<2e^{-5N}$ the ball of radius $e^{-3N}/2$ is contained in this
larger cylinder. By the mean value formula,
$$
 |b^{\rm out}|\le C(e^{\frac{9N}{2}}\|b\|_{L^2}+e^{\frac{3N}{2}}\|b^{\rm in}\|_{L^6})
 \le C_0e^{\frac{9N}{2}}.
$$

\medskip\noindent\textbf{Axial wavelets.}\enspace
In Part~II, $s>0$ denotes an axial length. Unless limits are
displayed, each length ranges over $(0,\infty)$ with measure
$\dlog{s}=\dd(\log s)$, and each height ranges over $\R$.
Choose a real even function $W\in C_c^\infty(\R)$ satisfying
$$
 \operatorname{supp}W\subset\{\xi:\frac{1}{2}<|\xi|<2\},
 \qquad \int_0^\infty W(s\xi)^2\dlog{s}=1\quad(\xi\ne0).
$$
Such a $W$ is obtained by normalizing any nonzero real even bump supported in this annulus.
For $s>0$, let $W_s$ act only in $z$, with Fourier symbol $W(s\xi)$.
With $\widehat g(\xi)=\int_\R e^{-iz\xi}g(z)\dz$, this means
$$
 W_sg(z)=\int_\R k_s(y)g(z-y)\dd y,\qquad
 k_s(y)=\frac1s k_1\left(\frac ys\right),\qquad \widehat k_1=W .
$$
The kernel $k_1$ is real, even and rapidly decreasing, with
$\int_\R k_1(y)\dd y=W(0)=0$. Scaling the derivative gives
\begin{equation}\label{w2.24}
 \begin{gathered}
 \|\partial_y k_s\|_{L^1_y}=\frac1s\|\partial_y k_1\|_{L^1_y},\\
 \int |y||\partial_y k_s(y)|\dd y=\int |y||\partial_y k_1(y)|\dd y<\infty.
 \end{gathered}
\end{equation}
Writing $*$ for convolution in $z$, we obtain from \eqref{primitive}
and \eqref{w2.24}
$$
 |W_s J|=\frac1{r^2}|(\partial_z k_s)*\Gamma|
 \le\frac{\|\partial_z k_1\|_{L^1_z}}{r^2s}\|\Gamma(r)\|_{L^\infty_z}.
$$
The circulation bound suggests comparing $|W_s J|$ with
$\alpha(N)/(r^2s)$. We replace $r$ by $\ell$ to keep the comparison
finite at the axis and use the same normalization for both $f=J,V$,
\begin{equation}\label{w2.1}
 f_s=W_sf,\qquad m_s=\frac{\alpha(N)}{\ell^2s},\qquad
 \frac{f_s}{m_s}=\frac{\ell^2s}{\alpha(N)}W_sf.
\end{equation}
Spatial derivatives keep $s$ fixed. On the principal annulus,
$\frac{\ell}{r}\le 1+e^{-3N}$, so \eqref{w1.21} yields
$$
 \frac{|J_s|}{m_s}
 \le \left(\frac{\ell}{r}\right)^2\|\partial_z k_1\|_{L^1_z}\le C.
$$

At fixed $t,r$ the following identities hold for $f\in L^2_z$.
The last estimate applies to any measurable family $(g_s)_{s>0}$ with
finite right-hand side. The integrals reconstructing functions are
limits in $L^2_z$.
\begin{equation}\label{w2.2}
 \begin{gathered}
 f=\int W_s f_s\dlog{s},\qquad
 \int\|f_s\|_{L^2_z}^2\dlog{s}=\|f\|_{L^2_z}^2,\\
 \left\|\int W_s g_s\dlog{s}\right\|_{L^2_z}^2
 \le \int \|g_s\|_{L^2_z}^2\dlog{s} .
 \end{gathered}
\end{equation}
By Plancherel's theorem and the normalization of $W$, the map $f\mapsto(f_s)_{s>0}$ is an isometry from $L^2_z$ into $L^2(\dlog{s}\dz)$. By self-adjointness of $W_s$, the adjoint of this isometry is $(g_s)_s\mapsto\int W_s g_s\dlog{s}$, first for truncated ranges of $s$ and then by density. This proves \eqref{w2.2}.

\medskip\noindent\textbf{Averaging in height and length.}\enspace
We shall compare coefficients whose centers and lengths differ.
A single coefficient may vanish even when its neighbors are large.
We therefore average its square over nearby heights and lengths.
The decay exponents for the height and for the length ratio are,
respectively,
\begin{equation}\label{w2.3}
 k=24,\qquad a=192 .
\end{equation}
For $h>0$, $y\in\R$ and $v>0$, put
\begin{equation}\label{w2.4}
 \begin{gathered}
 K_h(y)=\frac{c_k}{h}\left(1+\frac{y^2}{h^2}\right)^{-\frac{k}{2}},\qquad
 \beta_a(v)=c_a(1+v)^{-a},\qquad \psi(v)=v^2\beta_a(v),\\
 \int K_h(y)\dd y=1,\qquad \int \psi(v)\dlog{v}=1 .
 \end{gathered}
\end{equation}
The two normalizations determine $c_k,c_a>0$.
For each input $f$, define
$Q_h$ and $L_h$ as the root mean squares of $f_s$ and $\nabla f_s$,
respectively, under the probability measure
$\psi\left(\frac{s}{h}\right)K_h(y)\dlog{s}\dd y$. Divide $Q_h$
by $m_h$ to obtain the dimensionless quantity $M_h$,
\begin{equation}\label{w2.5}
 \begin{gathered}
 Q_h^2=\int \psi\left(\frac{s}{h}\right)K_h*|f_s|^2\dlog{s},\qquad
 L_h^2=\int \psi\left(\frac{s}{h}\right)K_h*|\nabla f_s|^2\dlog{s},\\
 M_h=\frac{Q_h}{m_h},\qquad
 M_h^2=\int\beta_a\left(\frac{s}{h}\right)K_h*\left|\frac{f_s}{m_s}\right|^2\dlog{s}.
 \end{gathered}
\end{equation}
The last formula follows from $m_h/m_s=\frac{s}{h}$.
A superscript $J$ or $V$ will indicate the input when both occur
in an estimate. Thus, for example, $M_h^J$ is computed with
$f_s=W_sJ$, and $M_h^V$ with $f_s=W_sV$.
For use in the first and second variations below, regard the translated
coefficients as a single vector $\mathbf f_h$, distinct from the single coefficient $f_h=W_hf$.
At fixed $t,r,z,h$ this means
$$
 \mathbf f_h(z)(s,y)=f_s(z+y),\qquad
 \|\mathbf f_h(z)\|^2
  =\int\!\!\int|f_s(z+y)|^2\psi\left(\frac{s}{h}\right)K_h(y)\dd y\dlog{s}=Q_h(z)^2 .
$$
The norm here is that of the indicated weighted $L^2$ space in $(s,y)$.
Its measure is independent of $r$ and $z$.
\begin{lemma}[Bounds for the localized square function]\label{wave:entropy}
\statementbookmark{Lemma}{Bounds for the localized square function}
For either input $f=J,V$,
\begin{equation}\label{w2.6}
 |\nabla Q_h|\le L_h,\qquad
 \int Q_h^2\dlog{h}\dz=\int |f|^2\dz,\qquad
 \int L_h^2\dlog{h}\dz=\int|\nabla f|^2\dz .
\end{equation}
For $h'\ge h$ and $y\in\R$,
\begin{gather}
 \left(\frac{h}{h'}\right)^{\frac{1}{2}}M_h(z)\le M_{h'}(z)
 \le \left(\frac{h'}{h}\right)^{\frac{a+k-1}{2}}M_h(z),\label{w2.7}\\
 M_h(z+y)\le C\left(1+\frac{|y|}{h}\right)^{\frac{k}{2}}M_h(z),\qquad
 \frac{|f_h(z)|}{m_h}\le CM_h(z).\label{w2.8}
\end{gather}
\end{lemma}
\begin{proof}
The Hilbert norm is $1$-Lipschitz, so difference quotients of $Q_h=\|\mathbf f_h\|$ give $|\nabla Q_h|\le L_h$ almost everywhere. The identities in \eqref{w2.6} follow by integrating first in $z$ and then in $h$, using $\int\psi\left(\frac{s}{h}\right)\dlog{h}=1$ and applying \eqref{w2.2} to $f$ and $\nabla f$.

For the comparisons of lengths and translations, use
$$
 \frac h{h'}\le\frac{K_{h'}(x)}{K_h(x)}\le\left(\frac{h'}{h}\right)^{k-1},
 \qquad 1\le\frac{\beta_a\left(\frac{s}{h'}\right)}{\beta_a\left(\frac{s}{h}\right)}\le\left(\frac{h'}{h}\right)^a,
 \qquad \frac{K_h(x-y)}{K_h(x)}\le C\left(1+\frac{|y|}{h}\right)^k .
$$
For the last estimate of \eqref{w2.8}, reconstruction gives
$$
 f_h=\int_{\frac{h}{4}}^{4h}W_hW_s f_s\dlog{s} .
$$
The symbol $W(\xi)W\left(\frac{s}{h}\xi\right)$ has uniformly bounded derivatives of every order on a fixed compact set.
Rescaling its inverse transform bounds the kernel of $W_hW_s$ by $CK_h$.
Since $m_s/m_h=\frac{h}{s}$ and $\inf_{\frac{1}{4}\le v\le4}\beta_a(v)>0$,
$$
 \begin{aligned}
 \frac{|f_h(z)|^2}{m_h^2}
 &\le C\left(\int_{\frac{h}{4}}^{4h}\frac{(K_h*|f_s|)(z)}{m_s}\dlog{s}\right)^2\\
 &\le C\int_{\frac{h}{4}}^{4h}\beta_a\left(\frac{s}{h}\right)\frac{(K_h*|f_s|^2)(z)}{m_s^2}\dlog{s}
 \le CM_h(z)^2 .
 \end{aligned}
$$
\end{proof}

\medskip\noindent\textbf{Choice of entropy.}\enspace
We want a test that agrees with the quadratic energy test when
$M_h\ge1$ and gives less weight to the coefficients when $M_h$ is
small. We prescribe the weight in the first variation. For Part II we now fix
$$
 \delta=10^{-6},\qquad p=2+\delta .
$$
Let $\zeta$ be smooth, nonincreasing, equal to one on $[0,\frac{1}{2}]$
and zero on $[1,\infty)$. Define the scalar weight
$$
 G(v)=\frac{\displaystyle\int_0^v u^{\delta-1}\zeta(u)\dd u}
             {\displaystyle\int_0^1 u^{\delta-1}\zeta(u)\dd u},
 \qquad v\ge0 .
$$
Then $G$ is nondecreasing and concave. For some fixed $c>0$,
$$
 G(v)=cv^\delta\quad (0\le v\le\frac{1}{2}),\qquad
 G(v)=1\quad(v\ge1).
$$
Given $m>0$ and a vector $\mathbf x$ in a real Hilbert space, put
$$
 v=\frac{\|\mathbf x\|}{m},\qquad
 F(m,\mathbf x)=m^2\int_0^v uG(u)\dd u .
$$
At $m=m_h$ and $\mathbf x=\mathbf f_h$ the ratio $v$ is $M_h$.
Diffusion differentiates $F$ through both arguments. For the second
derivative with respect to the coefficient vector we write
$$
 \nabla_{\mathbf x}^2F[\mathbf y,\mathbf y]
 =\left.\frac{\dd^2}{\dd\sigma^2}F(m,\mathbf x+\sigma\mathbf y)\right|_{\sigma=0}.
$$

\begin{lemma}[Convexity and the contribution of radial diffusion]\label{ent:curvature}
\statementbookmark{Lemma}{Convexity and the contribution of radial diffusion}
As a function of $\mathbf x$, $F$ is $C^2$ and convex. Its second
derivative in any direction $\mathbf y$ satisfies
$$
 G(v)\|\mathbf y\|^2\le \nabla_{\mathbf x}^2F[\mathbf y,\mathbf y]
                  \le 2G(v)\|\mathbf y\|^2.
$$
At fixed $\mathbf x$, the two derivatives in the scale variable satisfy
\begin{equation}\label{w2.10}
 -m\partial_m F\sim-\partial_m(m^2\partial_m F)
 \sim m^2\min(v^p,1).
\end{equation}
For $f=J,V$ write
\begin{equation}\label{w2.11}
 \Theta_h=F(m_h,\mathbf f_h)=m_h^2\int_0^{M_h}uG(u)\dd u .
\end{equation}
The subscript $\mathrm{exp}$
means that the radial derivatives act only on $m_h$, with
$\mathbf f_h$ held fixed. For $r>0$ one has
\begin{equation}\label{w2.12}
 -(\partial_r^2-r^{-1}\partial_r)_{\mathrm{exp}}\Theta_h
 =\frac4{\ell^2}\big[-\partial_m(m^2\partial_m F)\big]
   +\frac2{r\ell}\left(1-\frac r\ell\right)(-m\partial_m F).
\end{equation}
Here and in the entropy identity, derivatives of $F$ without arguments
are evaluated at $(m_h,\mathbf f_h)$ after differentiation.
\end{lemma}
\begin{proof}
For $\mathbf x\ne0$ direct differentiation gives
$$
 \begin{gathered}
 \nabla_{\mathbf x} F=G(v)\mathbf x,\\
 \nabla_{\mathbf x}^2F[\mathbf y,\mathbf y]
 =G(v)\|\mathbf y\|^2+
     v\frac{\dd G}{\dd v}(v)\frac{\langle\mathbf x,\mathbf y\rangle^2}{\|\mathbf x\|^2}.
 \end{gathered}
$$
Concavity, monotonicity and $G(0)=0$ imply
$$
 0\le v\frac{\dd G}{\dd v}(v)\le\int_0^v \frac{\dd G}{\dd u}(u)\dd u=G(v).
$$
This proves the two Hessian bounds away from the origin. Near $\mathbf x=0$,
$$
 F(m,\mathbf x)=\frac{c}{p}m^{-\delta}\|\mathbf x\|^p .
$$
This gives the $C^2$ extension at the origin with zero Hessian.

The derivatives in the scale parameter are
\begin{equation}\label{w2.9}
 \begin{gathered}
 -m\partial_m F
 =m^2\left(v^2G(v)-2\int_0^v uG(u)\dd u\right)
   =m^2\int_0^v u^2\frac{\dd G}{\dd u}(u)\dd u,\\
 \begin{aligned}
 -\partial_m(m^2\partial_m F)
 &=m^2\left(3\int_0^v u^2\frac{\dd G}{\dd u}(u)\dd u-v^3\frac{\dd G}{\dd v}(v)\right)\\
 &=-m^2\int_0^v u^3\frac{\dd^2G}{\dd u^2}(u)\dd u .
 \end{aligned}
 \end{gathered}
\end{equation}
Both boundary terms at zero vanish. On $0<u<\frac{1}{2}$ the two integrands equal
$c\delta u^{1+\delta}$ and $c\delta(1-\delta)u^{1+\delta}$, respectively.
They are nonnegative everywhere and vanish for $u>1$.
This proves \eqref{w2.10}. Since $\partial_r m_h=-2m_h/\ell$ and $\partial_r^2m_h=6m_h/\ell^2$, the chain rule at fixed $\mathbf f_h$ gives \eqref{w2.12}, using $m^2\partial_m^2 F+2m\partial_m F=\partial_m(m^2\partial_m F)$.
\end{proof}
Both terms on the right of \eqref{w2.12} are nonnegative. By
\eqref{w2.10}, the first controls $\ell^{-2}m_h^2\min(M_h^p,1)$.
For each input $f$ we combine this term with the gradient integral
from the Hessian bound, the terminal entropy and the axial trace.
All quantities in $\mathcal E(f)$ below are computed from that input,
\begin{equation}\label{w2.13}
 \begin{gathered}
 \begin{aligned}
 \mathcal E(f)={}&\int \Theta_h(t_1)\dlog{h}\dx
    +\int_I\int_{\R}\int_0^\infty\Theta_h(t,0,z)\dlog{h}\dz\dt\\
   &+\int G(M_h)L_h^2\dlog{h}\dx\dt
    +\int m_h^2\min(M_h^p,1)\dlog{h}\frac{\dx\dt}{\ell^2},
 \end{aligned}\\
 \mathcal E=\mathcal E(J)+\mathcal E(V).
 \end{gathered}
\end{equation}
Since $G\le1$, $\Theta_h\le Q_h^2/2$ and $m_h^2\min(M_h^p,1)\le Q_h^2$, we have $\mathcal E(f)\le CN^2H$ by \eqref{w1.23}, \eqref{w2.6} and \eqref{w1.33}.

\medskip\noindent\textbf{The test at length $s$.}\enspace
The coefficient $f_s$ contributes to averages at every length $h$.
We denote the resulting weight by $A_s$ and compare it with the local
weight $b_s$. Since $G=1$ on $[1,\infty)$, only the region $M_h<1$
contributes to $f_s-A_sf_s$.
We denote this difference by $T_s^0$.
For each input $f$ put
\begin{equation}\label{w2.14}
 \begin{gathered}
 A_s=\int \psi\left(\frac{s}{h}\right)K_h*G(M_h)\dlog{h},\\
 b_s=\min(1,M_s^\delta),\qquad T_s^0=(1-A_s)f_s .
 \end{gathered}
\end{equation}
Here $b_s$ is a scalar weight, whereas $b$ in \eqref{w1.22} is the
velocity. For a square integrable family $(g_s)_{s>0}$, put
$\mathbf g_h(z)(s,y)=g_s(z+y)$ in the same Hilbert space as $\mathbf f_h$.
The first variation is
$$
 \begin{aligned}
 &\left.\frac{\dd}{\dd\sigma}\right|_{\sigma=0}
       \int F(m_h,\mathbf f_h+\sigma\mathbf g_h)\dlog{h}\dz\\
 &\quad=\int G(M_h)\langle\mathbf f_h,\mathbf g_h\rangle\dlog{h}\dz\\
 &\quad=\int G(M_h(z))\psi\left(\frac{s}{h}\right)K_h(y) f_s(z+y)g_s(z+y)
                 \dd y\dlog{s}\dlog{h}\dz\\
 &\quad=\int A_s f_sg_s\dlog{s}\dz .
 \end{aligned}
$$
The Hessian bound justifies differentiation under the integral.
The last equality uses translation in $z$ and the evenness of $K_h$.

\begin{lemma}[First variation and gradient bounds]\label{wl2.1}
\statementbookmark{Lemma}{First variation and gradient bounds}
For each $f=J,V$ one has
\begin{gather}
 c b_s\le A_s\le Cb_s,\qquad 0\le1-A_s\le C(1+M_s)^{-\frac{3}{2}},\label{w2.15}\\
 \int A_s|\nabla f_s|^2\dlog{s}\dx\dt
 =\int G(M_h)L_h^2\dlog{h}\dx\dt,\label{w2.16}\\
 \int\left(\frac{|\nabla(A_s f_s)|^2}{A_s}
               +b_s|\nabla T_s^0|^2\right)\dlog{s}\dx\dt\le C\mathcal E(f) .
 \label{w2.17}
\end{gather}
A quotient with zero numerator and denominator is assigned the value zero.
\end{lemma}

\begin{proof}
Restrict the positive average in \eqref{w2.14} to $s\le h\le2s$, $|y|\le h$.
This set has mass bounded below, and \eqref{w2.7}--\eqref{w2.8} give
$M_h(z+y)\sim M_s(z)$ there.
Thus $A_s\ge c b_s$.

For the upper bound suppose $M_s(z)<1$. From $G(v)\le C v^\delta$ and the same comparisons,
$$
 G(M_h(z+y))\le C b_s(z)\left(1+\frac{|y|}{h}\right)^{\frac{k\delta}{2}}
 \begin{cases}
 \left(\frac{h}{s}\right)^{\frac{(a+k-1)\delta}{2}},&h\ge s,\\
 \left(\frac{s}{h}\right)^{\frac{\delta}{2}},&h<s.
 \end{cases}
$$
If $M_s(z)\ge1$, use $1-G(v)\le C v^{-\frac{3}{2}}$ and the reverse comparisons to obtain
$$
 1-G(M_h(z+y))\le C M_s(z)^{-\frac{3}{2}}\left(1+\frac{|y|}{h}\right)^{\frac{3k}{4}}
 \begin{cases}
 \left(\frac{h}{s}\right)^{\frac{3}{4}},&h\ge s,\\
 \left(\frac{s}{h}\right)^{\frac{3(a+k-1)}{4}},&h<s .
 \end{cases}
$$
Both estimates are integrable against $\psi\left(\frac{s}{h}\right)K_h(y)\dd y\dlog{h}$, uniformly in $s$. Indeed
$$
 \begin{gathered}
 \max\left(\frac{k\delta}{2},\frac{3k}{4}\right)<k-1,\qquad
 \max\big(\frac{(a+k-1)\delta}{2},\frac{3}{4}\big)<2,\\
 \max\big(\frac{\delta}{2},\frac{3(a+k-1)}{4}\big)<a-2 .
 \end{gathered}
$$
Combine these bounds with $0\le A_s\le1$ for \eqref{w2.15}.
Interchanging $s,h$ and translating the height variable as in the first variation gives \eqref{w2.16}.

We prove \eqref{w2.17} by differentiating a regularized average.
The derivative $G'(v)$ is unbounded as $v\downarrow0$. For
$0<\eta<\frac{1}{2}$ put
$$
 G_\eta(v)=G\big(\sqrt{v^2+\eta^2}\big),\qquad
 A_{s,\eta}=\int\psi\left(\frac{s}{h}\right)K_h*G_\eta(M_h)\dlog{h}.
$$
Since $Q_h=m_hM_h$, \eqref{w2.6} yields
$$
 m_h|\nabla M_h|\le L_h+\frac{2Q_h}{\ell},\qquad
 |\nabla G_\eta(M_h)|\le C_\eta m_h^{-1}\left(L_h+\frac{2Q_h}{\ell}\right).
$$
Differentiation under the average is valid in the weak sense locally
for $r,s>0$. Indeed, by Cauchy--Schwarz in the averaging measure,
it suffices to integrate the square of the last bound against that
measure. Integration in $z$ eliminates $K_h$, and
$$
 \psi\left(\frac{s}{h}\right)m_h^{-2}
 =\frac{\ell^4s^2}{\alpha(N)^2}\beta_a\left(\frac{s}{h}\right)
 \le \frac{c_a\ell^4s^2}{\alpha(N)^2}.
$$
Now use \eqref{w2.6} on bounded intervals of $r,s$ away from zero.

By weighted Cauchy--Schwarz and then reversal of the order of
integration in the two lengths,
\begin{align*}
 \frac{|\nabla A_{s,\eta}|^2}{A_{s,\eta}}
 &\le\int \psi\left(\frac{s}{h}\right) K_h*
          \frac{|\nabla G_\eta(M_h)|^2}{G_\eta(M_h)}\dlog{h},\\
 \int\frac{|f_s\nabla A_{s,\eta}|^2}{A_{s,\eta}}\dlog{s}\dx\dt
 &\le\int Q_h^2\frac{|\nabla G_\eta(M_h)|^2}{G_\eta(M_h)}
                  \dlog{h}\dx\dt .
\end{align*}
We have $0\le vG_\eta'(v)\le G_\eta(v)$, and $G_\eta'=0$ on
$[1,\infty)$. Hence the integrand on the right satisfies
$$
 Q_h^2\frac{|\nabla G_\eta(M_h)|^2}{G_\eta(M_h)}
 \le G_\eta(M_h)m_h^2|\nabla M_h|^2\mathbf1_{\{M_h\le1\}}
 \le C G_\eta(M_h)\left(L_h^2+\frac{Q_h^2}{\ell^2}
                           \mathbf1_{\{M_h\le1\}}\right).
$$
The last expression is dominated by $C\left(L_h^2+Q_h^2/\ell^2\right)$, integrable
by \eqref{w2.6} and \eqref{w1.33}. Its limit is bounded by
$$
 C G(M_h)L_h^2+C\ell^{-2}m_h^2\min(1,M_h^p),
$$
since $G(v)\le Cv^\delta$. Dominated convergence and \eqref{w2.13}
therefore give
$$
 \limsup_{\eta\downarrow0}
 \int\frac{|f_s\nabla A_{s,\eta}|^2}{A_{s,\eta}}\dlog{s}\dx\dt
 \le C\mathcal E(f).
$$
The product rule yields
$$
 \frac{|\nabla(A_{s,\eta}f_s)|^2}{A_{s,\eta}}
 \le 2A_{s,\eta}|\nabla f_s|^2+
       2\frac{|f_s\nabla A_{s,\eta}|^2}{A_{s,\eta}} .
$$
Since $0<A_{s,\eta}\le1$ and $A_{s,\eta}\to A_s$, the integral of the first term on the right converges to twice the left side of \eqref{w2.16}. In $L^2(\dlog{s}\dx\dt)$ we therefore have, along a subsequence,
$$
 A_{s,\eta}f_s\longrightarrow A_sf_s\quad\text{strongly},\qquad
 \frac{\nabla(A_{s,\eta}f_s)}{\sqrt{A_{s,\eta}}}
       \rightharpoonup\mathbf g .
$$
For every smooth compactly supported test field $\boldsymbol\varphi$ away from the axis, dominated convergence gives $\sqrt{A_{s,\eta}}\boldsymbol\varphi\to\sqrt{A_s}\boldsymbol\varphi$ strongly in $L^2$. Pairing with the weakly convergent sequence and integrating by parts on the left gives
$$
 \nabla(A_sf_s)=\sqrt{A_s}\,\mathbf g,\qquad
 \frac{|\nabla(A_sf_s)|^2}{A_s}
   =\mathbf1_{\{A_s>0\}}|\mathbf g|^2
$$
almost everywhere, with quotient zero on $\{A_s=0\}$. Weak lower semicontinuity gives the first bound in \eqref{w2.17}.
The gradient identity extends across the axis. For almost every $(s,t)$ and a fixed smooth compactly supported test field, the error from a radial cutoff on $\epsilon<r<2\epsilon$ is bounded by
$$
 \frac{C}{\epsilon}
 \left(\int_\epsilon^{2\epsilon}r\dr\right)^{\frac{1}{2}}
 \|\mathbf1_{\{r<2\epsilon\}}A_s f_s\|_{L^2}
 \longrightarrow0 ,
$$
since $|A_s f_s|\le |f_s|\in L^2$. Thus the first bound holds for the weak gradient on all of $\R^3$ for both $J$ and $V$.
For the second use
$$
 b_s|\nabla T_s^0|^2
 \le C A_s|\nabla f_s|^2+
        C\frac{|\nabla(A_sf_s)|^2}{A_s}
$$
and \eqref{w2.16}.
\end{proof}

\medskip\noindent\textbf{Large normalized coefficients.}\enspace
For fixed $m_h$ the term $m_h^2\min(M_h^p,1)$ in \eqref{w2.13}
is constant once $M_h\ge1$. We use the radial dependence of $m_h$
to obtain a bound that grows like $M_h^{2-2\lambda}$ in this range.
Throughout the remainder of Part~II we fix $\lambda=\frac{1}{512}$.

\begin{lemma}[Radial estimate for large normalized coefficients]\label{wl2.2}
\statementbookmark{Lemma}{Radial estimate for large normalized coefficients}
For $f=J,V$ one has
\begin{equation}\label{w2.18}
 \begin{aligned}
 &\int_{r>e^{-5N}}\frac{b_h Q_h^2}{(1+M_h)^{2\lambda}}\dlog{h}\frac{\dx\dt}{\ell^2}
  +\int_{r>e^{-5N}}\frac{b_s|f_s|^2}{(1+M_s)^{2\lambda}}\dlog{s}\frac{\dx\dt}{\ell^2}\\
 &\qquad\le C\big(\mathcal E(f)+e^{-\frac{N}{2048}}H\big).
 \end{aligned}
\end{equation}
\end{lemma}

\begin{proof}
By \eqref{w2.8}, $|f_s|\le C m_s M_s=CQ_s$, so the second integral
is bounded by a constant times the first. For $M_h\le2$, since
$b_h=\min(1,M_h^\delta)$ and $p=2+\delta$,
$$
 \frac{b_h Q_h^2}{(1+M_h)^{2\lambda}}
 \le m_h^2\min(M_h^2,M_h^p)\le 4m_h^2\min(M_h^p,1) .
$$
For larger values use $\rho=\log r$. For $\rho\ge -\frac{11N}{2}$ and $N$
large enough,
$$
 \frac r\ell=\frac{r}{r+e^{-6N}}\ge\frac{1}{1+e^{-\frac{N}{2}}}\ge\frac34,
 \qquad \frac{\dx\dt}{\ell^2}=\frac{r^2}{\ell^2}\dd\rho\dz\dt.
$$
Use the cutoff $\zeta$ in the definition of $G$ and define, at
fixed $h,t,z$, the following function of $\rho$,
$$
 Z=m_h^2\big(1-\zeta\left(\frac{M_h}{2}\right)\big)M_h^{2-2\lambda}.
$$
The exponent $2-2\lambda$ leaves a factor $m_h^{2\lambda}$ in $Z=m_h^{2\lambda}Q_h^{2-2\lambda}$ on $M_h\ge2$. Its derivative contributes a negative multiple of $Z$, which will control the integral of $Z$ itself.
We have
$$
 \partial_\rho m_h=-2\frac r\ell m_h,\qquad
 \partial_\rho M_h=m_h^{-1}\partial_\rho Q_h+2\frac r\ell M_h .
$$
On $M_h\ge2$ differentiation gives
\begin{align*}
 \partial_\rho Z
 &=-4\frac r\ell Z+(2-2\lambda)m_h^2M_h^{1-2\lambda}\partial_\rho M_h\\
 &=-4\lambda\frac r\ell Z+
             (2-2\lambda)m_hM_h^{1-2\lambda}\partial_\rho Q_h\\
 &\le-3\lambda Z+C\sqrt Z\,|\partial_\rho Q_h|
 \le-2\lambda Z+C|\partial_\rho Q_h|^2 .
\end{align*}
On $1\le M_h\le2$ the function $(1-\zeta\left(\frac{v}{2}\right))v^{2-2\lambda}$ and
its derivative are bounded. Thus
$$
 |\partial_\rho Z|+2\lambda Z
 \le C m_h^2(1+|\partial_\rho M_h|)
 \le C m_h^2 +C|\partial_\rho Q_h|^2 .
$$
Since $Z$ vanishes on $M_h\le1$, we conclude that
$$
 \partial_\rho Z+2\lambda Z
 \le C m_h^2\mathbf1_{\{1\le M_h\le2\}}+
          C\mathbf1_{\{M_h\ge1\}}|\partial_\rho Q_h|^2 .
$$
A linear cutoff across a transition of length $\frac{N}{2}$ would leave an error of order $N^{-1}$ times the unweighted integral of $Z$. To obtain an exponentially small error we use part of the term $2\lambda Z$ to absorb the derivative of the cutoff. Take
$$
 \eta(\rho)=
 \begin{cases}
 0,&\rho\le -\frac{11N}{2},\\
 \displaystyle\frac{e^{\lambda(\rho+\frac{11N}{2})}-1}{e^{\frac{\lambda N}{2}}-1},
       &-\frac{11N}{2}<\rho<-5N,\\
 1,&\rho\ge-5N .
 \end{cases}
$$
On the transition interval,
$$
 \frac{\dd\eta}{\dd\rho}
 =\lambda\eta+\frac{\lambda}{e^{\frac{\lambda N}{2}}-1}
 \le\lambda\eta+Ce^{-\frac{\lambda N}{2}}.
$$
For $L>-5N$, integration by parts gives
$$
 \int_{-\frac{11N}{2}}^L\eta\,\partial_\rho Z\dd\rho
   = Z(L)-\int_{-\frac{11N}{2}}^L\frac{\dd\eta}{\dd\rho}Z\dd\rho .
$$
Dropping $Z(L)\ge0$ and using $Z\le C Q_h^2$ gives
$$
 \begin{aligned}
 \lambda\int_{-5N}^L Z\dd\rho
 &\le C\int_{-\frac{11N}{2}}^L
     \big(m_h^2\min(M_h^p,1)+G(M_h)r^2 L_h^2\big)\dd\rho\\
 &\quad+Ce^{-\frac{\lambda N}{2}}\int_{-\frac{11N}{2}}^L Q_h^2\dd\rho .
 \end{aligned}
$$
Here $|\partial_\rho Q_h|\le rL_h$ and $G=1$ on $[1,\infty)$.
Let $L\to\infty$ and integrate in $h,z,t$. The first integral is bounded
by $C\mathcal E(f)$ since $r^2\dd\rho=r\dr$ and $\frac r\ell\ge\frac{3}{4}$.
The last term is bounded by
$$
 Ce^{-\frac{\lambda N}{2}}\int Q_h^2\dlog{h}\frac{\dx\dt}{\ell^2}
 \le Ce^{-\frac{N}{1024}}N^2H\le Ce^{-\frac{N}{2048}}H .
$$
For $M_h\ge2$ we have $b_h=1$, so
$$
 \frac{b_h Q_h^2}{(1+M_h)^{2\lambda}}
 \le m_h^2M_h^{2-2\lambda}=Z .
$$
This completes the proof.
\end{proof}

\begin{lemma}[Smallness supplied by the circulation]\label{wl2.4}
\statementbookmark{Lemma}{Smallness supplied by the circulation}
Let $A_s^J$ denote the weight for $f=J$ in \eqref{w2.14}.
Then
\begin{equation}\label{w2.25}
 \int_{e^{-3N}<r<e^{-N}}\left(m_s^{-\delta}|J_s|^p
                  +m_s^2(A_s^J)^{\frac{p}{\delta}}\right)\dlog{s}\frac{\dx\dt}{r^2}
 \le C\mathcal E(J) .
\end{equation}
\end{lemma}
\begin{proof}
Combine the bound after \eqref{w2.1} with \eqref{w2.8}. On the
principal annulus this yields
$$
 |J_s|\le C m_s\min(M_s^J,1).
$$
Thus, by \eqref{w2.15},
$$
 \begin{gathered}
 m_s^{-\delta}|J_s|^p
 \le C m_s^{p-\delta}\min\big((M_s^J)^p,1\big),\\
 m_s^2(A_s^J)^{\frac{p}{\delta}}
 \le C m_s^2\min\big((M_s^J)^p,1\big).
 \end{gathered}
$$
Now $p-\delta=2$ and $\dx\dt/r^2\le4\dx\dt/\ell^2$ on $e^{-3N}<r<e^{-N}$, so \eqref{w2.13} proves the assertion.
\end{proof}

The error $e^{-\frac{N}{2048}}H$ in \eqref{w2.18} must be absorbed by
$\mathcal E$. For $M_h\le\frac{1}{2}$, the power law for $G$ gives
$$
 \Theta_h=\frac{G(M_h)}p\,Q_h^2\sim M_h^\delta Q_h^2 .
$$
Thus $\Theta_h$ need not control $Q_h^2$ when $M_h$ is small.
We obtain the needed comparison at the first crossing.
First we show that the $V$ equation must account for at least half of $H$. Its source then forces a portion of the integral of $J^2/r^2$ to lie where $|J|\ge e^{2N}$. This is where we can use \eqref{w2.25} to recover the required lower bound.

\begin{lemma}[Lower bound at the first crossing]\label{wl2.5}
\statementbookmark{Lemma}{Lower bound at the first crossing}
Suppose $\kappa>0$ is sufficiently small.
At the first crossing in \eqref{w1.23}, for all sufficiently large $N$,
\begin{equation}\label{w2.26}
 \mathcal E(J)\ge cN^{-2}e^{-12\delta N}H,
 \qquad
 e^{-\frac{N}{2048}}H\le\mathcal E(J) .
\end{equation}
\end{lemma}
\begin{proof}
By incompressibility, \eqref{w1.16} and \eqref{w1.22},
$$
 \begin{aligned}
 &\frac12\|J(t_1)\|_{L^2}^2+\int_I \big(\|\nabla J\|_{L^2}^2+\|J(t,0,\cdot)\|_{L^2_z}^2\big)\dt\\
 &\quad=\frac12\|J(t_0)\|_{L^2}^2-\int \mathbf G\cdot\nabla J\dx\dt\\
 &\quad\le\frac12\|J(t_0)\|_{L^2}^2+\frac12\int_I\|\nabla J\|_{L^2}^2\dt
                          +\frac12\|\mathbf G\|^2 .
 \end{aligned}
$$
Thus \eqref{w1.32}--\eqref{w1.33} yield
$$
 \|J(t_1)\|_{L^2}^2+\int_I \big(\|\nabla J\|_{L^2}^2+\|J(t,0,\cdot)\|_{L^2_z}^2\big)\dt
 \le C(\kappa^2+e^{-\frac{N}{16}})H .
$$
Take $\kappa$ small and $N$ large so that this is at most $\frac{H}{4}$.
By \eqref{w1.23} and \eqref{w1.32},
$$
 \|V(t_1)\|_{L^2}^2+\int_I \big(\|\nabla V\|_{L^2}^2+\|V(t,0,\cdot)\|_{L^2_z}^2\big)\dt\ge \frac{H}{2} .
$$
Testing the second equation of \eqref{w1.22} by $V$ gives
$$
 \begin{aligned}
 &\frac12\|V(t_1)\|_{L^2}^2
    +\int_I \left(\|\nabla V\|_{L^2}^2+\|V(t,0,\cdot)\|_{L^2_z}^2\right)\dt\\
 &\qquad=\frac12\|V(t_0)\|_{L^2}^2
     -2N^{\frac{1}{4}}\int\Gamma J V\frac{\dx\dt}{r^2}.
 \end{aligned}
$$
By \eqref{w1.32} and \eqref{w1.34} the initial term and the integral
outside the principal annulus are bounded by
$C(e^{-\frac{N}{2}}+N^{\frac{1}{4}}e^{-\frac{N}{16}})H$. Hence
$$
 N^{\frac{1}{4}}\left|\int_{e^{-3N}<r<e^{-N}}\Gamma J V\frac{\dx\dt}{r^2}\right|
 \ge c H .
$$
Since $|u^\theta|/r\le|\nabla u|$, the energy inequality and \eqref{w1.33} give
$$
 \begin{gathered}
 \begin{aligned}
 \int_{e^{-3N}<r<e^{-N}}\Gamma^2\frac{\dx\dt}{r^2}
 &=\int_{e^{-3N}<r<e^{-N}}|u^\theta|^2\dx\dt\\
 &\le e^{-2N}\int_I\left\|\frac{u^\theta}{r}\right\|_{L^2}^2\dt\le C_0 e^{-2N},
 \end{aligned}\\
 \int_{e^{-3N}<r<e^{-N}}V^2\frac{\dx\dt}{r^2}
 \le4\int |V|^2\frac{\dx\dt}{\ell^2}\le C N^2 H .
 \end{gathered}
$$
By Cauchy--Schwarz and $H\ge e^{5N}$,
$$
 \begin{aligned}
 N^{\frac{1}{4}}\int_{\substack{e^{-3N}<r<e^{-N}\\ |J|<e^{2N}}}
   |\Gamma J V|\frac{\dx\dt}{r^2}
 &\le C_0 N^{\frac{5}{4}}e^N\sqrt H\\
 &\le C_0N^{\frac{5}{4}}e^{-\frac{3N}{2}}H\le e^{-N}H .
 \end{aligned}
$$
For the remaining set use $N^{\frac{1}{4}}\alpha(N)=\kappa\le1$ in
$$
 cH\le N^{\frac{1}{4}}\alpha(N)
  \left(\int_{\substack{e^{-3N}<r<e^{-N}\\ |J|\ge e^{2N}}}J^2\frac{\dx\dt}{r^2}\right)^{\frac{1}{2}}
  \left(\int_{e^{-3N}<r<e^{-N}}V^2\frac{\dx\dt}{r^2}\right)^{\frac{1}{2}}.
$$
We obtain
\begin{equation}\label{w2.27}
 \int_{\substack{e^{-3N}<r<e^{-N}\\ |J|\ge e^{2N}}}J^2\frac{\dx\dt}{r^2}\ge c N^{-2} H .
\end{equation}

We choose the shortest retained length so that the discarded frequencies are negligible even after multiplication by $r^{-2}\le e^{6N}$, while the weights $m_s^\delta$ on the retained lengths remain small enough. On the principal annulus, $s\ge e^{-8N}$ gives $m_s^\delta\le e^{14\delta N}$. The threshold in \eqref{w2.27} will recover a factor $e^{2\delta N}$.
Retain the lengths $s\ge e^{-8N}$ in the reconstruction \eqref{w2.2} and write
$$
 J_*=\int_{e^{-8N}}^\infty W_s J_s\dlog{s} .
$$
By \eqref{w2.2}, the $L^2_z$ multiplier of $J\mapsto J-J_*$ can be represented by
$$
 \int_0^{e^{-8N}} W(s\xi)^2\dlog{s}.
$$
It vanishes for $|\xi|\le e^{8N}/2$ and is bounded by one. Since $r>e^{-3N}$ on the principal annulus, Plancherel gives
$$
 \int_{e^{-3N}<r<e^{-N}}|J-J_*|^2\frac{\dx\dt}{r^2}
 \le 4e^{-16N}e^{6N}\int|\partial_z J|^2\dx\dt\le 4e^{-10N}H .
$$
The set $|J-J_*|>\frac{|J|}{2}$ therefore accounts for at most $16e^{-10N}H$ of the left side of \eqref{w2.27}.
On its complement $|J_*|\ge \frac{|J|}{2}$. It follows that
$$
 \begin{aligned}
 \int_{e^{-3N}<r<e^{-N}}|J_*|^p\frac{\dx\dt}{r^2}
 &\ge \left(\frac{e^{2N}}{2}\right)^\delta
       \int_{\substack{e^{-3N}<r<e^{-N}\\ |J_*|\ge \frac{e^{2N}}{2}}}|J_*|^2\frac{\dx\dt}{r^2}\\
 &\ge c N^{-2} e^{2\delta N}H .
 \end{aligned}
$$

At fixed $t,r$ apply Minkowski's inequality, first on finite length
intervals. Since $\|k_s\|_{L^1_z}=\|k_1\|_{L^1_z}$, this gives
$$
 \|J_*\|_{L^p_z}\le C\int_{e^{-8N}}^\infty\|J_s\|_{L^p_z}\dlog{s} .
$$
Applying H\"older's inequality with weights $m_s^{\frac{\delta}{p}}$ and $m_s^{-\frac{\delta}{p}}$ yields
$$
 \begin{aligned}
 \|J_*\|_{L^p_z}^p
 &\le C\left(\int_{e^{-8N}}^\infty m_s^{\frac{\delta}{p-1}}\dlog{s}\right)^{p-1}
         \int_{e^{-8N}}^\infty m_s^{-\delta}\|J_s\|_{L^p_z}^p\dlog{s}\\
 &\le C m_{e^{-8N}}^\delta
         \int_{e^{-8N}}^\infty m_s^{-\delta}\|J_s\|_{L^p_z}^p\dlog{s} .
 \end{aligned}
$$
Since $m_s$ is proportional to $s^{-1}$, the first integral equals $((p-1)/\delta)m_{e^{-8N}}^{\delta/(p-1)}$.
One can first use finite upper limits and then pass to the $L_z^2$ limit in \eqref{w2.2} by Fatou's lemma along an almost everywhere convergent subsequence.
On $e^{-3N}<r<e^{-N}$,
$$
 m_{e^{-8N}}=\frac{\alpha(N)}{\ell^2 e^{-8N}}\le e^{6N}e^{8N}=e^{14N}.
$$
Integrating in $r,t$ and using \eqref{w2.25} now gives
$$
 c N^{-2}e^{2\delta N}H
 \le\int_{e^{-3N}<r<e^{-N}}|J_*|^p\frac{\dx\dt}{r^2}
 \le Ce^{14\delta N}\mathcal E(J) .
$$
This proves the first estimate in \eqref{w2.26}. Since $12\delta<\frac{1}{2048}$,
$$
 e^{-\frac{N}{2048}}H
 \le C N^2 e^{-(\frac{1}{2048}-12\delta)N}\mathcal E(J)\le \mathcal E(J) ,
$$
which proves the second.
\end{proof}

\section{The vorticity sources and the entropy identity}\label{sec:sources}

In this section and in Section~\ref{wavetransport} we work at the
first crossing \eqref{w1.23}, with $\kappa$ sufficiently small and $N$
sufficiently large as in Lemma~\ref{wl2.5}. In particular,
$$
 e^{-\frac{N}{2048}}H\le\mathcal E(J)\le\mathcal E .
$$
This lower bound was obtained from the quadratic energy identities
and the estimates of Section~\ref{wavebegin}, independently of the
transport estimates to follow. We estimate the two sources in
\eqref{w1.22} separately. By
\eqref{eqJ} and \eqref{primitive},
$$
 \begin{gathered}
 \operatorname{div}\mathbf G
 =\operatorname{div}\left[
 \frac{\Gamma}{r}\left(\partial_z\ur e_r-\partial_r\ur e_z\right)\right],\\
 -\frac{2N^{\frac{1}{4}}}{r^2}\Gamma J
   =\frac{N^{\frac{1}{4}}}{r^4}\partial_z(\Gamma^2).
 \end{gathered}
$$
For the first we recover $\nabla\left(u^r/r\right)$ from $V=N^{\frac{1}{4}}\Omega$.
For the second we use the derivative of $\Gamma^2$ to estimate
$W_s(\Gamma J)$ directly.

\medskip
\noindent\textbf{Splitting according to the size of the coefficients.}
For either $f=J,V$, the two space-time integrals in
\eqref{w2.13} control different quantities on the two ranges of the
normalized average $M_s=Q_s/m_s$ from \eqref{w2.5}. Indeed,
$$
 \int_{M_s\ge1}|\nabla f_s|^2\dlog{s}\dx\dt
 +\int_{M_s\le2}m_s^{-\delta}|f_s|^p\dlog{s}\frac{\dx\dt}{\ell^2}
 \le C\mathcal E(f).
$$
The first term is controlled by \eqref{w2.15}--\eqref{w2.16}.
For the second, \eqref{w2.8} gives $m_s^{-\delta}|f_s|^p\le C m_s^2 M_s^p$.
On $M_s\le2$ we have $M_s^p\le 2^p\min(M_s^p,1)$, so the last term of \eqref{w2.13} applies.
We separate these two ranges before reconstructing the velocity.
Choose $\chi_0\in C^\infty([0,\infty))$ with
$0\le\chi_0\le1$, $\chi_0=1$ on $[0,1]$ and $\chi_0=0$ on $[2,\infty)$.
The superscript $\flat$ denotes the part that vanishes for $M_s\ge2$,
and $\sharp$ the part that vanishes for $M_s\le1$. Both coefficients can be nonzero simultaneously only when $1<M_s<2$. We set
\begin{equation}\label{w2.28}
\begin{gathered}
 c_s^\flat(f)=\chi_0(M_s)f_s,\qquad
 c_s^\sharp(f)=(1-\chi_0(M_s))f_s,\\
 f^\iota=\int_0^\infty W_s c_s^\iota(f)\dlog{s}
 \quad (\iota\in\{\flat,\sharp\}),\qquad
 f=f^\flat+f^\sharp .
\end{gathered}
\end{equation}
We first split the coefficients $W_sf$ and then reconstruct
$f^\flat,f^\sharp$ by \eqref{w2.2}.
In general $W_s(f^\flat)\ne c_s^\flat(f)$ because the cutoff
$\chi_0(M_s)$ depends on $z$ and $s$.
\begin{lemma}[Splitting the wavelet coefficients]\label{sec:wave-sources}
\statementbookmark{Lemma}{Splitting the wavelet coefficients}
For $f=J,V$ the decomposition \eqref{w2.28} satisfies
\begin{gather}
 \int |\nabla c_s^\sharp(f)|^2\dlog{s}\dx\dt
       +\|\nabla f^\sharp\|^2
 \le C\mathcal E(f),
 \qquad \|r f^\sharp\|^2\le C\|r f\|^2, \label{w2.29}\\
 \int m_s^{-\delta}|c_s^\flat(f)|^p\dlog{s}\frac{\dx\dt}{\ell^2}
 \le C\mathcal E(f),
 \qquad |c_s^\flat(f)|\le C m_s .\label{w2.30}
\end{gather}
\end{lemma}
\begin{proof}
At each length $s$,
$$
 \nabla c_s^\sharp(f)=\big(1-\chi_0(M_s)\big)\nabla f_s
   -f_s\chi_0'(M_s)\nabla M_s .
$$
By \eqref{w2.8} and $Q_s=m_sM_s$,
$$
 |f_s|\le C m_s M_s,\qquad
 m_s|\nabla M_s|
 \le |\nabla Q_s|+\frac{2Q_s}{\ell}\le L_s+\frac{2Q_s}{\ell} .
$$
Consequently
$$
 |\nabla c_s^\sharp(f)|^2\le C A_s|\nabla f_s|^2
   +C\mathbf 1_{\{1\le M_s\le2\}}\left(L_s^2+\frac{m_s^2}{\ell^2}\right).
$$
Here $A_s\ge c$ on $\{M_s\ge1\}$ by \eqref{w2.15}.
Integrating, using \eqref{w2.16} for the first term and
\eqref{w2.13} for the other two, gives the coefficient bound in
\eqref{w2.29}. Since $|c_s^\sharp(f)|\le |f_s|$, the cutoff argument in the proof of Lemma~\ref{wl2.1} again gives the weak gradient across the axis. Reconstruction commutes with the derivatives at fixed $s$
and with multiplication by $r$. Thus \eqref{w2.2} gives
$$
 \|\nabla f^\sharp\|^2\le\int|\nabla c_s^\sharp(f)|^2\dlog{s}\dx\dt,\qquad
 \|r f^\sharp\|^2\le\int r^2|f_s|^2\dlog{s}\dx\dt=\|rf\|^2.
$$
Since $p=2+\delta$ and $c_s^\flat(f)$ vanishes for $M_s\ge2$,
$$
 |c_s^\flat(f)|\le C m_s\min(M_s,1),\qquad
 m_s^{-\delta}|c_s^\flat(f)|^p\le C m_s^2\min(M_s^p,1).
$$
Integration with weight $\ell^{-2}$ gives \eqref{w2.30} by \eqref{w2.13}.
\end{proof}

\medskip
\noindent\textbf{Recovering the velocity gradient.}
Apply Lemma~\ref{wl1.1} to $\Omega=N^{-\frac{1}{4}}(V^\sharp+V^\flat)$.
The fields $Y^\sharp$ and $Y^\flat$ below are the respective
contributions to $\nabla\left(u^r/r\right)$. We keep the length $j$ visible in the
second contribution because \eqref{w2.30} estimates each coefficient
before reconstruction,
\begin{equation}\label{w2.31}
\begin{gathered}
 \nabla\ur=Y^\sharp+Y^\flat,\qquad
 Y^\iota=\frac{1}{N^{\frac{1}{4}}}\nabla\partial_z\Delta_5^{-1} V^\iota
 \quad(\iota\in\{\sharp,\flat\}),\\
 Y^\flat=\int_0^\infty Y_j\dlog{j},\qquad
 Y_j=\frac{1}{N^{\frac{1}{4}}}\nabla\partial_z\Delta_5^{-1} W_j c_j^\flat(V).
\end{gathered}
\end{equation}
In this formula gradients are identified with their radial and axial components. In particular, the
pointwise magnitude of the gradient of a scalar depending only on $r,z$ is unchanged
by passing from two to four horizontal variables. The scalar reconstructions
converge in $L^2$ for both $r\dr\dz$ and $r^3\dr\dz$, also after
time integration, by applying \eqref{w2.2} to the tails.
For $f=V$, differentiation of the reconstructed terms is justified
in $L^2(\dx\dt)$ since \eqref{w2.29} and \eqref{w2.2} give
$$
 \int |\partial_z c_s^\flat(V)|^2\dlog{s}\dx\dt
 \le 2\|\partial_z V\|^2+2\int|\partial_z c_s^\sharp(V)|^2\dlog{s}\dx\dt
 <\infty .
$$
Thus both inputs satisfy the hypotheses of Lemma~\ref{wl1.1}.
For the velocity gradients in \eqref{w2.31} convergence in the
three-dimensional measure follows from \eqref{ell}, and convergence
in the five-dimensional measure follows from the multiplier
$\nabla\partial_z\Delta_5^{-1}$, whose symbol has norm at most one.

For a function $g$ whose axial Fourier support is separated from $0$,
we write $\partial_z^{-1}g$ for the function with axial Fourier
transform $(i\xi)^{-1}\widehat g(\xi)$. In particular
$\partial_z(\partial_z^{-1}g)=g$ and this convention fixes the
integration constant.
\begin{lemma}[Gradient of the radial velocity quotient]\label{wl2.6}
\statementbookmark{Lemma}{Gradient of the radial velocity quotient}
For $Y_j$ in \eqref{w2.31}, set $Z_j=N^{\frac{1}{4}}|Y_j|$. Then
\begin{gather}
 \int |Y^\sharp|^2\frac{\dx\dt}{\ell^2}+N\|\nabla Y^\sharp\|^2
    \le C\sqrt N\,\mathcal E, \label{w2.32}\\
 Z_j\le C m_j,\qquad
 \int m_j^{-\delta} Z_j^p\dlog{j}\frac{\dx\dt}{\ell^2}\le C\mathcal E(V) . \label{w2.33}
\end{gather}
The bounds in \eqref{w2.33} also hold for
$$
  \frac{N^{\frac{1}{4}}}{j}|\partial_z^{-1}Y_j|,
  \qquad N^{\frac{1}{4}}j|\partial_zY_j|.
$$
We may enlarge $Z_j$ by adding these two terms and finitely many
absolute values of convolutions of any of the three terms in $z$,
provided the kernels are uniformly bounded in $L^1_z$.
The constants may depend on this bound and on the number of terms.
\end{lemma}

\begin{proof}
By \eqref{ell} and \eqref{w2.29},
$$
 \sqrt N\left(\|\nabla Y^\sharp\|^2+
  \int_I\sup_{r>0}\|Y^\sharp(t,r,\cdot)\|_{L^2_z}^2\dt\right)
 \le C\|\partial_z V^\sharp\|^2\le C\mathcal E(V).
$$
On $r\le e^{-N}$ the trace estimate costs a factor of order $N$, since
$$
 \int_0^{e^{-N}}\frac{r\dr}{(r+e^{-6N})^2}
 \le \int_0^{e^{-N}}\frac{\dr}{r+e^{-6N}}
 =\log(1+e^{5N})\le C N .
$$
For $r>e^{-N}$ use $\ell^{-2}\le e^{4N}r^2$ and five-dimensional Plancherel
to obtain
\begin{align*}
 \int_{r>e^{-N}}|Y^\sharp|^2\frac{\dx\dt}{\ell^2}
 &\le e^{4N}\|rY^\sharp\|^2
 \le N^{-\frac{1}{2}}e^{4N}\|rV^\sharp\|^2\\
 &\le C N^{-\frac{1}{2}}e^{4N}\|rV\|^2
 \le C_0 e^{-N}H .
\end{align*}
The last inequality follows from \eqref{rf}. For large $N$,
\eqref{w2.26} gives $C_0e^{-N}H\le e^{-\frac{N}{2048}}H\le\mathcal E(J)$.
Combining the two radial ranges proves \eqref{w2.32}.

We prove \eqref{w2.33} in Cartesian coordinates $(x',z)\in\R^4\times\R$,
$r=|x'|$. For a function radial in $x'$, the magnitude of the
horizontal gradient is $|\partial_r f|$. Omitting the area of the
unit three-sphere, $\dd x'=r^3\dr$ on radial integrands, whence
\begin{equation}\label{w2.34}
 m_j^{-\delta}\frac{\dx\dt}{\ell^2}
 =\left(\frac{j}{\alpha(N)}\right)^\delta \ell^{2\delta-2}r\dr\dz\dt
 =\left(\frac{j}{\alpha(N)}\right)^\delta r^{-2}\ell^{2\delta-2}\dd x'\dz\dt .
\end{equation}
Let $K_j^{\rm ell}$ denote the convolution kernel of
$\nabla\partial_z\Delta_5^{-1}W_j$ on $\R^4\times\R$. We claim
\begin{equation}\label{w2.35}
\begin{gathered}
 |K_j^{\rm ell}(x',y)|\le
 \frac{C\,\Phi_j(x')}{j\left(1+\frac{|y|}{j}\right)^2},\\
 \Phi_j(x')=j^{-4}
 \left[\left(\frac j{|x'|}\right)^2+
       \left(\frac j{|x'|}\right)^3\right]e^{-c\frac{|x'|}{j}}.
\end{gathered}
\end{equation}
Let $P_t(x')=(4\pi t)^{-2}e^{-|x'|^2/(4t)}$. By the heat kernel representation of $-\Delta_5^{-1}$, the components with $\nu=0,1$ horizontal derivatives are given by
$$
 -\int_0^\infty \nabla_{x'}^\nu P_t(x')\,
  \mathcal F^{-1}_{\xi\to y}\!\left[(i\xi)^{2-\nu}W(j\xi)e^{-t\xi^2}\right]\dd t .
$$
Rescaling to $j\xi$ and integrating by parts twice on $\frac{1}{2}<j|\xi|<2$ bounds the inverse Fourier transform by
$Cj^{\nu-3}e^{-ct/j^2}\left(1+\frac{|y|}{j}\right)^{-2}$.
Indeed, differentiating the rescaled Gaussian up to twice costs at most a factor $C\left(1+t/j^2\right)^2$, which is absorbed by decreasing $c$ on this frequency annulus.
The Gaussian derivative bound then gives \eqref{w2.35} since
$$
 \int_0^\infty t^{-2-\frac{\nu}{2}}e^{-c\left(\frac{|x'|^2}{t}+\frac{t}{j^2}\right)}\dd t
 \le C|x'|^{-2-\nu}e^{-c'\frac{|x'|}{j}}.
$$
Here we used $|x'|^2/t+t/j^2\ge2|x'|/j$ and $t=|x'|^2v$.
In particular, $\|\Phi_j\|_{L^1(\R^4)}=\|\Phi_1\|_{L^1(\R^4)}<\infty$.

We next control the convolutions in the two decreasing radial weights
$$
 \ell^{-2},\qquad r^{-2}\ell^{2\delta-2}.
$$
For either weight $w$, and $0<\sigma\le1$, one has
$w(\sigma r)\le \sigma^{-4+2\delta}w(r)$, since
$\ell(\sigma r)\ge\sigma\ell(r)$. For the Euclidean ball $B_4(x',L)\subset\R^4$ of radius $L>0$, we have
$$
 \frac1{|B_4(x',L)|}\int_{B_4(x',L)}w(|v|)\dd v\le C_\delta w(r).
$$
For $L\le \frac{r}{2}$ this follows from $|v|\ge \frac{r}{2}$.
Otherwise the ball lies in $B_4(0,3L)$ and
$$
 L^{-4}\int_0^{3L}w(b)b^3\dd b
 \le 3^4 w(3L)\int_0^1\sigma^{-1+2\delta}\dd\sigma
 \le \frac{3^4}{2\delta}w(r).
$$
Since the superlevel sets of $\Phi_j$ are balls centered at zero, integration over these levels gives
$$
 (\Phi_j*_{x'}w)(x')\le C_\delta w(r)\|\Phi_j\|_{L^1(\R^4)}\le C_\delta' w(r).
$$
By \eqref{w2.31} and \eqref{w2.35}, for $q=p,\infty$,
Young's inequality in $z$ gives
$$
 \|Z_j(x',\cdot)\|_{L^q_z}
 \le C\int_{\R^4}\Phi_j(x'-v)\|c_j^\flat(V)(v,\cdot)\|_{L^q_z}\dd v .
$$
Here a radial function of $x'$ is evaluated at $r=|x'|$.
For $q=\infty$ use $|c_j^\flat(V)|\le C m_j$ from \eqref{w2.30} and
the preceding convolution estimate with $w=\ell^{-2}$,
$$
 \|Z_j(x',\cdot)\|_{L^\infty_z}
 \le C\frac{\alpha(N)}j(\Phi_j*_{x'}\ell^{-2})(x')
 \le C_\delta\frac{\alpha(N)}{j\ell^2}=C_\delta m_j .
$$
For $q=p$, take $w=r^{-2}\ell^{2\delta-2}$.
H\"older's inequality in $v$ and Tonelli's theorem give
\begin{align*}
 \int w Z_j^p\dd x'\dz
 &\le C\int w(|x'|)\int_{\R^4}\Phi_j(x'-v)
                \|c_j^\flat(V)(v,\cdot)\|_{L^p_z}^p\dd v\dd x'\\
 &\le C\int (\Phi_j*_{x'}w)|c_j^\flat(V)|^p\dd x'\dz\\
 &\le C_\delta\int w|c_j^\flat(V)|^p\dd x'\dz .
\end{align*}
Multiply by $(j/\alpha(N))^\delta$, integrate in time and length, and apply
\eqref{w2.34} and \eqref{w2.30}. These calculations hold for the
$L^2$ reconstructions since the kernels are integrable. Finally,
$Y_j$ has Fourier support in $\frac{1}{2}<j|\xi|<2$. On this set both
$(ij\xi)^{-1}$ and $ij\xi$ coincide with smooth multipliers cut off to
$\frac{1}{4}<j|\xi|<4$. Their convolution kernels have uniformly bounded
$L^1$ norm by rescaling. Young's inequality in $z$ proves the last
assertion, since the weights are independent of $z$.
\end{proof}

Products of coefficients of comparable lengths can have arbitrarily
low output frequency. We shall sum such products in absolute value
before projecting onto the output band.

\begin{lemma}[Summation in the axial length]\label{lengthsum}
\statementbookmark{Lemma}{Summation in the axial length}
Let $1<q<2$ and $0\le g\in L^\infty((0,\infty))$. At each fixed radius,
\begin{equation}\label{w2.36}
 \left(\int_0^\infty m_j g(j)\dlog{j}\right)^2
 \le C_q\|g\|_{L^\infty((0,\infty))}^{2-q}
       \int_0^\infty m_j^2 g(j)^q\dlog{j} .
\end{equation}
\end{lemma}
\begin{proof}
By homogeneity it suffices to treat $\|g\|_{L^\infty((0,\infty))}=1$.
Write $S=\int_0^\infty m_j^2 g(j)^q\dlog{j}$ and assume $0<S<\infty$.
Since $m_j=\alpha(N)/(\ell^2j)$, the change of variable $v=m_j$ yields
$$
 \int_{m_j\le\sqrt S}m_jg(j)\dlog{j}
 \le\int_0^{\sqrt S}v\,\frac{\dd v}{v}=\sqrt S .
$$
On the complement, H\"older's inequality gives
$$
 \int_{m_j>\sqrt S} m_j g(j)\dlog{j}
 \le S^{\frac{1}{q}}
  \left(\int_{\sqrt S}^\infty
        v^{\frac{q-2}{q-1}}\frac{\dd v}{v}\right)^{\frac{q-1}{q}}
 =C_q\sqrt S .
$$
The cases $S=0$ and $S=\infty$ follow directly.
\end{proof}

The superscripts in $A_s^J,A_s^V$ and $M_s^J,M_s^V$ specify
the input of the square function. In particular, the coefficient
multiplying the source is computed from the field being tested.

\begin{prop}[The two vorticity sources]\label{wp2.1}
\statementbookmark{Proposition}{The two vorticity sources}
Under the assumptions of Lemma~\ref{wl2.5},
\begin{gather}
 \left|\int A_s^J J_s W_s\operatorname{div}\mathbf G\dlog{s}\dx\dt\right|
 \le C\kappa\mathcal E + C e^{-\frac{N}{64}}H, \label{w2.37}\\
 2N^{\frac{1}{4}}\left|\int A_s^V V_s W_s(\Gamma J)\dlog{s}\frac{\dx\dt}{r^2}\right|
 \le C\kappa\mathcal E+C e^{-\frac{N}{64}}H . \label{w2.38}
\end{gather}
\end{prop}

\begin{proof}
\emph{The source in the $J$ equation.}
The axial convolution commutes with the Cartesian divergence.
By \eqref{w2.17}, $A_s^J J_s$ has a square integrable spatial gradient on all of $\R^3$.
Weak integration by parts and \eqref{w2.17} yield
\begin{align*}
 &\left|\int A_s^J J_s W_s\operatorname{div}\mathbf G\dlog{s}\dx\dt\right|\\
 &\quad=\left|\int\nabla(A_s^J J_s)\cdot W_s\mathbf G\dlog{s}\dx\dt\right|\\
 &\quad\le
 \left(\int\frac{|\nabla(A_s^J J_s)|^2}{A_s^J}\dlog{s}\dx\dt\right)^{\frac{1}{2}}
 \left(\int A_s^J|W_s\mathbf G|^2\dlog{s}\dx\dt\right)^{\frac{1}{2}}\\
 &\quad\le C\mathcal E(J)^{\frac{1}{2}}
 \left(\int A_s^J|W_s\mathbf G|^2\dlog{s}\dx\dt\right)^{\frac{1}{2}}.
\end{align*}
Outside the annulus $e^{-3N}<r<e^{-N}$, $A_s^J\le1$ and
\eqref{w2.2}, \eqref{w1.34} bound the last square integral there by
$Ce^{-\frac{N}{16}}H$. On the annulus we have $|W_s\mathbf G|=r^{-1}|W_s(\Gamma\nabla\left(u^r/r\right))|$ since $W_s$ acts only in $z$.
It therefore remains to bound
\begin{equation}\label{w2.39}
 \int_{e^{-3N}<r<e^{-N}} A_s^J|W_s(\Gamma\nabla\ur)|^2\dlog{s}\frac{\dx\dt}{r^2} .
\end{equation}
For the part involving $Y^\sharp$, \eqref{w1.21} and \eqref{w2.32}
give, since $\frac{\ell}{r}\le2$ on that annulus,
\begin{align*}
 \int_{e^{-3N}<r<e^{-N}} A_s^J|W_s(\Gamma Y^\sharp)|^2\dlog{s}\frac{\dx\dt}{r^2}
 &\le \int_{e^{-3N}<r<e^{-N}}|\Gamma Y^\sharp|^2\frac{\dx\dt}{r^2}\\
 &\le 4\alpha(N)^2\int |Y^\sharp|^2\frac{\dx\dt}{\ell^2}
 \\
 &\le C\alpha(N)^2\sqrt N\,\mathcal E
 \le C\kappa^2\mathcal E .
\end{align*}

\smallskip
\emph{The field $Y^\flat$ at lengths $j\ge \frac{s}{16}$.}
The output length is $s$ and the input length in \eqref{w2.31} is $j$.
At fixed ratio $\mu=\frac{j}{s}>0$, we claim
\begin{equation}\label{w2.40}
 \sqrt N\int_{e^{-3N}<r<e^{-N}} A_s^J|W_s(\Gamma Y_j)|^2\dlog{s}\frac{\dx\dt}{r^2}
     \le C\alpha(N)^2 \mu^{-\frac{2\delta}{p}}\mathcal E .
\end{equation}
On the annulus in \eqref{w2.40} we have
$$
 N^{\frac{1}{4}}|W_s(\Gamma Y_j)|\le\alpha(N)\big(|k_s|*_z Z_j\big),\qquad
 \frac{m_j}{m_s}=\frac{1}{\mu},\qquad
 \frac{\delta}{p}+\frac2p=1 .
$$
H\"older's inequality with exponents $\frac{p}{\delta}$ and $\frac{p}{2}$ gives
\begin{equation}\label{w2.41}
\begin{aligned}
 &\sqrt N\int_{e^{-3N}<r<e^{-N}}A_s^J|W_s(\Gamma Y_j)|^2\dlog{s}\frac{\dx\dt}{r^2}\\
 &\quad\le \alpha(N)^2\mu^{-\frac{2\delta}{p}}
 \left(\int_{e^{-3N}<r<e^{-N}}m_s^2(A_s^J)^{\frac{p}{\delta}}\dlog{s}\frac{\dx\dt}{r^2}\right)^{\frac{\delta}{p}}\\
 &\qquad{}\times
 \left(\int_{e^{-3N}<r<e^{-N}}m_j^{-\delta}
        \big(|k_s|*_z Z_j\big)^p\dlog{s}\frac{\dx\dt}{r^2}\right)^{\frac{2}{p}}.
\end{aligned}
\end{equation}
The first integral on the right is at most $C\mathcal E(J)$ by \eqref{w2.25}.
For the second, apply Young's convolution inequality in $z$ with $\|k_s\|_{L^1_z}=\|k_1\|_{L^1_z}$ and substitute $j=\mu s$, so $\dlog{j}=\dlog{s}$. Since $\frac{\ell}{r}\le2$,
\eqref{w2.33} bounds the second integral by $C\mathcal E(V)$. Using
$\mathcal E(J)^{\frac{\delta}{p}}\mathcal E(V)^{\frac{2}{p}}\le\mathcal E$ proves
\eqref{w2.40}. By Minkowski's inequality,
\begin{align*}
 &\left(\int_{e^{-3N}<r<e^{-N}} A_s^J
 \left|\int_{j\ge \frac{s}{16}}W_s(\Gamma Y_j)\dlog{j}\right|^2
 \dlog{s}\frac{\dx\dt}{r^2}\right)^{\frac{1}{2}}\\
 &\qquad\le \int_{\frac{1}{16}}^{\infty}
 \left(\int_{e^{-3N}<r<e^{-N}} A_s^J
       |W_s(\Gamma Y_{\mu s})|^2\dlog{s}\frac{\dx\dt}{r^2}\right)^{\frac{1}{2}}\dlog{\mu}\\
 &\qquad\le \frac{C\alpha(N)}{N^{\frac{1}{4}}}\mathcal E^{\frac{1}{2}}
       \int_{\frac{1}{16}}^\infty \mu^{-\frac{\delta}{p}}\frac{\dd \mu}{\mu}
 = \frac{C\alpha(N)}{N^{\frac{1}{4}}}\mathcal E^{\frac{1}{2}}\frac p\delta 16^{\frac{\delta}{p}} .
\end{align*}
The bound is unchanged up to a numerical constant if the factor
$\Gamma$ in the product is replaced by a function of $j,t,r,z$
bounded by $C\alpha(N)$. The weight $A_s^J$ remains fixed.

\smallskip
\emph{The field $Y^\flat$ at lengths $j<\frac{s}{16}$.}
The factor $\mu^{-\frac{\delta}{p}}$ is not integrable in $\dlog{\mu}$ at zero. We use the output frequency to restrict $\Gamma$ to the same frequency range as $Y_j$, sum their product over all $j$ before applying $W_s$, and subtract the lengths already covered by the preceding estimate.
If the output frequency is $\xi$ and the frequency of
$Y_j$ is $\eta$, then
$$
 j<\frac{s}{16},\quad |\xi|\le \frac{2}{s},\quad (2j)^{-1}\le|\eta|\le\frac{2}{j}
 \quad\Longrightarrow\quad
 \frac14<j|\xi-\eta|<4.
$$
Let $\widetilde W_j$ have symbol $\widetilde W(j\xi)$, where
$\widetilde W$ is a fixed smooth real even function equal to one on
$\frac{1}{4}\le|\xi|\le4$ and supported in $\frac{1}{8}<|\xi|<8$.
On these short lengths the frequency inclusion gives
$$
 W_s(\Gamma Y_j)=W_s\big((\widetilde W_j\Gamma)Y_j\big).
$$
First truncate all length integrals in $j$ to $L^{-1}<j<L$. Splitting
the resulting integral and passing to the limit as justified below yields
\begin{align*}
 \int_{j<\frac{s}{16}}W_s(\Gamma Y_j)\dlog{j}
 &=W_s\left(\int_0^\infty(\widetilde W_j\Gamma)Y_j\dlog{j}\right)\\
 &\quad-\int_{j\ge \frac{s}{16}}W_s\big((\widetilde W_j\Gamma)Y_j\big)\dlog{j} .
\end{align*}
Since $\|\widetilde W_j\Gamma\|_{L^\infty_z}\le C\alpha(N)$ on the annulus,
the preceding Minkowski estimate applies to the last term.
For the full length integral we claim
\begin{equation}\label{w2.42}
 \int_{e^{-3N}<r<e^{-N}}m_j^2\left[
 \left(\frac{Z_j}{m_j}\right)^p+
 \left(\frac{|\widetilde W_j\Gamma|}{\alpha(N)}\right)^p
 \right]\dlog{j}\frac{\dx\dt}{r^2}\le C\mathcal E .
\end{equation}
For the first summand use $2-p=-\delta$, $\frac{\ell}{r}\le2$ and \eqref{w2.33}.
For the second summand, the supports of $\widetilde W(j\xi)$ and
$W(h\xi)$ can meet only for $\frac{j}{16}<h<16j$. Thus
$\partial_z\Gamma=-r^2J$ and \eqref{w2.2} give
$$
 \widetilde W_j\Gamma
  =-r^2\int_{\frac{j}{16}<h<16j}
       \partial_z^{-1}\widetilde W_j W_h J_h\dlog{h} .
$$
By rescaling the smooth symbols on a fixed annulus, the $L^1$ norm of
each convolution kernel on the right is at most $Cj$.
Since $r^2j/\alpha(N)\le m_j^{-1}$, H\"older's inequality on this fixed
logarithmic interval gives
\begin{align*}
 m_j^2\alpha(N)^{-p}\|\widetilde W_j\Gamma\|_{L^p_z}^p
 &\le C m_j^{2-p}\int_{\frac{j}{16}<h<16j}\|J_h\|_{L^p_z}^p\dlog{h}\\
 &\le C\int_{\frac{j}{16}<h<16j} m_h^{-\delta}\|J_h\|_{L^p_z}^p\dlog{h} .
\end{align*}
Integrate first in $j$ and then in $t,r$ and use \eqref{w2.25}.

At each $t,r,z$ in the annulus take
$$
 q=\frac p2\in(1,2),\qquad
 g(j)=\frac{Z_j}{m_j}\,\frac{|\widetilde W_j\Gamma|}{\alpha(N)}
$$
in \eqref{w2.36}. The bound $g(j)\le C$ follows from
\eqref{w2.33} and $\|\widetilde W_j\Gamma\|_{L^\infty_z}\le C\alpha(N)$.
We have
$$
 m_jg(j)=\frac{N^{\frac{1}{4}}}{\alpha(N)}|\widetilde W_j\Gamma|\,|Y_j|,
 \qquad
 g(j)^{\frac{p}{2}}\le\frac12\left[
 \left(\frac{Z_j}{m_j}\right)^p+
 \left(\frac{|\widetilde W_j\Gamma|}{\alpha(N)}\right)^p\right].
$$
Hence \eqref{w2.36} and \eqref{w2.42} yield
\begin{align*}
 &\int_{e^{-3N}<r<e^{-N}}\left(\int_0^\infty
        |\widetilde W_j\Gamma|\,|Y_j|\dlog{j}\right)^2\frac{\dx\dt}{r^2}\\
 &\qquad\le \frac{C\alpha(N)^2}{\sqrt N}
       \int_{e^{-3N}<r<e^{-N}}m_j^2g(j)^{\frac{p}{2}}\dlog{j}\frac{\dx\dt}{r^2}
 \le \frac{C\alpha(N)^2}{\sqrt N}\mathcal E .
\end{align*}
Plancherel in \eqref{w2.2} thus bounds the remaining contribution to
\eqref{w2.39} by $C\alpha(N)^2\mathcal E/\sqrt N$.
To remove the truncation $L^{-1}<j<L$, the absolute integral just
estimated gives convergence in $L^2\left(\dx\dt/r^2\right)$ on the annulus
before applying $W_s$. For the terms with $j\ge \frac{s}{16}$, take
$j=\mu s$. At fixed $\mu$ the omitted part tends to zero in the
weighted $L^2$ norm of \eqref{w2.40} by dominated convergence in
$s,x,t$. The bound $C\mu^{-\frac{\delta}{p}}$ for the dependence of this
norm on $\mu$ is integrable against $\dlog{\mu}$ on $[\frac{1}{16},\infty)$.
Finally the unsplit product converges after application of $W_s$ by
\eqref{w2.2} and \eqref{w2.31}, since $\frac{\Gamma}{r}$ is bounded on the
fixed annulus. The terms from $Y^\flat$ each contribute at
most $C\alpha(N)N^{-\frac{1}{4}}\mathcal E^{\frac{1}{2}}$ to the norm below.
Since $\alpha(N)N^{-\frac{1}{4}}=\kappa/\sqrt N\le\kappa$, we obtain
$$
 \left(\int A_s^J |W_s\mathbf G|^2\dlog{s}\dx\dt\right)^{\frac{1}{2}}
 \le C\kappa\mathcal E^{\frac{1}{2}}+Ce^{-\frac{N}{32}}\sqrt H .
$$
Multiplying by $C\mathcal E(J)^{\frac{1}{2}}$ and using
$\mathcal E\le CN^2 H$ in the error term gives \eqref{w2.37}, since
$Ne^{-\frac{N}{32}}\le e^{-\frac{N}{64}}$ for large $N$.

\smallskip
\emph{The source in the $V$ equation.}
Outside the annulus $e^{-3N}<r<e^{-N}$, at each $t,r$ we have
\begin{align*}
 \int |A_s^V V_s W_s(\Gamma J)|\dlog{s}\dz
 &\le\left(\int |V_s|^2\dlog{s}\dz\right)^{\frac{1}{2}}
      \left(\int |W_s(\Gamma J)|^2\dlog{s}\dz\right)^{\frac{1}{2}}\\
 &\le \|V(r)\|_{L^2_z}\|\Gamma(r)\|_{L^\infty_z}\|J(r)\|_{L^2_z}.
\end{align*}
After multiplying by $2N^{\frac{1}{4}}$ and integrating, \eqref{w1.34} bounds this
contribution by $C e^{-\frac{N}{64}} H$ for large $N$.

On $e^{-3N}<r<e^{-N}$ we shall need
\begin{equation}\label{w2.43}
 \begin{gathered}
 |W_s(\Gamma J)|\le C\alpha(N)\,m_s ,\\
 \int_{e^{-3N}<r<e^{-N}}m_s^{-\delta}|W_s(\Gamma J)|^p\dlog{s}
      \frac{\dx\dt}{r^2}\le C\alpha(N)^p\mathcal E(J) .
 \end{gathered}
\end{equation}
For the first estimate use \eqref{primitive}, \eqref{w2.24} and $\ell\le2r$ to get
$$
 |W_s(\Gamma J)|
 \le \frac{\alpha(N)^2}{2r^2}\|\partial_z k_s\|_{L^1_z}
 \le C\alpha(N)m_s .
$$
For the second estimate combine $\int_\R\partial_y k_s(y)\dd y=0$ with
$|\Gamma|\le\alpha(N)$ to get
\begin{align*}
 \|W_s(\Gamma J)\|_{L^p_z}
 &\le \frac1{2r^2}\int |\partial_y k_s(y)|
       \|\Gamma(\cdot-y)^2-\Gamma^2\|_{L^p_z}\dd y\\
 &\le \frac{\alpha(N)}{r^2}
       \int |\partial_y k_s(y)|\,\|\Gamma(\cdot-y)-\Gamma\|_{L^p_z}\dd y .
\end{align*}
The kernels of $W_j$ and $\partial_z^{-1}W_j$ have $L^1_z$ norms bounded by $C$ and $Cj$, respectively, by scaling on $\frac{1}{2}<j|\xi|<2$. Integrating directly or taking a difference of translates of the primitive therefore gives
$$
 \left\|\int_0^y(W_j J_j)(\cdot-x)\dd x\right\|_{L^p_z}
 \le C\min(|y|,j)\|J_j\|_{L^p_z}.
$$
Thus by \eqref{w2.2},
\begin{align*}
 \|\Gamma(\cdot-y)-\Gamma\|_{L^p_z}
 &=r^2\left\|\int_0^y J(\cdot-x)\dd x\right\|_{L^p_z}\\
 &\le Cr^2\int_0^\infty \min(|y|,j)\|J_j\|_{L^p_z}\dlog{j} .
\end{align*}
For finite reconstructions the bound follows by Minkowski. The
truncated segment integrals converge in $L^2_z$, so Fatou's lemma
on a pointwise convergent subsequence gives the stated bound.
As \eqref{w2.24} gives
$$
 \int|\partial_y k_s(y)|\min(|y|,j)\dd y
 \le\min\left(\int|\partial_y k_s(y)|\,|y|\dd y,\,
                       j\|\partial_y k_s\|_{L^1_y}\right)
 \le C\min\left(1,\frac{j}{s}\right),
$$
we obtain
$$
 \|W_s(\Gamma J)\|_{L^p_z}\le C\alpha(N)
          \int_0^\infty\min\left(1,\frac{j}{s}\right)\|J_j\|_{L^p_z}\dlog{j} .
$$
The weights satisfy
$$
 m_s^{-\frac{\delta}{p}}
    =\left(\frac js\right)^{-\frac{\delta}{p}} m_j^{-\frac{\delta}{p}},
 \qquad
 \int_0^\infty \min(1,v)v^{-\frac{\delta}{p}}\frac{\dd v}{v}
 =\frac{1}{1-\frac{\delta}{p}}+\frac p\delta <\infty .
$$
Thus Young's inequality in $\log s$ gives
$$
 \int_0^\infty m_s^{-\delta}\|W_s(\Gamma J)\|_{L^p_z}^p\dlog{s}
 \le C\alpha(N)^p\int_0^\infty m_j^{-\delta}\|J_j\|_{L^p_z}^p\dlog{j}.
$$
Integrate against $\frac{\dr\dt}{r}$ over the annulus and use \eqref{w2.25}
to obtain the second assertion of \eqref{w2.43}.

We now use the first estimate of \eqref{w2.43} for large $M_s^V$
and the second for small $M_s^V$. By \eqref{w2.8} and \eqref{w2.15},
$$
 |A_s^V V_s|\le C m_s
 \begin{cases}
 (M_s^V)^{1+\delta},&M_s^V\le1,\\
 M_s^V,&M_s^V>1 .
 \end{cases}
$$
Use the conjugate exponent $p'=p/(1+\delta)$, so
$(1+\delta)p'=p$ and $2/p'-\frac{\delta}{p}=1$. Since $r^{-2}\le 4\ell^{-2}$
on the annulus, H\"older's inequality gives
\begin{align*}
 &\int_{\substack{e^{-3N}<r<e^{-N}\\ M_s^V\le1}}
 |A_s^V V_s W_s(\Gamma J)|\dlog{s}\frac{\dx\dt}{r^2}\\
 &\quad\le C
 \left(\int m_s^2\min\big((M_s^V)^p,1\big)
                          \dlog{s}\frac{\dx\dt}{\ell^2}\right)^{\frac{1}{p'}}\\
 &\qquad{}\times
 \left(\int_{e^{-3N}<r<e^{-N}}m_s^{-\delta}|W_s(\Gamma J)|^p
                         \dlog{s}\frac{\dx\dt}{r^2}\right)^{\frac{1}{p}}\\
 &\quad\le C\alpha(N)\mathcal E(V)^{\frac{1}{p'}}\mathcal E(J)^{\frac{1}{p}}
 \le C\alpha(N)\mathcal E .
\end{align*}
For $M_s^V>1$ we have $2\lambda<1$ and hence
$$
 M_s^V\le C(M_s^V)^2(1+M_s^V)^{-2\lambda}.
$$
The annulus lies in $r>e^{-5N}$. Applying \eqref{w2.18} gives
\begin{align*}
 &\int_{\substack{e^{-3N}<r<e^{-N}\\ M_s^V>1}}
    |A_s^V V_s W_s(\Gamma J)|\dlog{s}\frac{\dx\dt}{r^2}\\
 &\quad\le C\alpha(N)
      \int_{\substack{r>e^{-5N}\\ M_s^V>1}}
       m_s^2(M_s^V)^2(1+M_s^V)^{-2\lambda}\dlog{s}\frac{\dx\dt}{\ell^2}\\
 &\quad\le C\alpha(N)\mathcal E .
\end{align*}
In the last step we used
$\mathcal E(V)+e^{-\frac{N}{2048}}H\le\mathcal E(V)+\mathcal E(J)=\mathcal E$
by \eqref{w2.26}. Restoring the factor $2N^{\frac{1}{4}}$, the sum of the two
contributions from the annulus is bounded by
$$
 C N^{\frac{1}{4}}\alpha(N)\mathcal E=C\kappa\mathcal E .
$$
Including the exterior contribution proves \eqref{w2.38}.
\end{proof}

\medskip
\noindent\textbf{The transport commutator.}
The source estimates use the first variation $A_sf_s$. In the transport
terms we need its complement $(1-A_s)f_s$. We begin with the difference
of the velocities at heights $z$ and $z+y$.

For any scalar or vector field $g$ write
$$
 \delta_y g=g(t,r,z+y)-g(t,r,z).
$$
We suppress $t,r$ in the arguments of translated functions. For a scalar
$g$ define the two oriented integrals
\begin{equation}\label{w3.1}
 D_1(g;y)=-2\int_0^y\delta_w g\dd w,\qquad
 D_2(g;y)=-r\int_0^y \partial_r g(z+w)\dd w .
\end{equation}
Integrating $\partial_z u^z=-2u^r/r-r\partial_r\left(u^r/r\right)$ gives
$$
 \begin{aligned}
 &\delta_y u^z=-2y\frac{u^r}{r}
          +D_1\left(\frac{u^r}{r};y\right)+D_2\left(\frac{u^r}{r};y\right),\\
 &\delta_y u^r=r\delta_y\ur .
 \end{aligned}
$$
The term $-2yu^r/r$ generates a derivative in the wavelet length $s$.
For two functions $g,f$ write
\begin{equation}\label{w3.2}
\begin{aligned}
 \mathscr C_s(g,f)
 &=-r\int k_s(y)\,\delta_y g\,\partial_r f(z+y)\dd y\\
 &\quad-\int k_s(y)\big[D_1(g;y)+D_2(g;y)\big]\partial_z f(z+y)\dd y .
\end{aligned}
\end{equation}
Indeed, by the evenness of $k_s$,
$$
 \begin{aligned}
 b\cdot\nabla f_s-W_s(b\cdot\nabla f)
 &=-\int k_s(y)\,\delta_y b\cdot\nabla f(z+y)\dd y\\
 &=2\frac{u^r}{r}\int k_s(y)y\,\partial_z f(z+y)\dd y
    +\mathscr C_s\left(\frac{u^r}{r},f\right),
 \end{aligned}
$$
where
$$
 \int k_s(y)y\,\partial_z f(z+y)\dd y
 =s\partial_s\int k_1(w)f(z+sw)\dd w=s\partial_s f_s .
$$
The diffusion commutes with $W_s$. Consequently
\begin{equation}\label{w3.3}
 \begin{aligned}
 \nse{f_s}
 &=W_s\left[\nse{f}\right]\\
 &\quad +2\frac{u^r}{r} s\partial_s f_s+\mathscr C_s\left(\frac{u^r}{r},f\right).
 \end{aligned}
\end{equation}
Translate \eqref{w3.3} to $z+y$ while keeping $b(z)$ in the material
derivative on the left. The resulting correction is
\begin{align*}
 -\delta_y b\cdot\nabla f_s(z+y)
 &=2\frac{u^r}{r}y\partial_y f_s(z+y)
   -r\delta_y\ur\partial_r f_s(z+y)\\
 &\quad-\left[D_1\left(\frac{u^r}{r};y\right)
          +D_2\left(\frac{u^r}{r};y\right)\right]\partial_z f_s(z+y).
\end{align*}
Combining the last two terms with the translated coefficient of
$s\partial_s f_s$, define
$$
 \begin{aligned}
 \mathscr D_{s,y}
 &=\delta_y\ur\big[2s\partial_s f_s(z+y)-r\partial_r f_s(z+y)\big]\\
 &\quad-\left[D_1\left(\frac{u^r}{r};y\right)
              +D_2\left(\frac{u^r}{r};y\right)\right]\partial_z f_s(z+y).
 \end{aligned}
$$
Thus
\begin{equation}\label{w3.4}
 \begin{aligned}
 &\nse{f_s(z+y)}\\
 &\quad=\left(W_s\left[\nse{f}\right]\right)(z+y)
       +\mathscr C_s\left(\frac{u^r}{r},f\right)(z+y)\\
 &\qquad+2\frac{u^r}{r}(s\partial_s+y\partial_y) f_s(z+y)
       +\mathscr D_{s,y}.
 \end{aligned}
\end{equation}

\medskip
\noindent\textbf{The entropy identity.}
Recall that $\mathbf f_h(z)(s,y)=f_s(z+y)$ and
$\Theta_h=F(m_h,\mathbf f_h)$ in \eqref{w2.11}.
In all derivatives below we evaluate $F$ at $(m_h,\mathbf f_h)$
after differentiating, so that $m=m_h$.
Write $\dd\Lambda$ for the measure in the average and
$\mathscr H_h$ for the term from the Hessian of $F$,
$$
 \begin{gathered}
 \dd\Lambda=\psi\left(\frac{s}{h}\right)K_h(y)\dd y\dlog{s}\dlog{h},\\
 \mathscr H_h=\sum_{i=r,z}\nabla_{\mathbf x}^2F(m_h,\mathbf f_h)
                   [\partial_i\mathbf f_h,\partial_i\mathbf f_h]
       \ge G(M_h)L_h^2 .
 \end{gathered}
$$
The inequality follows from Lemma~\ref{ent:curvature}.
Two cancellations lead to the identity below. First, dilating $s,y,h$ together cancels the contribution of the radial dependence of $m_h$ up to the factor $1-\frac{r}{\ell}$. Second, for the quadratic energy, each of the two remaining transport integrals vanishes separately after integration over space and lengths. Subtracting these two identities leaves the factors $1-A_s$ and $1-G(M_h)$ in the last two integrals.

\begin{lemma}[Entropy identity and the cancellation in transport]\label{wl3.1}\label{waveid}
\statementbookmark{Lemma}{Entropy identity and the cancellation in transport}
For $f=J,V$ one has
\begin{equation}\label{w3.5}
\begin{aligned}
 &\left[\int\Theta_h\dlog{h}\dx\right]_{t_0}^{t_1}
      +2\int_I\int_\R\int_0^\infty\Theta_h(t,0,z)\dlog{h}\dz\dt
      +\int\mathscr H_h\dlog{h}\dx\dt\\
 &\quad+\int\left\{\frac4{\ell^2}\big[-\partial_m(m^2\partial_m F)\big]
           +\frac2{r\ell}\left(1-\frac r\ell\right)(-m\partial_m F)\right\}\dlog{h}\dx\dt\\
 &=\int A_s f_s W_s\left[\nse{f}\right]\dlog{s}\dx\dt\\
 &\quad+2\int\left(1-\frac r\ell\right)\frac{u^r}{r}m\partial_m F\dlog{h}\dx\dt
       -\int T_s^0\mathscr C_s\left(\frac{u^r}{r},f\right)\dlog{s}\dx\dt\\
 &\quad-\int(1-G(M_h)) f_s(z+y)\mathscr D_{s,y}\dd\Lambda\dx\dt .
\end{aligned}
\end{equation}
\end{lemma}
\begin{proof}
Test \eqref{w3.4} with $G(M_h)f_s(z+y)$ in $\dd\Lambda\dx\dt$.
Write $(\partial_r)_{\mathrm{exp}}$ for the partial derivative with
$\mathbf f_h$ held fixed, as in \eqref{w2.12}. The chain rule in the
Hilbert space in \eqref{w2.11} gives
\begin{gather*}
 \partial_r\Theta_h
 =(\partial_r)_{\mathrm{exp}}\Theta_h
   +\langle\nabla_{\mathbf x} F,\partial_r\mathbf f_h\rangle,\\
 \begin{aligned}\partial_r^2\Theta_h&
 =2\partial_r\big((\partial_r)_{\mathrm{exp}}\Theta_h\big)
   -(\partial_r^2)_{\mathrm{exp}}\Theta_h\\
 &\quad+\nabla_{\mathbf x}^2 F[\partial_r\mathbf f_h,\partial_r\mathbf f_h]
   +\langle\nabla_{\mathbf x} F,\partial_r^2\mathbf f_h\rangle,\end{aligned}\\
 \partial_z^2\Theta_h
 =\nabla_{\mathbf x}^2F[\partial_z\mathbf f_h,\partial_z\mathbf f_h]
   +\langle\nabla_{\mathbf x} F,\partial_z^2\mathbf f_h\rangle .
\end{gather*}
The full derivative $\partial_r((\partial_r)_{\mathrm{exp}}\Theta_h)$
includes the mixed derivative once. Thus
\begin{align*}
 &\left\langle\nabla_{\mathbf x}F,
  \left(\Delta+\frac2r\partial_r\right)\mathbf f_h\right\rangle\\
 &\quad=\left(\Delta+\frac2r\partial_r\right)\Theta_h-\mathscr H_h
    -2\partial_r\big((\partial_r)_{\mathrm{exp}}\Theta_h\big)
    +\left(\partial_r^2-\frac3r\partial_r\right)_{\mathrm{exp}}\Theta_h .
\end{align*}
We first carry out the following integrations with the axis and
infinity cut off. The boundary limits are justified below.
Combining the two
radial fluxes before integrating gives
$$
\begin{aligned}
 -r\left\langle\nabla_{\mathbf x}F,
     \left(\Delta+\frac2r\partial_r\right)\mathbf f_h\right\rangle
 &=\partial_r\big(-r\partial_r\Theta_h-2\Theta_h
             +2r(\partial_r)_{\mathrm{exp}}\Theta_h\big)\\
 &\quad-r\partial_z^2\Theta_h+r\mathscr H_h
    -r\left(\partial_r^2-\frac1r\partial_r\right)_{\mathrm{exp}}\Theta_h .
\end{aligned}
$$
Here the product rule for $2r(\partial_r)_{\mathrm{exp}}\Theta_h$
accounts for the change from $\frac{3}{r}$ to $\frac{1}{r}$ in the explicit derivative.
The lower boundary at $r=\epsilon$ contributes
$\epsilon\partial_r\Theta_h+2\Theta_h-2\epsilon(\partial_r)_{\mathrm{exp}}\Theta_h$ there.
Only $2\Theta_h(t,0,z)$ survives as $\epsilon\downarrow0$.
The axial derivative integrates to zero. Applying \eqref{w2.12}
to the last term gives the remaining diffusion terms in \eqref{w3.5}.

By the definition of $m_h$,
$\partial_r m_h=-2m_h/\ell$ and $h\partial_h m_h=-m_h$.
The material derivative therefore gives
\begin{align*}
 \langle\nabla_{\mathbf x} F,(\partial_t+b\cdot\nabla)\mathbf f_h\rangle
 &=(\partial_t+b\cdot\nabla)\Theta_h-u^r(\partial_r)_{\mathrm{exp}}\Theta_h\\
 &=(\partial_t+b\cdot\nabla)\Theta_h+2\frac{u^r}{\ell}m\partial_m F .
\end{align*}
Incompressibility reduces the integral of the first term on the last line
to the time boundary term. To identify the effect of $s\partial_s+y\partial_y$,
dilate all three variables at once. For $\sigma>0$,
$$
 \psi\left(\frac{\sigma s}{\sigma h}\right)K_{\sigma h}(\sigma y)
          \dd(\sigma y)\frac{\dd(\sigma s)}{\sigma s}
 =\psi\left(\frac sh\right)K_h(y)\dd y\dlog{s} .
$$
In the Hilbert space at length $h$, this gives
$$
 \Theta_{\sigma h}=F\left(\frac{m_h}{\sigma},
           (f_{\sigma s}(z+\sigma y))_{s,y}\right).
$$
For fixed $h$ this curve of coefficient vectors is differentiable
in the Hilbert norm. Indeed, for $\frac{1}{2}<\sigma<2$,
$$
 \left|\partial_\sigma\big(f_{\sigma s}(z+\sigma y)\big)\right|
 \le C\big(\|f(t)\|_{L^\infty}+|y|\|\partial_z f(t)\|_{L^\infty}\big).
$$
Here $\sup_{s>0}\|s\partial_s k_s\|_{L^1}<\infty$ by rescaling,
and $\int y^2K_h(y)\dd y=Ch^2$ is finite at this fixed $h$.
Dominated convergence and the chain rule at $\sigma=1$ give
\begin{equation}\label{w3.6}
\begin{aligned}
 h\partial_h\Theta_h
 &=-m\partial_m F\\
 &\quad+G(M_h)\int f_s(z+y)(s\partial_s+y\partial_y)f_s(z+y)
         \psi\left(\frac{s}{h}\right)K_h(y)\dd y\dlog{s} .
\end{aligned}
\end{equation}
The coefficient $2u^r/r$ in \eqref{w3.4} is independent of $h$.
For almost every $(t,r,z)$ the integral of the left side of \eqref{w3.6} against $\dlog{h}$ is zero.
Indeed, for a smooth compactly supported cutoff $\eta$ equal to one near zero,
$$
 \int \eta\left(\frac{\log h}{L}\right)h\partial_h\Theta_h\dlog{h}
 =-\frac1L\int \eta'\left(\frac{\log h}{L}\right)\Theta_h\dlog{h}
 \longrightarrow0
 \qquad (L\to\infty),
$$
by $\Theta_h\le Q_h^2/2$ and \eqref{w2.6}.
The first moment estimate at the end of this proof gives the absolute integrability needed to remove the cutoff on the left.
The net explicit transport term on the right is therefore
$$
 -2\frac{u^r}{\ell}m\partial_m F
 +2\frac{u^r}{r}m\partial_m F
 =2\left(1-\frac r\ell\right)\frac{u^r}{r}m\partial_m F.
$$

For the source and the translated commutator, changing $z+y$ to $z$ gives the weight $A_s$ as in the first variation following \eqref{w2.14}. The two remaining transport terms are
\begin{equation}\label{w3.7}
 \int A_s f_s\mathscr C_s\left(\frac{u^r}{r},f\right)\dlog{s}\dx\dt+
 \int G(M_h)f_s(z+y)\mathscr D_{s,y}\dd\Lambda\dx\dt .
\end{equation}
We show that the two integrals in \eqref{w3.7} vanish separately
when $G\equiv1$ and hence $A_s=1$. We use the full spatial integral
in this step. At fixed $s$, incompressibility gives
$\int f_s\, b\cdot\nabla f_s\dx=0$. By \eqref{w2.2},
$$
 \int f_s W_s(b\cdot\nabla f)\dlog{s}\dx
 =\int f\,b\cdot\nabla f\dx=0 .
$$
Moreover,
$$
 2\int\frac{u^r}{r} f_s\,s\partial_s f_s\dlog{s}\dx
 =\int\frac{u^r}{r}\,s\partial_s(f_s^2)\dlog{s}\dx=0 .
$$
Here one may cut off $\log s$ just as for $\log h$ above. These
three equalities and the formula preceding \eqref{w3.3} give
$$
 \int f_s\mathscr C_s\left(\frac{u^r}{r},f\right)\dlog{s}\dx\dt=0 .
$$

For the second integral, substitute the formula for $\delta_y u^z$
following \eqref{w3.1}. This separates the two centers of dilation,
\begin{align*}
 \mathscr D_{s,y}
 &=2\frac{u^r(z+y)}{r}s\partial_s f_s(z+y)
   -2\frac{u^r(z)}{r}(s\partial_s+y\partial_y)f_s(z+y)\\
 &\quad-\delta_y b\cdot\nabla f_s(z+y).
\end{align*}
Multiply by $f_s(z+y)$ and integrate in $\dd\Lambda\dx\dt$.
In the first term translate $z+y$ to $z$ and use
$\int\psi\left(\frac{s}{h}\right)K_h(y)\dd y\dlog{h}=1$ at fixed $s$. This gives the
same zero integral of $s\partial_s(f_s^2)$ as above. In the second
term \eqref{w3.6} with $\Theta_h=Q_h^2/2$ gives
$$
 -\int\frac{u^r(z)}{r}\,h\partial_h(Q_h^2)\dlog{h}\dx\dt=0 .
$$
For the last term, $\operatorname{div}(\delta_y b)=0$ at fixed $y$.
More precisely, for any smooth bounded radial cutoff $\chi$ with
bounded derivative,
$$
 -\int\chi(r) f_s(z+y)\,\delta_y b\cdot\nabla f_s(z+y)\dx
 =\frac12\int\chi'(r)\,\delta_y u^r\,|f_s(z+y)|^2\dx .
$$
The right side need not vanish for a cutoff that varies with $r$. Taking $\chi=1$ gives zero. Thus
$$
 \int f_s(z+y)\mathscr D_{s,y}\dd\Lambda\dx\dt=0 .
$$
We subtract both zero integrals from \eqref{w3.7} before making
any radial decomposition. The resulting coefficients are
$$
 (A_s-1)f_s=-T_s^0,\qquad
 (G(M_h)-1)f_s(z+y)=-(1-G(M_h))f_s(z+y).
$$
This gives \eqref{w3.5}.

We give the details of the limiting arguments. Fix $N$ and the
interval $I$ in \eqref{w1.23}. First restrict to $r>\epsilon$ and
use smooth cutoffs at infinity and in $\log h$.
$f,\partial_t f\in L^\infty(I;H^k)$ for every nonnegative integer $k$. The source $\nse f$ is also square
integrable, since $(\partial_r f)/r$ is a component of the Hessian in
an orthonormal cylindrical frame. Thus \eqref{w2.6} applies also to the
physical derivatives in the chain rule. On compact sets of $r,h>0$,
the vector $\mathbf f_h$ can be differentiated directly in the
Hilbert norm, since physical derivatives of $f$ are bounded on $I$
and $\|k_s\|_{L^1}$ is independent of $s$. The mixed derivative
satisfies $\|m\nabla_{\mathbf x}\partial_m F\|=vG'(v)Q_h\le Q_h$
for $v>0$ and extends by zero at $\mathbf x=0$.

For the spatial boundaries use
$$
 |m^i\partial_m^i F|\le C Q_h^2\quad(0\le i\le2),\qquad
 |(\partial_r)_{\mathrm{exp}}\Theta_h|\le C\ell^{-1}Q_h^2,\qquad
 |\nabla\Theta_h|\le Q_h L_h+C\ell^{-1}Q_h^2 .
$$
The last two bounds and $\Theta_h\le Q_h^2/2$ are integrable in
$\dlog{h}\dx\dt$ by \eqref{w2.6} and \eqref{w1.33}. In particular,
if the exterior cutoff equals one on $|x|\le R$, vanishes on
$|x|\ge2R$ and has gradient bounded by $\frac{C}{R}$, the errors at infinity
are bounded by
$$
 \frac{C}{R}\int_{|x|>R}
 \big[Q_h L_h+(\ell^{-1}+r^{-1}+|b|)Q_h^2\big]\dlog{h}\dx\dt .
$$
This tends to zero. Indeed $b$ is bounded on $I$, and the term
$r^{-1}Q_h^2$ is integrable even on $r<1$ by \eqref{w2.6} and the
uniform $L^2_z$ bounds for the slices of $f$.

The slice bound $H^2(\R^3)\hookrightarrow C_b(\R^2;L^2_z)$ applies to $f$ and its Cartesian derivatives, hence also to $\nabla f$.
At fixed $r$,
\eqref{w2.6} and the preceding derivative estimates therefore give
$$
 \sup_{0<r\le1}\int_I\!\int_\R\!\int_0^\infty
 \big(|\partial_r\Theta_h|+|(\partial_r)_{\mathrm{exp}}\Theta_h|
              +|u^r|\Theta_h\big)\dlog{h}\dz\dt<\infty,
$$
where we used $\ell^{-1}\le e^{6N}$. Multiplication by $r$ makes
each of these fluxes vanish at the axis. Moreover,
$$
 \int_I\!\int_\R\!\int_0^\infty
 |\Theta_h(t,r,z)-\Theta_h(t,0,z)|\dlog{h}\dz\dt
 \le\int_0^r\int_I\!\int_\R\!\int_0^\infty
 |\partial_r\Theta_h(t,v,z)|\dlog{h}\dz\dt\dd v
 \longrightarrow0 .
$$
The trace is identified by continuity of the slices in $L^2_z$ and
\eqref{w2.6} applied to their differences. This leaves exactly the
term $2\Theta_h(t,0,z)$ from the radial operator. The factor
$(1-r/\ell)/(r\ell)$ in \eqref{w3.5} is also harmless since
$\ell^{-1}\le e^{6N}$ and $r^{-1}Q_h^2$ is integrable.

When integrating \eqref{w3.6} in $h$, we estimate the scalar
pairing directly. In fact $\int_0^1 v^{-2}\psi(v)\dlog{v}=\infty$,
so a bound based on the second moment of $\frac{|y|}{s}$ in the joint
average would fail. The symbols $s\xi W'(s\xi)$ and $is\xi W(s\xi)$
give
$$
 \int \big(|s\partial_s f_s|^2+|s\partial_z f_s|^2\big)\dlog{s}\dx\dt
 \le C\|f\|^2
$$
by Plancherel. For the term involving $y$ use
$$
 \int_\R |f_s(z+y)y\partial_y f_s(z+y)|\dz
 \le\frac{|y|}{s}\,\|f_s\|_{L^2_z}\|s\partial_z f_s\|_{L^2_z}.
$$
With $v=\frac{s}{h}$ and $w=\frac{y}{h}$ we have, uniformly in $s$,
$$
 \int_0^\infty\int_\R\frac{|y|}{s}\psi\left(\frac{s}{h}\right)K_h(y)\dd y\dlog{h}
 =\left(\int_0^\infty\frac{\psi(v)}v\dlog{v}\right)
  \left(\int_\R |w|K_1(w)\dd w\right)<\infty .
$$
Cauchy--Schwarz in $s,x,t$ therefore gives
$$
 \int |f_s(z+y)|\,\big|(s\partial_s+y\partial_y)f_s(z+y)\big|
       \dd\Lambda\dx\dt\le C\|f\|^2 .
$$
All pairings in \eqref{w3.6} thus converge absolutely, including
after multiplication by the bounded function $u^r/r$.
The cutoff error in $\log h$ is bounded in absolute value by
$C L^{-1}\int \left|u^r/r\right|Q_h^2\dlog{h}\dx\dt$.
Finally,
\begin{equation}\label{w3.8}
 \mathscr C_s\left(\frac{u^r}{r},f\right)=b\cdot\nabla f_s-W_s(b\cdot\nabla f)-2\frac{u^r}{r} s\partial_s f_s .
\end{equation}
By Plancherel this commutator belongs to $L^2(\dlog{s}\dx\dt)$,
since $b$ and $u^r/r$ are bounded on $I$. In the decomposition of
$\mathscr D_{s,y}$ above, the two dilation terms have already been
estimated. For the last term, translation and \eqref{w2.2} give
$$
 \int |f_s(z+y)|\,|\delta_y b|\,|\nabla f_s(z+y)|\dd\Lambda\dx\dt
 \le 2\sup_I\|b\|_{L^\infty}\|f\|\,\|\nabla f\| .
$$
This justifies passage to the limit
in \eqref{w3.7} independently of the estimates in Section~\ref{wavetransport}.
\end{proof}

\section{Transport of the wavelets and closure of the second proof}\label{wavetransport}

In the last two terms of \eqref{w3.5} the test functions are
$$
 T_s^0=(1-A_s)f_s,\qquad (1-G(M_h))f_s(z+y).
$$
In the first, the weight and the coefficient are evaluated at the
same height and length. In the second, the weight is taken at
$(z,h)$ and the coefficient at $(z+y,s)$. We first estimate the
weight at $(z,s)$, then account for the change in height and length
in Lemma~\ref{wl3.5}.

\medskip\noindent\textbf{The weight in the two pairings.}\enspace
Fix $t,r$ and one scalar $f\in\{J,V\}$. All the weights below
are computed from this same $f$. Recall from \eqref{w2.1},
\eqref{w2.5} and \eqref{w2.14} that
$$
 m_s=\frac{\alpha(N)}{\ell^2s},\qquad
 M_s^2=\int_0^\infty \beta_a\left(\frac{j}{s}\right)K_s*
        \left|\frac{f_j}{m_j}\right|^2\dlog{j},
 \qquad b_s=\min(1,M_s^\delta).
$$
If $M_s(z)=0$ for any $s,z$, positivity of the kernels in
\eqref{w2.5} gives $f_j=0$ for almost every length and height at
the fixed $t,r$. Both tests then vanish. We set all quotients
by powers of $b_s$ below to zero on that slice.
By \eqref{w2.15},
$$
 \frac{|T_s^0|^2}{m_s^2 b_s}
 \le C\frac{\left|\frac{f_s}{m_s}\right|^2}{b_s(1+M_s)^{\frac{5}{2}}}
            \frac{1}{(1+M_s)^{\frac{1}{2}}} .
$$
The power $\frac{5}{2}$ lies strictly between $2$ and $3$. A power greater than $2$ makes the sum over large dyadic values of $M_s$ converge in Lemma~\ref{wl3.2}. Of the power $3$ supplied by $(1-A_s)^2$, this leaves $\frac{1}{2}$, or $\frac{1}{4}$ after taking a square root, to compensate for $(1+M_j)^\lambda$ in \eqref{w3.21}. We use the first factor to define a measure on height and length,
\begin{equation}\label{w3.9}
 \sigma_s(z)=\frac{\left|\frac{f_s(z)}{m_s}\right|^2}{b_s(z)(1+M_s(z))^{\frac{5}{2}}},
 \qquad \dd\Sigma=\sigma_s(z)\dlog{s}\dz .
\end{equation}
By \eqref{w2.8},
$$
 \sigma_s\le C
 \begin{cases}
  M_s^{2-\delta},&M_s\le1,\\
  M_s^{-\frac{1}{2}},&M_s>1 .
 \end{cases}
$$
For a locally integrable $g$, define the centred maximal function
and a weighted integral at length $s$ by
$$
 \mathcal M g(z)=\sup_{v>0}\frac1{2v}\int_{z-v}^{z+v}|g(w)|\dd w,
 \qquad
 \Pi_s g(z)=\int_{\R}\frac{|g(w)|}{s\left(1+\frac{|z-w|}{s}\right)^2}\dd w .
$$
\begin{lemma}[Carleson measure of the complementary weight]\label{wl3.2}
\statementbookmark{Lemma}{Carleson measure of the complementary weight}
For every interval $I'$ of finite positive length and $z_0\in I'$,
\begin{equation}\label{w3.10}
 \Sigma\big(I'\times(0,|I'|]\big)
 \le C|I'|\min\{1,M_{|I'|}(z_0)^{2-\delta}\}.
\end{equation}
For $\mu>0$ and $g\in L^2_z$,
\begin{equation}\label{w3.11}
 \int|\Pi_{\frac{s}{\mu}}g(z)|^2\dd\Sigma
 \le C\max(1,\mu)^2\|g\|_{L^2_z}^2 .
\end{equation}
The same bound holds if the exponent $2$ in the kernel of
$\Pi_s$ is replaced by $n>1$, with a constant depending on $n$.
\end{lemma}
\begin{proof}
Bisect $I'$ repeatedly. For each resulting interval $J'$, including
$I'$ itself, choose $z_{J'}\in J'$, taking $z_{I'}=z_0$. By \eqref{w2.7}--\eqref{w2.8},
$$
 M_s(z)\sim M_{|J'|}(z_{J'})
 \quad\text{if}\quad z\in J',\quad \frac{|J'|}{2}<s\le |J'|.
$$
The boxes $J'\times(|J'|/2,|J'|]$ partition $I'\times(0,|I'|]$
up to null sets. On the larger box $J'\times(0,|J'|]$,
$$
 \beta_a\left(\frac{s}{|J'|}\right)\ge c,\qquad K_{|J'|}(z_{J'}-z)\ge \frac{c}{|J'|}.
$$
Consequently \eqref{w2.5} gives
$$
 \int_{J'}\int_0^{|J'|}\left|\frac{f_s(z)}{m_s}\right|^2\dlog{s}\dz
 \le C|J'|M_{|J'|}(z_{J'})^2 .
$$
Fix $i\in\mathbb Z$ and collect the intervals with
$2^i\le M_{|J'|}(z_{J'})<2^{i+1}$.
The maximal intervals of this collection are disjoint.
The smaller boxes for this collection lie in the larger boxes of
its maximal intervals, and also in $I'\times(0,|I'|]$.
Summing over the maximal intervals and estimating directly on
$I'$ give the two bounds
$$
 \sum_{\substack{J'\\ 2^i\le M_{|J'|}(z_{J'})<2^{i+1}}}
 \int_{J'}\int_{\frac{|J'|}{2}}^{|J'|}
 \left|\frac{f_s(z)}{m_s}\right|^2\dlog{s}\dz
 \le C|I'|\min\{2^{2i},M_{|I'|}(z_0)^2\}.
$$
On these smaller boxes $M_s(z)\sim2^i$. Hence
$$
 \frac{\Sigma(I'\times(0,|I'|])}{|I'|}
 \le C\sum_{i\in\mathbb Z}
 \frac{\min\{2^{2i},M_{|I'|}(z_0)^2\}}
      {\min(1,2^i)^\delta(1+2^i)^{\frac{5}{2}}} .
$$
Using $2^{2i}$ throughout gives a convergent sum with tails $2^{(2-\delta)i}$ for $i<0$ and $2^{-\frac{i}{2}}$ for $i\ge0$. If $0<M_{|I'|}(z_0)<1$, bound the denominator from below by $2^{\delta i}$ and split the sum at $2^i=M_{|I'|}(z_0)$. Both geometric sums are bounded by $CM_{|I'|}(z_0)^{2-\delta}$. This proves \eqref{w3.10}, including the zero case by our convention.

For \eqref{w3.11}, take any kernel exponent $n>1$. Summing over dyadic intervals about $z$ for $\mu\le1$ and using $\Pi_{\frac{s}{\mu}}g\le\mu\Pi_s g$ for $\mu>1$ gives
$$
 \Pi_{\frac{s}{\mu}}g(z)\le C_n\max(1,\mu)\inf_{|x-z|\le s}\mathcal M g(x).
$$
If the left side exceeds $v>0$, then $[z-s,z+s]$ lies in one component of $O_v=\{C_n\max(1,\mu)\mathcal M g>v\}$. Applying \eqref{w3.10} to these components gives $\Sigma\{\Pi_{\frac{s}{\mu}}g>v\}\le C|O_v|$. Integration against $2v\dd v$ and the $L^2_z$ maximal inequality prove \eqref{w3.11}.
\end{proof}

For long inputs $j\ge16s$ the velocity will be localized at the
output length $s$. This allows us to sum the part with
$\nabla c_j^\sharp(f)$ in $j$ before taking absolute values.
By \eqref{w2.29} these derivatives are square integrable without a
weight on the input lengths. For $g=(g_j)_{j>0}\in L^2(\dlog{j}\dz)$
write
$$
 \mathscr W_s g(z)=\int_{16s}^\infty W_jg_j(z)\dlog{j}.
$$
\begin{lemma}[Partial reconstruction at long axial lengths]\label{wl3.3}
\statementbookmark{Lemma}{Partial reconstruction at long axial lengths}
For every such family $g$, $L\ge0$ and $a_0\in\R$,
\begin{gather}
 \int_\R\sup_{\substack{s>0\\ |y|\le Ls}}
 |\mathscr W_s g(z+y)|^2\dz
 \le C(1+L)^4\int|g_j|^2\dlog{j}\dz ,\label{w3.12}\\
 \int|\mathscr W_s g(z+a_0s)|^2\dd\Sigma
 \le C(1+|a_0|)^4\int |g_j|^2\dlog{j}\dz .\label{w3.13}
\end{gather}
\end{lemma}
\begin{proof}
Let $F=\int_0^\infty W_j g_j\dlog{j}$ and set
$G_0(z)=(\int_0^\infty |g_j(z)|^2\dlog{j})^{\frac{1}{2}}$.
By \eqref{w2.2}, $\|F\|_{L^2_z}\le\|G_0\|_{L^2_z}$.
Choose a smooth cutoff $\vartheta$ equal to one on $[-\frac{1}{8},\frac{1}{8}]$
and zero outside $(-\frac{1}{4},\frac{1}{4})$. Write $\vartheta_s$ for the Fourier
multiplier with symbol $\vartheta(s\xi)$. Since
$\frac{1}{2}<j|\xi|<2$ on the support of $W(j\xi)$, we have
$$
 \vartheta_s W_j=W_j\quad(j\ge16s),\qquad
 \vartheta_s W_j=0\quad(j\le2s).
$$
Consequently
\begin{equation}\label{w3.14}
 \mathscr W_s g
 =\vartheta_s F-\int_{2s}^{16s}\vartheta_s W_j g_j\dlog{j}.
\end{equation}
This identity holds in $L^2_z$ and for the continuous representatives.
Indeed the left side is jointly continuous in $(s,z)$ for $s>0$,
by translation continuity of $k_j$ in $L^2_z$ and the integrable bound
$|(W_jg_j)(z)|\le Cj^{-\frac{1}{2}}\|g_j\|_{L^2_z}$ on $j\ge s_0>0$.

For $2s\le j\le16s$, the symbols $\vartheta(\xi)$ and
$\vartheta(\xi)W\left(\frac{j}{s}\xi\right)$ have fixed compact support and uniformly
bounded derivatives through order two. Fourier inversion and two
integrations by parts bound the kernels of $\vartheta_s$ and
$\vartheta_s W_j$ by $Cs^{-1}\left(1+\frac{|z|}{s}\right)^{-2}$.
For $|y|\le Ls$ use
$$
 1+\frac{|z-x|}{s}\le(1+L)\left(1+\frac{|z+y-x|}{s}\right),\qquad
 \int_{2s}^{16s}|g_j(x)|\dlog{j}\le\sqrt{\log 8}\,G_0(x).
$$
It follows from \eqref{w3.14} that
$$
 |\mathscr W_s g(z+y)|
 \le C(1+L)^2\Pi_s\big(|F|+G_0\big)(z).
$$
Use $\Pi_s v\le C\mathcal M v$ and the $L^2_z$ maximal inequality
for \eqref{w3.12}. For \eqref{w3.13} take $L=|a_0|$ and apply
\eqref{w3.11} with $\mu=1$. Both estimates also hold for vector
inputs, by applying them componentwise and summing.
\end{proof}

\medskip\noindent\textbf{Pairing the weight with the velocity.}\enspace
Recall from \eqref{w2.28} and \eqref{w2.31} that $Y^\sharp$ and $Y^\flat$
come from the ranges $M_j^V>1$ and $M_j^V<2$, respectively. For $Y^\sharp$ we will
combine \eqref{w3.11}--\eqref{w3.13} with the quadratic bound
\eqref{w2.32}. For $Y^\flat$ we need the power $p=2+\delta$
in \eqref{w2.33}. Since $(2-\delta)q\ge p$ for $q\ge\frac{11}{10}$,
$$
 \sigma_s^q\le C_q\min\{1,M_s^{(2-\delta)q}\}
             \le C_q\min\{1,M_s^p\}.
$$
The last term of \eqref{w2.13} gives
\begin{equation}\label{w3.15}
 \int_{r>e^{-5N}}\int m_s^2\sigma_s^q\dlog{s}\frac{\dx\dt}{\ell^2}
 \le C_q\mathcal E(f),\qquad q\ge\frac{11}{10}.
\end{equation}
\begin{lemma}[Pairing with the velocity coefficients]\label{wl3.4}
\statementbookmark{Lemma}{Pairing with the velocity coefficients}
Let $(g_s)_{s>0}$ be a nonnegative family such that
$$
 \int_{r>e^{-5N}}\int m_s^{-\delta}g_s^p\dlog{s}\frac{\dx\dt}{\ell^2}
 \le C\mathcal E.
$$
Then, for every $\mu>0$,
\begin{equation}\label{w3.16}
 \int_{r>e^{-5N}}\int \sigma_s g_{\mu s}^2\dlog{s}\frac{\dx\dt}{\ell^2}
 \le C \mu^{-\frac{2\delta}{p}}\mathcal E.
\end{equation}
If $g_s\le Cm_s$, then also
\begin{equation}\label{w3.17}
 \int_{r>e^{-5N}}\left(\int\sqrt{\sigma_s}\,g_s\dlog{s}\right)^2\frac{\dx\dt}{\ell^2}
 \le C\mathcal E.
\end{equation}
Both estimates allow a translation of $g_s$ in $z$ by a quantity depending on $s,t,r$.
\end{lemma}
\begin{proof}
As $m_s=\mu m_{\mu s}$ and $\frac{2}{p}+\frac{\delta}{p}=1$, H\"older's inequality gives
\begin{align*}
 &\int_{r>e^{-5N}}\int\sigma_s g_{\mu s}^2\dlog{s}\frac{\dx\dt}{\ell^2}\\
 &\quad\le \left(\int_{r>e^{-5N}}\int m_s^2\sigma_s^{\frac{p}{\delta}}\dlog{s}\frac{\dx\dt}{\ell^2}\right)^{\frac{\delta}{p}}
       \left(\int_{r>e^{-5N}}\int m_s^{-\delta}g_{\mu s}^p\dlog{s}\frac{\dx\dt}{\ell^2}\right)^{\frac{2}{p}}\\
 &\quad\le C\mathcal E(f)^{\frac{\delta}{p}}(\mu^{-\delta}\mathcal E)^{\frac{2}{p}}.
\end{align*}
For \eqref{w3.17}, use the bounded function
$s\mapsto \sqrt{\sigma_s}(g_s/m_s)$ in \eqref{w2.36}.
Choose the exponent $\frac{2p}{3}\in(1,2)$. The inequality
$x^{\frac{1}{3}}y^{\frac{2}{3}}\le(x+2y)/3$ for $x,y\ge0$ gives
\begin{align*}
 \left(\int\sqrt{\sigma_s}g_s\dlog{s}\right)^2
 &\le C\int m_s^2(\sigma_s^p)^{\frac{1}{3}}
                         \big(\left(\frac{g_s}{m_s}\right)^p\big)^{\frac{2}{3}}\dlog{s}\\
 &\le C\int\left(m_s^2\sigma_s^p+m_s^{-\delta}g_s^p\right)\dlog{s}.
\end{align*}
Now apply \eqref{w3.15} with $q=p$ and the assumed bound on $g_s$.
The hypotheses are invariant under the stated translations because $m_s,\ell$ are independent of $z$.
\end{proof}

We estimate the first commutator of \eqref{w3.5} away from the
axis. Choose a smooth cutoff $\eta=\eta(r)$ supported in
$\{r>e^{-5N}\}$ such that
$$
 0\le\eta\le1,\qquad \eta=1\quad(r\ge2e^{-5N}),\qquad |r\partial_r\eta|\le C .
$$
\begin{prop}[Transport commutator away from the axis]\label{wp3.1}
\statementbookmark{Proposition}{Transport commutator away from the axis}
For $f=J,V$, the commutator in \eqref{w3.2} satisfies
\begin{equation}\label{w3.18}
 \left|\int\eta T_s^0\mathscr C_s\left(\frac{u^r}{r},f\right)\dlog{s}\dx\dt\right|
 \le C\kappa\,\mathcal E.
\end{equation}
\end{prop}
\begin{proof}
The test in \eqref{w3.18} supplies $m_s=\alpha(N)/(\ell^2s)$.
A velocity difference over a distance comparable to $s$
supplies a factor $s$, leaving $sm_s=\alpha(N)/\ell^2$.
The square root of \eqref{w2.32} then costs $N^{\frac{1}{4}}$, so that
$\alpha(N)N^{\frac{1}{4}}=\kappa$.

Let $j$ denote the input length and $s$ the output length.
For the moment replace only the second argument of $\mathscr C_s$
in \eqref{w3.18} by the truncated reconstruction
$$
 f^{(R)}=\int_{\frac{1}{R}}^R W_j f_j\dlog{j},\qquad R>1,
$$
and restrict the pairing to $\frac{1}{S}<s<S$, $S>1$.
The test and all weights are computed from $f$ itself. In the input
integrals below we suppress the restriction $\frac{1}{R}<j<R$. For example,
in $\mathscr W_s g$ we multiply $g_j$ by $\mathbf1_{\{\frac{1}{R}<j<R\}}$.
All estimates will be uniform in $R,S$.
For fixed $R,S$ the interchange of the input integral with the pairing follows from \eqref{w3.8}. Indeed, $b$ and $u^r/r$ are bounded on $I$, and Cauchy--Schwarz and \eqref{w2.2} give
$$
 \int_{\frac{1}{R}}^R\|W_j f_j\|_{L^2(I;H^1)}\dlog{j}
 \le C(2\log R)^{\frac{1}{2}}\|f\|_{L^2(I;H^1)} .
$$
The same interchange holds after the splitting \eqref{w2.28}, since $|c_j^\sharp(f)|\le |f_j|$ and \eqref{w2.29} controls its gradient. The other coefficient is the difference $f_j-c_j^\sharp(f)$.
We distinguish three ranges,
$$
 \begin{array}{ll}
  \frac{s}{16}\le j\le16s & \text{estimate velocity differences directly},\\
  j<\frac{s}{16} & \text{localize the velocity at length }j,\\
  j>16s & \text{localize the velocity at }s\text{ and split the input by amplitude}.
 \end{array}
$$
In the last range we sum the derivatives of the large coefficients
in $j$ before taking absolute values. For the small coefficients,
incompressibility lets us move the derivative to the test and the
kernel, gaining a factor $\frac{s}{j}$.

\medskip\noindent\textbf{Comparison of the weights.}\enspace
By \eqref{w2.15} and \eqref{w3.9},
\begin{equation}\label{w3.19}
 \frac{|T_s^0|}{m_s}
 =(1-A_s)\sqrt{\sigma_s}\,b_s^{\frac{1}{2}}(1+M_s)^{\frac{5}{4}}
 \le C\sqrt{\sigma_s}\,b_s^{\frac{1}{2}}(1+M_s)^{-\frac{1}{4}}.
\end{equation}
Since $1-A_s\le C(1+M_s)^{-\lambda}$, \eqref{w2.17}--\eqref{w2.18} give
\begin{equation}\label{w3.20}
 \int_{r>e^{-5N}}\int b_s\big(|\nabla T_s^0|^2+\left|\frac{T_s^0}{\ell}\right|^2\big)
 \dlog{s}\dx\dt\le C\mathcal E.
\end{equation}
Here and in subsequent uses of \eqref{w2.18}, the error is absorbed by
$e^{-\frac{N}{2048}}H\le\mathcal E(J)$ from \eqref{w2.26}.
Use $\mu=\frac{j}{s}$ as the ratio of input to output length.
Opening the two convolutions gives
$$
 \int k_s(y)(W_j f_j)(z+y)\dd y
 =\iint k_1(w)k_1(w')f_j(z+sw+jw')\dd w\dd w' .
$$
For fixed $w,w'$ write $z'=z+sw+jw'$. By our convention the
left side of \eqref{w3.21} is zero on slices where $M_s=0$.
We claim that
\begin{equation}\label{w3.21}
 \frac{|T_s^0(z)|}{m_s}\frac{(1+M_j(z'))^\lambda}{\sqrt{b_j(z')}}
 \le C(1+|w|+|w'|)^C\max(\mu,\mu^{-1})^{\frac{1}{4}}\sqrt{\sigma_s(z)} .
\end{equation}
On a nonzero slice, compare lengths first at the same height and
translate at the larger of the two lengths. By \eqref{w2.7}--\eqref{w2.8}, either ratio of
$M_s(z)$ and $M_j(z')$ is at most
$$
 C(1+|w|+|w'|)^{\frac{k}{2}}\max(\mu,\mu^{-1})^{\frac{a+k-1}{2}}.
$$
The extra factor in \eqref{w3.19} is bounded by
\begin{align*}
 &\left(\frac{b_s(z)}{b_j(z')}\right)^{\frac{1}{2}}
     \frac{(1+M_j(z'))^\lambda}{(1+M_s(z))^{\frac{1}{4}}}\\
 &\le \max\left\{1,\frac{M_s(z)}{M_j(z')}\right\}^{\frac{\delta}{2}}
      \max\left\{1,\frac{M_j(z')}{M_s(z)}\right\}^{\lambda}.
\end{align*}
Here we used $\lambda<\frac{1}{4}$ and $b_s=\min(1,M_s^\delta)$.
The power of $\max(\mu,\mu^{-1})$ is bounded by
$$
 \frac{a+k-1}{2}\left(\lambda+\frac{\delta}{2}\right)<\frac14 .
$$
We may always drop $(1+M_j(z'))^\lambda$ on the left of \eqref{w3.21}.

In the estimates at fixed $w,w'$ we suppress polynomial factors in
$1+|w|+|w'|$. They are integrable against products of the absolute
values of the Schwartz kernels $k_1,\partial_x k_1$. We use
$$
 \dlog{s}\dlog{j}=\dlog{s}\dlog{\mu},\qquad
 \dlog{s}=\dlog{j}\quad\text{at fixed }\mu .
$$

\medskip\noindent\textbf{Comparable lengths, $\frac{s}{16}\le j\le16s$.}\enspace
For $y=sw$, write $D_i=D_i\left(u^r/r;y\right)$, $i=1,2$, as in
\eqref{w3.1}. We first estimate the velocity differences, independently
of $j$. At $y=0$ we set $|D_1|/|y|=0$ by continuity.
There exists a nonnegative family $g_s$ depending on $w$
such that
\begin{equation}\label{w3.22}
 \begin{aligned}
 &|\delta_y \ur|+\frac{|D_1|}{|y|}+|\partial_yD_1|+\frac{|D_2|}{r}\\
 &\qquad\le Cs(1+|w|)^2
 \left(\Pi_s(Y^\sharp)(z)+\frac{g_s(z)}{N^{\frac{1}{4}}}\right),
 \end{aligned}
\end{equation}
where, uniformly in $w$,
\begin{equation}\label{w3.23}
 \int\!\!\int m_s^{-\delta}g_s^p\dlog{s}\frac{\dx\dt}{\ell^2}\le C\mathcal E(V) .
\end{equation}
To prove \eqref{w3.22}, write out the four quantities on the left,
$$
 \begin{gathered}
 \delta_y\ur=\int_0^y\partial_z\ur(z+x)\dd x,\qquad
 \partial_y D_1=-2\delta_y\ur,\\
 D_1=-2y\int_0^1\delta_{\xi y}\ur\dd\xi,\qquad
 D_2=-r\int_0^y\partial_r\ur(z+x)\dd x .
 \end{gathered}
$$
Thus it suffices to integrate components of
$\nabla\left(u^r/r\right)=Y^\sharp+Y^\flat$ along segments from $z$ to
$z+\xi y$, $0\le\xi\le1$. For the large coefficients,
$$
 \left|\int_0^{\xi y}Y^\sharp(z+x)\dd x\right|
 \le s(1+|w|)^2\,\Pi_s(Y^\sharp)(z).
$$
For the small coefficients we can take
$$
 g_s(z)=\frac{N^{\frac{1}{4}}}{s(1+|w|)}
 \left(
 \left|\int_0^yY^\flat(z+x)\dd x\right|+
 \int_0^1\left|\int_0^{\xi y}Y^\flat(z+x)\dd x\right|\dd\xi
 \right).
$$
To verify \eqref{w3.23}, expand $Y^\flat=\int_0^\infty Y_j\dlog{j}$
as in \eqref{w2.31}. Enlarge $Z_j$ as allowed after \eqref{w2.33} by taking
$$
 Z_j=N^{\frac{1}{4}}\left(|Y_j|+\frac{|\partial_z^{-1}Y_j|}{j}\right).
$$
For $j<s$ use
$$
 \int_0^{\xi y}Y_j(z+x)\dd x
  =(\partial_z^{-1}Y_j)(z+\xi y)-(\partial_z^{-1}Y_j)(z).
$$
For $j\ge s$ integrate along the segment. This gives
$$
 N^{\frac{1}{4}}\left|\int_0^{\xi y}Y_j(z+x)\dd x\right|
 \le
 \begin{cases}
  j\big(Z_j(z)+Z_j(z+\xi y)\big),& j<s,\\
  |\xi y|\displaystyle\int_0^1 Z_j(z+\beta\xi y)\dd\beta,& j\ge s .
 \end{cases}
$$
Dividing by $s(1+|w|)$ and integrating in $j$, we bound
$g_s$ by a fixed sum of terms of the following form and their
averages in $\beta$,
$$
 \int_0^\infty\min(1,v)Z_{vs}(z+\beta sw)\dlog{v},\qquad 0\le\beta\le1.
$$
At fixed $v,\beta$, translating back in $z$ and setting $j=vs$ gives
$$
 \int\!\!\int m_s^{-\delta} Z_{vs}(z+\beta sw)^p\dlog{s}\frac{\dx\dt}{\ell^2}
 \le C v^{-\delta}\mathcal E(V) .
$$
Minkowski's inequality proves \eqref{w3.23} since
$$
 \int_0^\infty \min(1,v)v^{-\frac{\delta}{p}}\dlog{v}
 =\frac1{1-\frac{\delta}{p}}+\frac{p}{\delta}.
$$
To justify the expansion, first truncate the integral defining
$Y^\flat$ to a compact interval of lengths. For $0\le\xi\le1$,
translation invariance gives
$$
 \left\|\int_0^{\xi sw}g(\cdot+x)\dd x\right\|
 \le \xi s|w|\,\|g\|.
$$
Thus \eqref{w2.31} gives convergence of the corresponding $g_s$ in
$L^2(\dlog{s}\dx\dt)$ on every compact interval of lengths $s$.
Pass to an almost everywhere convergent subsequence and use Fatou's
lemma in \eqref{w3.23}. We can also centre $\Pi_s$ at $z+y$ in \eqref{w3.22}, since
the segments lie within $|y|$ of both endpoints. The corresponding
family at the new centre is $g_s(\,\cdot-y)$, with the same bound
\eqref{w3.23}.

We now return to the commutator. For the $D_1$ term, integrate
by parts in $y$,
$$
 -\int k_s D_1\partial_z(W_j f_j)(z+y)\dd y
 =\int \big((\partial_y k_s)D_1+k_s\partial_yD_1\big)(W_j f_j)(z+y)\dd y.
$$
The other terms contain $r\delta_y\left(u^r/r\right)$ and $D_2$, each multiplying a derivative of the input. Since
$$
 rsm_s\le\frac{\alpha(N)}{\ell},\qquad sm_s=\frac{\alpha(N)}{\ell^2},
$$
\eqref{w3.21}--\eqref{w3.22} bound the integrand by $C\alpha(N)$ times
\begin{equation}\label{w3.24}
 \frac{\sqrt{\sigma_s(z)}}{\ell}
 \left(\Pi_s(Y^\sharp)(z)+\frac{g_s(z)}{N^{\frac{1}{4}}}\right)
 \left[\sqrt{b_j}
  \left(|\nabla f_j|+\frac{|f_j|}{\ell(1+M_j)^\lambda}\right)\right](z')
\end{equation}
in $\dlog{s}\dx\dt$ on $\{r>e^{-5N}\}$, with the kernel factors
understood as above. For the velocity factors, \eqref{w3.11}
and \eqref{w3.16} at $\mu=1$, together with \eqref{w2.32} and
\eqref{w3.23}, give
$$
 \int_{r>e^{-5N}}\int\sigma_s
 \left(|\Pi_s(Y^\sharp)|^2+\frac{|g_s|^2}{N^{\frac{1}{2}}}\right)
 \dlog{s}\frac{\dx\dt}{\ell^2}
 \le C N^{\frac{1}{2}}\mathcal E.
$$
For the last factor, translate back in $z$, change $s$ to
$j=\mu s$, and apply \eqref{w2.15}--\eqref{w2.16} and \eqref{w2.18},
$$
 \int_{r>e^{-5N}}\int
 b_j\left(|\nabla f_j|^2+\frac{|f_j|^2}{\ell^2(1+M_j)^{2\lambda}}\right)
 \dlog{j}\dx\dt
 \le C\mathcal E.
$$
By Cauchy--Schwarz, after integration against the two rescaled
kernels, the contribution of comparable lengths is at most
$$
 C\alpha(N)\left(N^{\frac{1}{2}}\mathcal E\right)^{\frac{1}{2}}
         \mathcal E^{\frac{1}{2}}
         \int_{\frac{1}{16}}^{16}\frac{\dd\mu}{\mu}
 \le C\kappa\,\mathcal E.
$$

\medskip\noindent\textbf{Frequency localization for separated lengths.}\enspace
In the remaining two ranges, $j<\frac{s}{16}$ and $j>16s$, let
$h=\min(s,j)$ be the shorter length. We treat all three possible
inputs from \eqref{w2.28} at once,
$$
 F\in\{ W_j f_j,\ W_j c_j^\sharp(f),\ W_j c_j^\flat(f)\}.
$$
The cutoff depending on $M_j$ may change the Fourier support of the
coefficient. In each case the outer $W_j$ restricts both $F$ and
$\nabla F$ to $\frac{1}{2}<j|\xi'|<2$, giving $W_s F=s\partial_s(W_s F)=0$
with $F$ held fixed. If $\xi,\xi'$ are the output and input frequencies, respectively, then
$$
 \frac12<s|\xi|<2,\qquad \frac12<j|\xi'|<2,\qquad
 \frac14<\frac12-\frac{2}{16}
 \le h|\xi-\xi'|\le 2+\frac{2}{16}<4 .
$$
Use the multiplier $\widetilde W_h$ from the proof of
Proposition~\ref{wp2.1}. Its symbol is one on
$\frac{1}{4}\le h|\xi|\le4$ and vanishes outside $\frac{1}{8}<h|\xi|<8$.
For almost every $(t,r)$ the functions $b$ and $\nabla F$ belong to $L^2_z$.
Their product is in $L^1_z$, and its Fourier transform is given by convolution.
The velocity in \eqref{w3.8} therefore carries frequency $\xi-\xi'$, so
$$
 W_s(b\cdot\nabla F)=W_s\big((\widetilde W_h b)\cdot\nabla F\big).
$$
Both components of $\widetilde W_h b$ are determined by the
localized quotient $U=\widetilde W_h\left(u^r/r\right)$. By incompressibility,
\begin{gather*}
 \widetilde W_h u^r=rU,\qquad
 \partial_z(\widetilde W_h u^z)=-2U-r\partial_r U,\\
 \widetilde W_h u^z=-2\partial_z^{-1}U-r\partial_z^{-1}\partial_r U .
\end{gather*}
Here $\partial_z^{-1}$ has symbol $(i\xi)^{-1}$ on this band.
Consequently
\begin{equation}\label{w3.25}
 \begin{aligned}
 \mathscr C_s\left(\frac{u^r}{r},F\right)
 &=-W_s\left[rU\,\partial_r F
      -(2\partial_z^{-1}U+r\partial_z^{-1}\partial_r U)\partial_z F\right]\\
 &=\mathscr C_s(U,F).
 \end{aligned}
\end{equation}
For the second equality, take $h$ fixed when evaluating the
commutator. By \eqref{w3.1} and the length derivative in the proof of
\eqref{w3.3},
\begin{gather*}
 D_1(U;y)+D_2(U;y)=\delta_y(\widetilde W_h u^z)+2yU,\\
 \int k_s(y)2yU\,\partial_z F(z+y)\dd y
 =2Us\partial_s(W_sF)=0.
\end{gather*}
The terms containing unshifted velocity factors vanish since
$\nabla(W_sF)=0$.

Write $U=U^\sharp+U^\flat$ according to \eqref{w2.31}. Specifically,
$$
 U^\iota=\partial_z^{-1}\widetilde W_h(Y^\iota\cdot e_z),\qquad
 \nabla U^\iota=\widetilde W_h Y^\iota,\qquad \iota\in\{\sharp,\flat\}.
$$
The gradient identity follows because each $Y^\iota$ is a gradient, $\partial_r$ commutes with the multiplier at fixed $h$, and $\partial_z^{-1}\widetilde W_h\partial_z=\widetilde W_h$.
For each $\iota\in\{\sharp,\flat\}$, collect the four quantities
that bound the terms in \eqref{w3.25} and the gradient of $U^\iota$,
$$
 \mathcal V_h^\iota=
     \frac{|U^\iota|}{h}+
     \frac{|\partial_z^{-1}U^\iota|}{h^2}+
     \frac{|\partial_z^{-1}\partial_r U^\iota|}{h}+|\nabla U^\iota|.
$$
The powers of $h$ correspond to one derivative of the velocity
quotient on this frequency band. We have
\begin{equation}\label{w3.26}
 \begin{gathered}
 \int (\mathcal V_h^\sharp)^2\dlog{h}\frac{\dx\dt}{\ell^2}
 \le C N^{\frac{1}{2}}\mathcal E,\\
 N^{\frac{1}{4}}\mathcal V_h^\flat\le Cm_h,\qquad
 \int m_h^{-\delta}(N^{\frac{1}{4}}\mathcal V_h^\flat)^p
 \dlog{h}\frac{\dx\dt}{\ell^2}\le C\mathcal E(V) .
 \end{gathered}
\end{equation}
Indeed, $\mathcal V_h^\iota$ is a sum of absolute values of
multipliers applied to components of $Y^\iota$. Their symbols are
$$
 \widetilde W(h\xi),\qquad \frac{\widetilde W(h\xi)}{ih\xi},\qquad
 \frac{\widetilde W(h\xi)}{(ih\xi)^2}.
$$
Each symbol has a uniformly bounded squared integral in $\dlog{h}$,
so Plancherel and \eqref{w2.32} give the first estimate.
For the other two use $Y^\flat=\int_0^\infty Y_j\dlog{j}$.
Only $\frac{h}{16}<j<16h$ contributes, since
$\frac{1}{2}<j|\xi|<2$ on the support of $\widehat Y_j$.
Thus $m_h\sim m_j$. The three kernels have uniformly bounded
$L^1_z$ norms. By \eqref{w2.33} and Young's inequality this proves
the pointwise estimate and gives
$$
 \begin{aligned}
 &\int m_h^{-\delta}(N^{\frac{1}{4}}\mathcal V_h^\flat)^p
           \dlog{h}\frac{\dx\dt}{\ell^2}\\
 &\qquad\le C\int\int_{\frac{h}{16}}^{16h}m_j^{-\delta}(N^{\frac{1}{4}}|Y_j|)^p
          \dlog{j}\dlog{h}\frac{\dx\dt}{\ell^2}
 \le C\mathcal E(V).
 \end{aligned}
$$

\medskip\noindent\textbf{Short inputs, $j<\frac{s}{16}$.}\enspace
Here $h=j$. In $2(\partial_z^{-1}U)\partial_z F$
differentiate the kernel of $W_j$. The factor $j^2$ from
$\partial_z^{-1}U$ then becomes $j^2/j=j$.
In both terms with a factor $r$, leave the derivative on $f_j$.
Since $\mu=\frac{j}{s}$, we have
$$
 rjm_s\le\frac{\mu\alpha(N)}{\ell},\qquad
 jm_s=\frac{\mu\alpha(N)}{\ell^2},\qquad
 \mu\max(\mu,\mu^{-1})^{\frac{1}{4}}=\mu^{\frac{3}{4}}.
$$
By \eqref{w3.21}, the resulting bound is $C\alpha(N) \mu^{\frac{3}{4}}$ times
\eqref{w3.24} with the substitution
$$
 \Pi_s(Y^\sharp)(z)+\frac{g_s(z)}{N^{\frac{1}{4}}}
 \quad\longmapsto\quad
 \mathcal V_j^\sharp(z+sw)+\mathcal V_j^\flat(z+sw).
$$
Apply $\sigma_s\le C$ to the first term and \eqref{w3.16}
to $N^{\frac{1}{4}}\mathcal V_j^\flat$ in the second. By \eqref{w3.26},
$$
 \begin{aligned}
 &\int_{r>e^{-5N}}\int \sigma_s(z)
 \left[(\mathcal V_j^\sharp)^2+(\mathcal V_j^\flat)^2\right](z+sw)
 \dlog{s}\frac{\dx\dt}{\ell^2}\\
 &\qquad\le C \left(N^{\frac{1}{2}}+N^{-\frac{1}{2}}\mu^{-\frac{2\delta}{p}}\right)
       \mathcal E.
 \end{aligned}
$$
The other squared factor is bounded as in \eqref{w3.24}.
The contribution of short inputs is therefore at most
$$
 C\alpha(N) N^{\frac{1}{4}}\mathcal E
 \int_0^{\frac{1}{16}}\mu^{\frac{3}{4}-\frac{\delta}{p}}\dlog{\mu}
 \le C\kappa\,\mathcal E.
$$

\medskip\noindent\textbf{Long inputs, $j>16s$.}\enspace
Now $h=s$, so the localized velocity $\widetilde W_s b$ is independent
of $j$. We split the input using \eqref{w2.28},
$$
 W_j f_j=W_j c_j^\sharp(f)+W_j c_j^\flat(f).
$$
For $c_j^\sharp(f)$ we have the unweighted derivative bound
\eqref{w2.29}. For $c_j^\flat(f)$ we have the amplitude bound
\eqref{w2.30}. Accordingly we estimate derivatives of the first
input directly and transfer the derivative of the second to the test.

\smallskip
\noindent\emph{Large input coefficients.}
Take $F=W_j c_j^\sharp(f)$ in \eqref{w3.25}.
For $2(\partial_z^{-1}U)\partial_z F$, differentiating $k_j$
gives $s^2/j=\frac{s}{\mu}$ after applying \eqref{w3.26}. In \eqref{w3.24}
use $\mathcal V_s^\sharp+\mathcal V_s^\flat$ at $z+sw$
for the velocity. The input factors satisfy
$$
 \sqrt{b_j}\frac{|c_j^\sharp(f)|}{\ell(1+M_j)^\lambda}
 \le \sqrt{b_j}\frac{|f_j|}{\ell(1+M_j)^\lambda}.
$$
Apply \eqref{w3.26} to $\mathcal V_s^\sharp$ and
\eqref{w3.16} at ratio one to $N^{\frac{1}{4}}\mathcal V_s^\flat$.
As in the short input estimate, the squared velocity factor
integrated against $\sigma_s\dlog{s}\,(\dx\dt/\ell^2)$ is bounded
by $C(N^{\frac{1}{2}}+N^{-\frac{1}{2}})\mathcal E$. The remaining length factor from
$\frac{s}{j}$ and \eqref{w3.21} is integrable,
$$
 \int_{16}^{\infty} \mu^{-1}\mu^{\frac{1}{4}}\dlog{\mu}
 =\frac43\,16^{-\frac{3}{4}}<\infty .
$$

Thus this term contributes at most $C\kappa\mathcal E$.

In the two terms with a factor $r$, the coefficients $rU$ and
$-r\partial_z^{-1}\partial_r U$ are independent of $j$ and bounded
in absolute value by $rs(\mathcal V_s^\sharp+\mathcal V_s^\flat)$.
Set $g_j=\mathbf1_{\{\frac{1}{R}<j<R\}}\nabla c_j^\sharp(f)$ independently of $s$.
Estimating the terms separately at each $j$ would leave an integral of $\dlog{\mu}$ over $\mu>16$, even before the loss in \eqref{w3.21}. Since the velocity factors are independent of $j$, we can first sum the derivatives,
$$
 \int_{16s}^\infty \mathbf1_{\{\frac{1}{R}<j<R\}}\nabla\big(W_j c_j^\sharp(f)\big)\dlog{j}
 =\mathscr W_s g .
$$
At fixed displacement $w$, apart from
the kernel factor $|k_1(w)|$, \eqref{w3.19} and
$rsm_s\le\alpha(N)/\ell$ bound the result by
$$
 C\alpha(N)\int_{r>e^{-5N}}\int
 \frac{\sqrt{\sigma_s(z)}}{\ell}
 (\mathcal V_s^\sharp+\mathcal V_s^\flat)(z+sw)
 |\mathscr W_s g(z+sw)|\dlog{s}\dx\dt .
$$
For $\mathcal V_s^\sharp$ apply Cauchy--Schwarz with the two integrals
$$
 \begin{gathered}
 \int_{r>e^{-5N}}\int |\mathcal V_s^\sharp(z+sw)|^2
                    \dlog{s}\frac{\dx\dt}{\ell^2},\\
 \int_{r>e^{-5N}}\int \sigma_s(z)|\mathscr W_s g(z+sw)|^2
                      \dlog{s}\dx\dt .
 \end{gathered}
$$
The first is at most $CN^{\frac{1}{2}}\mathcal E$ by \eqref{w3.26}.
By \eqref{w3.13} at each $t,r$ and
\eqref{w2.29}, the second integral is bounded by
$$
 C(1+|w|)^4\int_{r>e^{-5N}}\int|\nabla c_j^\sharp(f)|^2\dlog{j}\dx\dt
 \le C(1+|w|)^4\mathcal E(f) .
$$
After integration in $w$ the product, including the prefactor
$C\alpha(N)$, is at most $C\kappa\mathcal E$.

For $\mathcal V_s^\flat$ take the supremum over the reconstruction
lengths before using \eqref{w3.12},
\begin{align*}
 &\int \sqrt{\sigma_s(z)}\mathcal V_s^\flat(z+sw)
       |\mathscr W_s g(z+sw)|\dlog{s}\\
 &\qquad\le
 \left(\int\sqrt{\sigma_s(z)}\mathcal V_s^\flat(z+sw)\dlog{s}\right)
 \sup_{s>0}|\mathscr W_s g(z+sw)|.
\end{align*}
Use \eqref{w3.17} with $N^{\frac{1}{4}}\mathcal V_s^\flat$,
which satisfies both hypotheses by \eqref{w3.26}.
The first factor has $L^2(\{r>e^{-5N}\},\ell^{-2}\dx\dt)$
norm at most $CN^{-\frac{1}{4}}\mathcal E^{\frac{1}{2}}$.
By \eqref{w3.12} and \eqref{w2.29} the second has squared
$L^2(\dx\dt)$ norm at most
$$
 C(1+|w|)^4\int|\nabla c_j^\sharp(f)|^2\dlog{j}\dx\dt
 \le C(1+|w|)^4\mathcal E(f).
$$
Since $rsm_s\le\alpha(N)/\ell$, Cauchy--Schwarz bounds this
contribution by $(C\kappa/\sqrt N)\mathcal E$
after integration in $w$.

\smallskip
\noindent\emph{Small input coefficients.}
For $j>16s$ take $F=W_j c_j^\flat(f)$. We transfer the derivative
before splitting the velocity. The multiplier $\widetilde W_s$
acts only in $z$ and hence commutes with divergence. Explicitly,
$$
 \frac1r\partial_r\big(r\,\widetilde W_s u^r\big)
       +\partial_z(\widetilde W_s u^z)
 =2U+r\partial_r U-2U-r\partial_r U=0 .
$$
By \eqref{w3.25}, self-adjointness of $W_s$ and this cancellation,
\begin{equation}\label{w3.27}
\begin{aligned}
 &\int\eta T_s^0\,\mathscr C_s\left(\frac{u^r}{r},F\right)\dx\dt\\
 &\quad=-\int W_s(\eta T_s^0)\,(\widetilde W_s b)\cdot\nabla F\dx\dt\\
 &\quad=\int F\,(\widetilde W_s b)\cdot\nabla W_s(\eta T_s^0)\dx\dt .
\end{aligned}
\end{equation}
By \eqref{w2.2}, \eqref{w2.17} and \eqref{w2.29}, both $F$ and $W_s(\eta T_s^0)$ belong to $L^2(I;H^1)$ for almost every $s,j$. Their product belongs to $L^1(I;W^{1,1})$ and vanishes near the axis since $W_s$ preserves radial support. Thus \eqref{w3.27} follows by density, as $\widetilde W_s b$ is bounded on $I\times\R^3$. We retain the derivative of $\eta$ below.

In the two terms of $\widetilde W_s b$ carrying $r$ we put the
derivative on $\eta T_s^0$. For the term with
$-2\partial_z^{-1}U$ we put it on the kernel, using
$$
 \partial_z W_s(\eta T_s^0)=(\partial_z k_s)*(\eta T_s^0),
 \qquad |\partial_z^{-1}U|\le s^2(\mathcal V_s^\sharp+\mathcal V_s^\flat).
$$
The kernel derivative costs $s^{-1}$, leaving one factor of $s$.
Open the convolution at displacement $sw$ and translate so that the
test is evaluated at $z$. By \eqref{w3.26} the absolute value of
\eqref{w3.27} is bounded by
$$
 \begin{aligned}
 Cs\sum_{\iota\in\{\sharp,\flat\}}\int &|F(z+sw)|\mathcal V_s^\iota(z+sw)\\
 &{}\times\big(r|k_1(w)||\nabla(\eta T_s^0)(z)|
                  +|k_1'(w)||\eta T_s^0(z)|\big)\dd w\dx\dt .
 \end{aligned}
$$
Since $|r\partial_r\eta|\le C$,
$$
 r|\nabla(\eta T_s^0)|+|\eta T_s^0|
 \le C\mathbf1_{\{r>e^{-5N}\}}\big(r|\nabla T_s^0|+|T_s^0|\big).
$$
Open $W_j$ in $F$ and recall $z'=z+sw+jw'$. Use
$r\le\ell$ and $sm_j=\alpha(N)/(\mu\ell^2)$.
With the kernel factors
$(|k_1(w)|+|k_1'(w)|)|k_1(w')|\dd w\dd w'$ understood,
the bound for each $\iota$ at fixed $\mu=\frac{j}{s}>16$ after integration
in $s$ is
\begin{equation}\label{w3.28}
 \begin{aligned}
 &\frac{C\alpha(N)}{\mu}
 \int_{r>e^{-5N}}\int
 \sqrt{b_s}\left(|\nabla T_s^0|+\frac{|T_s^0|}{\ell}\right)\\
 &\qquad{}\times\frac{\mathcal V_s^\iota(z+sw)}{\ell}\,
 \frac{|c_j^\flat(f)(z')|}{m_j\sqrt{b_s(z)}}\dlog{s}\dx\dt .
 \end{aligned}
\end{equation}
By \eqref{w3.20} the factor $\sqrt{b_s}\left(|\nabla T_s^0|+|T_s^0|/\ell\right)$ has $L^2(\dlog{s}\dx\dt)$ norm at most $C\sqrt{\mathcal E}$ on $r>e^{-5N}$.

For the second line, \eqref{w2.7}--\eqref{w2.8} imply
$$
 \frac{\min(1,M_j(z'))}{\min(1,M_s(z))}
 \le C(1+|w|+|w'|)^{\frac{k}{2}}\mu^{\frac{a+k-1}{2}}.
$$
Since $|c_j^\flat(f)|/m_j\le C\min(1,M_j)$ and
$\sqrt{b_s}=\min(1,M_s)^{\frac{\delta}{2}}$, we get
$$
 \frac{|c_j^\flat(f)(z')|}{m_j\sqrt{b_s(z)}}
 \le C(1+|w|+|w'|)^C \mu^{\frac{(a+k)\delta}{4}}
      \min(1,M_j(z'))^{1-\frac{\delta}{2}}.
$$
For $\iota=\sharp$ we bound the last power of $\min(1,M_j)$
by one. By \eqref{w3.26} and translation in $z$, the squared norm
of $\mathcal V_s^\sharp(z+sw)/\ell$ in $\dlog{s}\dx\dt$ is at most
$CN^{\frac{1}{2}}\mathcal E$. Cauchy--Schwarz in \eqref{w3.28} and
integration in $\mu$ therefore give at most
$$
 C\alpha(N)N^{\frac{1}{4}}\mathcal E
   \int_{16}^\infty\mu^{-1+\frac{(a+k)\delta}{4}}\dlog{\mu}
 \le C\kappa\mathcal E .
$$
This is where transferring the derivative also for the large
velocity coefficients gives the summable factor $\frac{s}{j}$.

For $\iota=\flat$ we retain the power of $\min(1,M_j)$.
Apply H\"older's inequality with $\frac{1}{2}=\frac{1}{p}+\frac{\delta}{2p}$
and use \eqref{w3.26},
\begin{align*}
 &N^{\frac{1}{4}}\left\|\mathcal V_s^\flat(z+sw)\min(1,M_j(z'))^{1-\frac{\delta}{2}}
       \right\|_{L^2(\{r>e^{-5N}\},\ell^{-2}\dlog{s}\dx\dt)}\\
 &\quad\le C\mathcal E(V)^{\frac{1}{p}}
 \left(\int_{r>e^{-5N}}\int m_s^2
       \min(1,M_j(z'))^{\frac{(2-\delta)p}{\delta}}\dlog{s}\frac{\dx\dt}{\ell^2}\right)^{\frac{\delta}{2p}}\\
 &\quad\le C\mathcal E(V)^{\frac{1}{p}}
 \left(\mu^2\int_{r>e^{-5N}}\int m_j^2
       \min(1,M_j)^p\dlog{j}\frac{\dx\dt}{\ell^2}\right)^{\frac{\delta}{2p}}
 \le C \mu^{\frac{\delta}{p}}\mathcal E^{\frac{1}{2}}.
\end{align*}
In the second step we used $m_s=\mu m_j$, $(2-\delta)p/\delta\ge p$
and translation in $z$. The last inequality follows from \eqref{w2.13}.
Applying Cauchy--Schwarz to the two lines of \eqref{w3.28}
and then integrating in $\mu$ gives at most
$$
 \frac{C\alpha(N)}{N^{\frac{1}{4}}}\mathcal E
 \int_{16}^\infty \mu^{-1+\frac{(a+k)\delta}{4}+\frac{\delta}{p}}\dlog{\mu}
 \le \frac{C\kappa}{\sqrt N}\mathcal E,
$$
since $-1+(a+k)\delta/4+\frac{\delta}{p}<0$.
The displacements can now be integrated by the rapid decay of
$k_1,\partial_x k_1$.

\medskip\noindent\textbf{Removal of the length cutoffs.}\enspace
The length restrictions do not affect the constants in
\eqref{w3.12}--\eqref{w3.13}. To remove them in the original pairing,
use the boundedness of $b$ and $u^r/r$ on $I$ and the estimate
$$
 \sup_{\xi\ne0}\int_0^\infty
 \left(|W(s\xi)|^2+\left|s\partial_s W(s\xi)\right|^2\right)\dlog{s}<\infty .
$$
Indeed, Plancherel applied to \eqref{w3.8} gives
\begin{align*}
 &\left\|\mathscr C_s\left(\frac{u^r}{r},F\right)
           \right\|_{L^2(\dlog{s}\dx\dt)}\\
 &\qquad\le C\sup_I\|b\|_{L^\infty}\|\nabla F\|
         +C\sup_I\left\|\frac{u^r}{r}\right\|_{L^\infty}\|F\|
\end{align*}
for every $F\in L^2(I;H^1)$. Since $|T_s^0|\le |f_s|$ is square
integrable in $\dlog{s}\dx\dt$ by \eqref{w2.2}, we may first send
$S\to\infty$ with $F=f^{(R)}$. Next apply the estimate to
$F=f-f^{(R)}$, which tends to zero in $L^2(I;H^1)$ by \eqref{w2.2}.
Cauchy--Schwarz gives \eqref{w3.18} as $R\to\infty$.
\end{proof}

\begin{lemma}[Translations in the square function]\label{wl3.5}
\statementbookmark{Lemma}{Translations in the square function}
For either scalar and the cutoff $\eta$ of Proposition~\ref{wp3.1},
\begin{equation}\label{w3.29}
 \left|\int\eta(1-G(M_h))f_s(z+y)\mathscr D_{s,y}\dd\Lambda\dx\dt\right|
 \le C\kappa\,\mathcal E.
\end{equation}
\end{lemma}
\begin{proof}
Here $D_i=D_i\left(u^r/r;y\right)$ for $i=1,2$. We can separate these terms before integrating by parts. Indeed, \eqref{w3.1} bounds $|D_1|$ by $4|y|\left\|u^r(t)/r\right\|_{L^\infty}$, and the identity for $\delta_y u^z$ gives
$$
 |D_1|+|D_2|\le C\big(\|b(t)\|_{L^\infty}+|y|\left\|\frac{u^r(t)}{r}\right\|_{L^\infty}\big).
$$
For fixed $I$, absolute convergence follows from \eqref{w2.2} for the first summand and the first moment estimate at the end of Lemma~\ref{waveid} for the second.

The weight $1-G(M_h(z))$ does not depend on $s,y$ at fixed $h,z$ and
vanishes for $M_h\ge1$. In the first term of the definition of
$\mathscr D_{s,y}$ just before \eqref{w3.4}, integrate by parts in $s$ using
$$
 2 f_s(z+y)s\partial_s f_s(z+y)=s\partial_s(f_s(z+y))^2,\qquad
 \left|s\partial_s\psi\left(\frac{s}{h}\right)\right|=\left|2-\frac{as}{s+h}\right|\psi\left(\frac{s}{h}\right)\le C\psi\left(\frac{s}{h}\right).
$$
In the $D_1$ term integrate
$f_s(z+y)\partial_z f_s(z+y)=\frac12\partial_y(f_s(z+y))^2$ by parts in $y$, using
$$
 |y\partial_y K_h(y)|\le C K_h(y),\qquad \partial_yD_1=-2\delta_y \ur .
$$
The left side of \eqref{w3.29} is therefore at most
\begin{equation}\label{w3.30}
 \begin{aligned}
 &C\int_{r>e^{-5N}}\mathbf1_{\{M_h(z)\le1\}}\!
 \left(|\delta_y \ur|+\frac{|D_1|}{|y|}\right)|f_s(z+y)|^2\dd\Lambda\dx\dt\\
 &\quad+C\int_{r>e^{-5N}}\mathbf1_{\{M_h(z)\le1\}}
 (r|\delta_y \ur|+|D_2|)|f_s(z+y)||\nabla f_s(z+y)|\dd\Lambda\dx\dt .
 \end{aligned}
\end{equation}
Here and below the value at $y=0$ is immaterial. To justify
both integrations by parts insert $\chi\left((\log s)/L\right)\chi\left(y/(Lh)\right)$ with
$\chi\in C_c^\infty(\R)$ equal to one near zero. Applying $s\partial_s$
or $y\partial_y$ to the cutoff gives a uniformly bounded factor tending
pointwise to zero as $L\to\infty$. The error terms are therefore
dominated by the integrands in \eqref{w3.30}, whose integrability
we now verify.

Set $\mu=\frac{s}{h}$ and $w=\frac{y}{h}$. By \eqref{w3.22} centred at $z+y$,
$$
 |\delta_y \ur|+\frac{|D_1|}{|y|}+\frac{|D_2|}{r}
 \le Ch(1+|w|)^2
 \left(\Pi_h(Y^\sharp)(z+y)+\frac{g_h(z+y)}{N^{\frac{1}{4}}}\right),
$$
where \eqref{w3.23} holds uniformly in $w$. On the support of the
indicator, \eqref{w2.7}--\eqref{w2.8} give
$$
 M_h(z+y)\le C(1+|w|)^{\frac{k}{2}},\quad
 M_s(z+y)\le M_h(z+y)
 \begin{cases}
 \mu^{-\frac{1}{2}},&\mu\le1,\\
 \mu^{\frac{a+k-1}{2}},&\mu>1 .
 \end{cases}
$$
To use \eqref{w2.18} on one factor of $f_s$, write out
\eqref{w3.9} at the other factor as
$$
 \frac{|f_s|}{m_s}\frac{(1+M_s)^\lambda}{\sqrt{b_s}}
 =\sqrt{\sigma_s}(1+M_s)^{\frac{5}{4}+\lambda}
 \le\sqrt{\sigma_s}(1+M_s)^{\frac{3}{2}}.
$$
The preceding bounds therefore yield
\begin{equation}\label{w3.31}
 \begin{aligned}
 &\mathbf1_{\{M_h(z)\le1\}}
 \frac{|f_s(z+y)|}{m_s}\frac{(1+M_s(z+y))^\lambda}{\sqrt{b_s(z+y)}}\\
 &\qquad\le C\sqrt{\sigma_s(z+y)}(1+|w|)^{\frac{3k}{4}}
 \begin{cases}
 \mu^{-\frac{3}{4}}, & 0<\mu\le1,\\
 \mu^{\frac{3(a+k-1)}{4}}, & \mu>1 .
 \end{cases}
 \end{aligned}
\end{equation}
Recall from the definition of $\dd\Lambda$ that
$$
 \dlog{s}\dlog{h}=\dlog{s}\dlog{\mu},\qquad
 K_h(y)\dd y=K_1(w)\dd w,\qquad
 \psi(\mu)hm_s=\frac{\alpha(N) \mu\beta_a(\mu)}{\ell^2}.
$$
Use $r\le\ell$ and translate $z+y$ back to $z$ at fixed $s,\mu,w$.
The two factors to be paired in $L^2(\dlog{s}\dx\dt)$ on $r>e^{-5N}$
are
$$
 \sqrt{b_s}\left(\frac{|f_s|}{\ell(1+M_s)^\lambda}+|\nabla f_s|\right),
 \qquad
 \frac{\sqrt{\sigma_s}}{\ell}
 \left(\Pi_{\frac{s}{\mu}}(Y^\sharp)+\frac{g_{\frac{s}{\mu}}}{N^{\frac{1}{4}}}\right).
$$
By \eqref{w2.15}--\eqref{w2.18}, the first norm is at most
$C\mathcal E^{\frac{1}{2}}$. For the second we have
$$
 \begin{gathered}
 \int_{r>e^{-5N}}\int\sigma_s|\Pi_{\frac{s}{\mu}}(Y^\sharp)|^2
       \dlog{s}\frac{\dx\dt}{\ell^2}
 \le C(1+\mu)^2N^{\frac{1}{2}}\mathcal E,\\
 \int_{r>e^{-5N}}\int\sigma_s\frac{|g_{\frac{s}{\mu}}|^2}{N^{\frac{1}{2}}}
       \dlog{s}\frac{\dx\dt}{\ell^2}
 \le C \mu^{\frac{2\delta}{p}}N^{-\frac{1}{2}}\mathcal E.
 \end{gathered}
$$
The first line uses \eqref{w3.11} and \eqref{w2.32}.
The second uses \eqref{w3.16} with ratio $\frac{1}{\mu}$ and \eqref{w3.23}.
As $\mu^{\frac{\delta}{p}}\le1+\mu$, Cauchy--Schwarz now bounds \eqref{w3.30}
by $C\alpha(N) N^{\frac{1}{4}}\mathcal E$ times
$$
 \left(\int_0^1 \mu^{1-\frac{3}{4}}\dlog{\mu}
    +\int_1^\infty \mu^{2-a+\frac{3(a+k-1)}{4}}\dlog{\mu}\right)
 \int_\R (1+|w|)^{-k+2+\frac{3k}{4}}\dd w.
$$
For $a=192$ and $k=24$ the three powers are $\frac{1}{4},-\frac{115}{4},-4$,
respectively. All three integrals converge. Since
$\alpha(N) N^{\frac{1}{4}}=\kappa$, this proves \eqref{w3.29}.
\end{proof}

On the support of $1-\eta$ we have $r\le2e^{-5N}$, so
the estimate of $b^{\rm out}$ in \eqref{w1.35} applies.
\begin{lemma}[Transport near the axis]\label{wl3.6}
\statementbookmark{Lemma}{Transport near the axis}
Multiplying the integrands of the last two terms of \eqref{w3.5} by
$1-\eta$ gives two integrals of absolute value at most $Ce^{-\frac{N}{8}}H$
each. The term containing $1-\frac r\ell$ satisfies the same bound
on the whole space.
\end{lemma}
\begin{proof}
Let $X$ denote any one of
$$
 \left(\int |f_s|^2\dlog{s}\right)^{\frac{1}{2}},\qquad
 \left(\int |s\partial_s f_s|^2\dlog{s}\right)^{\frac{1}{2}},\qquad
 \int W_s T_s^0\dlog{s} .
$$
For $R\in\{2e^{-5N},e^{-3N}\}$,
\begin{equation}\label{w3.32}
 \|\mathbf1_{\{r\le R\}} X\|\le C R N^C\sqrt H,\qquad
 \|X\|+\|X\|_{L^2_tL^3_x}\le CN^C\sqrt H .
\end{equation}
Indeed the $L_z^2$ norm at each $t,r$ is at most $C\|f(r)\|_{L^2_z}$
by \eqref{w2.2}, its version for $s\partial_sW_s$, and $|T_s^0|\le |f_s|$.
Use \eqref{w1.27} and \eqref{w1.28} to bound the first norm and $\|X\|$.
The gradient of either square function is bounded by the square function
of the gradient. For the third expression,
$$
 \|\nabla X\|^2\le2\int\big(|\nabla f_s|^2+
             |\nabla(A_sf_s)|^2\big)\dlog{s}\dx\dt
 \le C(H+\mathcal E(f))\le CN^2 H
$$
by \eqref{w2.17}. Use
$\|X\|_{L^2_tL^3_x}^2\le C\|X\|\|\nabla X\|$.

Recall the splitting in \eqref{w1.35},
$$
 b=b^{\rm in}+b^{\rm out},\qquad
 \sup_I\|b^{\rm in}\|_{L^6}\le Ce^{-\frac{N}{2}},\qquad
 \sup_I\|b^{\rm out}\|_{L^\infty(r<2e^{-5N})}\le C_0 e^{\frac{9N}{2}}.
$$
Insert \eqref{w3.8} into the commutator term. For $b\cdot\nabla f_s$
apply Cauchy--Schwarz in $s$. For $W_s(b\cdot\nabla f)$ move $W_s$
onto $T_s^0$, giving the third choice of $X$ above.
The remaining differentiated factor has $L^2$ norm at most $\sqrt H$.
Thus, for $R=2e^{-5N}$, \eqref{w3.32} bounds these terms by
$$
 \begin{aligned}
 &C\sqrt H\left(\sup_I\|b^{\rm in}\|_{L^6}\,\|X\|_{L^2_tL^3_x}
 +\sup_I\|b^{\rm out}\|_{L^\infty(r<R)}
       \|\mathbf1_{\{r\le R\}}X\|\right)\\
 &\qquad\le C_0 N^C(e^{-\frac{N}{2}}+e^{\frac{9N}{2}}R)H
 \le C_0N^Ce^{-\frac{N}{2}}H.
 \end{aligned}
$$
The term in $\left(u^r/r\right) s\partial_s f_s$ pairs two square functions.
By \eqref{ell} and \eqref{w1.23},
$\sup_I\|\left(u^r/r\right)\|_{L^6}\le Ce^{\frac{5N}{2}}$. Use one small inner $L^2$ norm and
one $L^2_tL^3_x$ norm in \eqref{w3.32}. The bound is
$CN^C e^{\frac{5N}{2}}R H$.

In the last integral of \eqref{w3.5}, use
$$
 D_1\left(\frac{u^r}r;y\right)+D_2\left(\frac{u^r}r;y\right)
 =\delta_y u^z+2y\frac{u^r}r.
$$
Integrate the part in $2yu^r/r$ by parts in $y$
on the square, using $|\partial_y(yK_h)|\le CK_h$. The remaining velocities
are differences of $b$ or $u^r/r$. Translate to the point $z+y$ of the two
scalar factors. The absolute value of a velocity at the other point
is averaged with $K_h$. Since this kernel is even, decreasing on $(0,\infty)$ and has integral one, $K_h*|g|\le\mathcal M g$.
Use $0\le1-G\le1$ and $\int\psi\left(\frac{s}{h}\right)\dlog{h}=1$. With $R=2e^{-5N}$,
the translated terms are bounded in absolute value by
\begin{align*}
 &C\int_{r\le R}(|b|+\mathcal M b)
 \left(\int |f_s|^2\dlog{s}\right)^{\frac{1}{2}}
 \left(\int |\nabla f_s|^2\dlog{s}\right)^{\frac{1}{2}}\dx\dt\\
 &\quad+C\int_{r\le R}\left(\left|\frac{u^r}{r}\right|+\mathcal M\ur\right)
 \int\big(|f_s|^2+|s\partial_s f_s|^2\big)\dlog{s}\dx\dt .
\end{align*}
The first integral is estimated as for $b\cdot\nabla f_s$, the second
as for $\left(u^r/r\right) s\partial_s f_s$. Indeed $\mathcal M$ is bounded on
$L^6_z$ and preserves the bound for $b^{\rm out}$ on $r<R$ since
it acts only in $z$.

For the term without a cutoff, \eqref{w2.10} gives
$|m\partial_m F|\le CQ_h^2$ at $m=m_h$ and $\mathbf x=\mathbf f_h$.
By \eqref{w2.5} and the preceding kernel bound,
\begin{align*}
 &\int\left(1-\frac r\ell\right)\left|\frac{u^r}{r}\right|
               |m\partial_m F|\dlog{h}\dx\dt\\
 &\quad\le C\int\left(1-\frac r\ell\right)
    \int\!\!\int\psi\left(\frac{s}{h}\right)\left(K_h*\left|\frac{u^r}{r}\right|\right)
             |f_s|^2\dlog{h}\dlog{s}\dx\dt\\
 &\quad\le C\int\left(1-\frac r\ell\right)\mathcal M \ur
               \int |f_s|^2\dlog{s}\dx\dt .
\end{align*}
On $r\le e^{-3N}$ use the first estimate in \eqref{w3.32}
with $R=e^{-3N}$. On $r>e^{-3N}$ use
$1-\frac{r}{\ell}=e^{-6N}/\ell\le e^{-3N}$ and the second estimate.
Both contributions are bounded by
$CN^C e^{\frac{5N}{2}}e^{-3N}H=CN^C e^{-\frac{N}{2}}H$.
All the preceding bounds are at most $Ce^{-\frac{N}{8}}H$ for large $N$.
\end{proof}

\newpage
\begin{prop}[Exclusion of the first crossing]\label{exclude}
\statementbookmark{Proposition}{Exclusion of the first crossing}
For every sufficiently small absolute $\kappa>0$ and all sufficiently
large $N$ satisfying \eqref{w1.21},
\begin{equation}\label{w3.34}
 \sup_{t_0\le t<T}\big(\|J(t)\|_{L^2}^2+N^{\frac{1}{2}}\|\Omega(t)\|_{L^2}^2\big)\le e^{5N}.
\end{equation}
\end{prop}
\begin{proof}
Suppose the energy first reaches $e^{5N}$ at $t_1<T$, as in
\eqref{w1.23}. Move the initial term of \eqref{w3.5} to the right. By \eqref{w2.10}
and $\mathscr H_h\ge G(M_h)L_h^2$, the remaining left side bounds
$c\mathcal E(f)$ from below, with an absolute $c>0$. The initial term is
at most $\frac12\|f(t_0)\|_{L^2}^2$ by \eqref{w2.6}.
For the last two transport integrals insert $1=\eta+(1-\eta)$.
By Proposition~\ref{wp3.1} and Lemmas~\ref{wl3.5}--\ref{wl3.6},
their sum together with the term containing $1-\frac{r}{\ell}$ has absolute
value at most
$$
 C\kappa\,\mathcal E+Ce^{-\frac{N}{8}}H .
$$
Sum over $f=J,V$. The initial terms are bounded by
$C_0\sqrt N\le e^{-\frac{N}{64}}H$ since $H\ge e^{5N}$.
Adding the source estimates \eqref{w2.37}--\eqref{w2.38} yields
\begin{equation}\label{w3.33}
 \mathcal E\le C\kappa\,\mathcal E+Ce^{-\frac{N}{64}}H .
\end{equation}
To absorb the error involving $H$ we use Lemma~\ref{wl2.5}. Its lower bound follows from the quadratic energy identities and the estimates at the crossing, independently of \eqref{w3.33}.
Choose $\kappa$ small enough for Lemma~\ref{wl2.5}, the source bounds
and $C\kappa\le\frac{1}{4}$. For large $N$, \eqref{w2.26} gives
$$
 Ce^{-\frac{N}{64}}H
 \le C e^{-(\frac{1}{64}-\frac{1}{2048})N}\mathcal E(J)
 \le \frac14\mathcal E .
$$
We obtain $0<\mathcal E(J)\le\mathcal E\le\frac12\mathcal E$,
a contradiction.
\end{proof}

\begin{proof}[Completion of the second proof of Theorem~\ref{main}]
Fix one sufficiently large $N$ satisfying \eqref{w1.21} with $\kappa$ as in Proposition~\ref{exclude}. Then \eqref{w3.34} gives $\sup_{t_0\le t<T}\|\Omega(t)\|_{L^2}\le N^{-\frac{1}{4}}e^{\frac{5N}{2}}$. Lemma~\ref{continue} contradicts the maximality of $T$.
\end{proof}

\clearpage\bookmarksetup{startatroot}
\markboth{Comparison of the two proofs}{Comparison of the two proofs}

\section{Comparison of the two proofs}\label{relation}
The two arguments can be compared before taking an energy estimate. The linear drift in Section~\ref{intro} transports $(r,z)$ to $(\lambda r,\lambda^{-2}z)$, where
$$
 \lambda(t)=\exp\left(\int_{t_0}^t\beta(\sigma)\dd\sigma\right),
 \qquad(\lambda r)\dd(\lambda r)\dd(\lambda^{-2}z)=r\dr\dz
$$
at each fixed time. We compute the effect of this map on the two axial tests. This change of variables acts on the test data at fixed time and differs from the Navier--Stokes scaling.

\begin{lemma}[Axial dilation of the two tests]\label{dilation}
\statementbookmark{Lemma}{Axial dilation of the two tests}
Fix $\lambda,r,a,s>0$ and $f\in L^2_z$. Write $f_\lambda(y)=f(\lambda^2 y)$. Use the superscript $(r)$ to indicate the radius in \eqref{prox}. Then
\begin{gather}
 \mathcal P_a^{(\lambda r)} f_\lambda
   =(\mathcal P_a^{(r)}f)_\lambda,\label{dilatep}\\
 W_{\frac{s}{\lambda^2}} f_\lambda=(W_s f)_\lambda,\qquad
 (\lambda r)^2\frac{s}{\lambda^2}|W_{\frac{s}{\lambda^2}}f_\lambda|
     =r^2s\big(|W_s f|\big)_\lambda .\label{dilatew}
\end{gather}
Fix an obstacle width $0<d\le2\alpha(N)$ as in Section~\ref{sec:obstacles}. If $H$ is the pointwise least minimizer in \eqref{obst} for the prescribed input $\Gamma_L$, then $H_\lambda$ is the least minimizer for $(\Gamma_L)_\lambda$ at the same width, with
$$
 -\frac{\partial_y H_\lambda}{(\lambda r)^2}
 =\left(-\frac{\partial_z H}{r^2}\right)_\lambda .
$$
\end{lemma}
\begin{proof}
The dilation is an order-preserving bijection on the axial functions, with inverse given by $\frac{1}{\lambda}$. By change of variables in the $L^2$ norm and in the total variation of any $g\in L^2_z$,
$$
 \frac12\|f_\lambda-g_\lambda\|_{L^2_y}^2+
  \frac a{(\lambda r)^2}\TV_y(g_\lambda)
 =\lambda^{-2}\left(\frac12\|f-g\|_{L^2_z}^2+\frac a{r^2}\TV_z(g)\right).
$$
Uniqueness gives \eqref{dilatep}. For every competitor $H$ in \eqref{obst},
$$
 F_{\pm d}((\Gamma_L)_\lambda)=(F_{\pm d}(\Gamma_L))_\lambda,\qquad
 \int_\R|\partial_y H_\lambda|^2\dd y
  =\lambda^2\int_\R|\partial_z H|^2\dz .
$$
This identifies the least minimizer. Rescaling the convolution kernel gives $W_{s/\lambda^2}f_\lambda(y)=(W_s f)(\lambda^2 y)$. Since $(\lambda r)^2s/\lambda^2=r^2s$, both identities in \eqref{dilatew} follow.
\end{proof}

To compare the averages in \eqref{w2.5}, rescale both lengths $s,h$ and the axial displacement $y$. The averaging measure is unchanged, since
$$
 K_{\frac{h}{\lambda^2}}\left(\frac{y}{\lambda^2}\right)\frac{\dd y}{\lambda^2}=K_h(y)\dd y,\quad
 \frac{\frac{s}{\lambda^2}}{\frac{h}{\lambda^2}}=\frac sh,\quad
 \frac{\dd\left(\frac{s}{\lambda^2}\right)}{\frac{s}{\lambda^2}}=\frac{\dd s}s .
$$
The normalization in \eqref{w2.1} uses $\ell=r+e^{-6N}$ in place of $r$. The effect of the shift can be read off by differentiating under the same dilation at $\lambda=1$,
$$
 (r\partial_r-2s\partial_s)\log(r^2s)=0,\qquad
 (r\partial_r-2s\partial_s)\log(\ell^2s)
     =-2\left(1-\frac r\ell\right).
$$
This accounts for the term with $1-\frac r\ell$ in \eqref{w3.5}, estimated in Lemma~\ref{wl3.6}. On the principal annulus $\frac{\ell}{r}\le1+e^{-3N}$.

At level $s\ge0$ in Part~I, the obstacle width in Section~\ref{sec:obstacles} and the projection parameter in \eqref{vel:levels} are, respectively,
$$
 2\alpha(N)e^{-s}=2\kappa e^{-s}N^{-\frac{1}{4}},\qquad
 2K\alpha(N)^2e^{-s}=2K\kappa^2 e^{-s}N^{-\frac{1}{2}}.
$$
For a length $h>0$ in Part~II, the values at which the normalized coefficients in \eqref{w2.1} have magnitude one are given by
$$
 \begin{gathered}
 |W_hJ|=m_h\quad\Longleftrightarrow\quad
         \ell^2h|W_hJ|=\kappa N^{-\frac{1}{4}},\\
 |W_h(N^{\frac{1}{4}}\Omega)|=m_h\quad\Longleftrightarrow\quad
         \ell^2h|W_h\Omega|=\kappa N^{-\frac{1}{2}}.
 \end{gathered}
$$
Thus the powers of $N$ agree separately for $J$ and $\Omega$. The dependence on $\kappa$ in the second line differs from that of the projection width.

The two proofs obtain additional dissipation in different ways.
In the notation of Sections~\ref{firstinterval} and~\ref{sec:obstacles}, take
$a=2K\alpha(N)^2e^{-s}$ and $\rho=\log r$. The projection inequality just before \eqref{normal} gives $M_a\ge0$.
The radial identity \eqref{rad} and the opposite curvatures in \eqref{flow} used in
\eqref{localenergy} give control of the following two quantities, respectively,
$$
 \int_I\int_\R M_a\dd\rho\dt,\qquad
 \frac{2\alpha(N)e^{-s}}{M^2}\int_I\int
 \left|\frac{\partial_z^2 H}{r^2}\right||\nabla\Gamma_L|^2\frac{\dx\dt}{r^2}.
$$
Here $H$ is the constrained function in \eqref{obst} and $M=16(1+\|\Gamma_0\|_{L^\infty})$.
The Hessian and the explicit radial differentiation in \eqref{w3.5} give control of
$$
 \int G(M_h)L_h^2\dlog{h}\dx\dt,\qquad
 \int m_h^2\min(M_h^p,1)\dlog{h}\frac{\dx\dt}{\ell^2}.
$$
In Part~I the coefficient to be absorbed in the final estimate is bounded by
$$
 \frac CK+C(1+K)\alpha(N)^2\sqrt N
   =\frac CK+C(1+K)\kappa^2.
$$
One first takes $K$ large and then $\kappa$ small. In Part~II the choice $V=N^{\frac{1}{4}}\Omega$ in \eqref{w1.20} leads directly to the coefficient $C\kappa$ in \eqref{w3.33}.
Under \eqref{criterion}, either choice is admissible for all sufficiently large $N$ with $e^{-N}<r_0$ and
$A N^{\frac{1}{4}-\gamma}\le\kappa$. At $\gamma=\frac{1}{4}$ we may use the smaller of the two admissible constants in Theorem~\ref{main}.

\medskip\noindent\textbf{What a large projection error implies.}\enspace
The bounds above compare the powers of $N$. There is also a direct comparison on one axial line. If $f(z)$ differs from $\mathcal P_a f(z)$ by at least $m$, we will find a change in $f$ within distance $2a/(mr^2)$ of $z$. Integrating this estimate bounds the projection error by a weighted integral of wavelet coefficients. We suppress $t,r$ in functions of $z$.

\begin{prop}[Projection residual and axial differences]\label{bridge}
\statementbookmark{Proposition}{Projection residual and axial differences}
Fix $r,a>0$. Let $f\in H^1(\R_z)$ be real-valued and set $g=\mathcal P_a f$. By Lemma~\ref{line}, $g\in H^1(\R_z)$. We take the continuous representatives of $f$ and $g$. Then, for every $s>0$,
\begin{equation}\label{bridgelow}
 \left(|W_sf|-\frac{a\|\partial_z k_1\|_{L^1_z}}{r^2s}\right)_+\le |W_sg| .
\end{equation}
If $|f(z)-g(z)|\ge m>0$, set $L=2a/(mr^2)$. For some $\sigma\in\{-1,1\}$
and $0<L_0\le L$,
\begin{equation}\label{bridgehigh}
 \left|\frac1L\int_0^{L_0} \big(f(z)-f(z+\sigma y)\big)\dd y\right|
 \ge \frac m2 .
\end{equation}
For $2<q<4$ it follows that
\begin{equation}\label{bridgeq}
 \|f-\mathcal P_a f\|_{L^q_z}^q
 \le C_{q,W}\left(\frac{2a}{r^2}\right)^{q-2}
 \int_0^\infty s^{2-q}\|W_s f\|_{L^2_z}^2\dlog{s} .
\end{equation}
\end{prop}

\begin{proof}
By Lemma~\ref{line} and \eqref{contact}, we may choose $w$ with
$$
 \partial_z w=r^2(f-g),\qquad |w|\le a,\qquad w\partial_z g=-a|\partial_z g| .
$$
Since $f-g\in H^1(\R_z)$, $w$ is continuously differentiable. Thus
$$
 |W_s(f-g)|=r^{-2}|\partial_z k_s*w|
 \le r^{-2}\|\partial_z k_s\|_{L^1_z}\|w\|_{L^\infty_z}\le\frac{a}{r^2s}\|\partial_z k_1\|_{L^1_z} ,
$$
which gives \eqref{bridgelow} by the triangle inequality.

Put $\epsilon=\operatorname{sgn}(f(z)-g(z))$ and choose $\sigma$
such that $\epsilon\sigma w(z)\ge0$. Stop at the first $y\in(0,L]$
with $\epsilon\sigma w(z+\sigma y)=-a$, or at $L$ if there is no such
point. Denote the stopping distance by $L_0$. On $(0,L_0)$ one has
$$
 \epsilon\sigma w(z+\sigma y)>-a
 \quad\Longrightarrow\quad
 \epsilon\sigma \partial_z g(z+\sigma y)\le0\quad\text{a.e.}
$$
Indeed, $\epsilon\sigma\partial_z g>0$ would force $\epsilon\sigma w=-a$
by the contact identity. Absolute continuity gives
$\epsilon(f(z)-g(z+\sigma y))\ge m$ for $0\le y\le L_0$. Hence
\begin{align*}
 \epsilon\int_0^{L_0}\big(f(z)-f(z+\sigma y)\big)\dd y
 &=\epsilon\int_0^{L_0}\big(f(z)-g(z+\sigma y)\big)\dd y
   +\frac{\epsilon\sigma}{r^2}\big(w(z)-w(z+\sigma L_0)\big)\\
 &\ge
 \begin{cases}
 mL_0+\frac{a}{r^2},&\epsilon\sigma w(z+\sigma L_0)=-a,\\
 mL-\frac{a}{r^2},&L_0=L\text{ without contact}.
 \end{cases}
\end{align*}
Both lower bounds are at least $a/r^2=\frac{mL}{2}$. This proves
\eqref{bridgehigh} with the full length $L$ in the denominator.

At $m=|g(z)-f(z)|>0$, Cauchy--Schwarz yields
\begin{align*}
 \frac{m^2L^2}{4}
 &\le \left(\int_0^{L_0} y^{q-1}\dd y\right)
       \int_0^{L_0}\frac{|f(z+\sigma y)-f(z)|^2}{y^{q-1}}\dd y\\
 &\le\frac{L^q}{q}\int_{|y|\le L}
       \frac{|f(z+y)-f(z)|^2}{|y|^{q-1}}\dd y .
\end{align*}
Multiply by $4m^{q-2}/L^2$ and substitute $mL=2a/r^2$. This gives
$$
 |g(z)-f(z)|^q\le
 \frac4q\left(\frac{2a}{r^2}\right)^{q-2}
 \int_{|y|\le L}\frac{|f(z+y)-f(z)|^2}{|y|^{q-1}}\dd y .
$$
Extend the last integral to the whole line and integrate in $z$. By Plancherel's theorem and scaling,
\begin{align*}
 \int_\R\frac{\|f(\cdot+y)-f\|_{L^2_z}^2}{|y|^{q-1}}\dd y
 &\sim \int_\R|\xi|^{q-2}|\widehat f(\xi)|^2\dd\xi\\
 &\sim \int_0^\infty s^{2-q}\|W_s f\|_{L^2_z}^2\dlog{s}.
\end{align*}
Indeed, $|e^{iv}-1|^2/|v|^{q-1}$ is integrable precisely for $2<q<4$, and $W$ is nonzero and supported in $\frac{1}{2}<|\xi|<2$. This proves \eqref{bridgeq}.
\end{proof}

For $f=\Omega$, the scale in \eqref{bridgehigh} satisfies $r^2Lm=2a$.
For the other equation suppose $|\Gamma|\le\alpha(N)$ on the line and
$|J(z)|\ge m>0$. Taking $L=4\alpha(N)/(mr^2)$ gives directly
$$
 \left|\frac1L\int_0^L J(z+y)\dd y\right|
 =\frac{|\Gamma(z+L)-\Gamma(z)|}{Lr^2}\le\frac m2 .
$$
Thus \eqref{bridgehigh} holds for $J$ with $L_0=L$ and $\sigma=1$.
Consequently, the two axial differences are detected at lengths satisfying
$$
 \begin{gathered}
 r^2Lm=2a=4K\alpha(N)^2 e^{-s}
 \quad\text{for }|\Omega-\mathcal P_a\Omega|\ge m,\quad a=2K\alpha(N)^2e^{-s},\\
 r^2Lm=4\alpha(N)\quad\text{for }|J|\ge m .
 \end{gathered}
$$
Here $s$ is the level in Part~I. For fixed $s,K,\kappa$ the right sides are proportional to $N^{-\frac{1}{2}}$ and $N^{-\frac{1}{4}}$, respectively. These are the powers of $N$ in the corresponding wavelet tests.

\section*{Acknowledgment}

P. Zhang is partially supported by the National Key R\&D
Program of China under Grant 2021YFA1000800 and the National
Natural Science Foundation of China under Grants 12421001,
12494542 and 12288201. Y. Liu is partially supported by the National
Natural Science Foundation of China under Grant 12494542. X. Li is supported by PRIN 2022 “Turbulent effects vs Stability in Equations from Oceanography” (TESEO), project number 2022HSSYPN.

\bookmarksetup{startatroot}

\clearpage
\renewcommand{\bibliofont}{\small}


\begin{thebibliography}{99}
\raggedright
\setlength{\itemsep}{2.5pt}
\markboth{References}{References}

\bibitem{CL}
D.~Chae and J.~Lee,
\emph{On the regularity of the axisymmetric solutions of the Navier--Stokes equations},
Math. Z. \textbf{239} (2002), 645--671.

\bibitem{CSYT}
C.-C.~Chen, R.~M.~Strain, H.-T.~Yau and T.-P.~Tsai,
\emph{Lower bound on the blow-up rate of the axisymmetric Navier--Stokes equations},
Int. Math. Res. Not. IMRN (2008), Art.~rnn016, 31 pp.

\bibitem{CSTY}
C.-C.~Chen, R.~M.~Strain, T.-P.~Tsai and H.-T.~Yau,
\emph{Lower bounds on the blow-up rate of the axisymmetric Navier--Stokes equations II},
Comm. Partial Differential Equations \textbf{34} (2009), 203--232.

\bibitem{CFZ}
H.~Chen, D.~Fang and T.~Zhang,
\emph{Regularity of 3D axisymmetric Navier--Stokes equations},
Discrete Contin. Dyn. Syst. \textbf{37} (2017), 1923--1939.

\bibitem{Lady}
O.~A.~Ladyzhenskaya,
\emph{On unique solvability ``in the large'' of three-dimensional Cauchy problem for Navier--Stokes equations with axial symmetry},
Zap. Nauchn. Sem. Leningrad. Otdel. Mat. Inst. Steklov. \textbf{7} (1968), 155--177 (in Russian).

\bibitem{LZ}
Z.~Lei and Q.~S.~Zhang,
\emph{Criticality of the axially symmetric Navier--Stokes equations},
Pacific J. Math. \textbf{289} (2017), 169--187.

\bibitem{LMNP}
S.~Leonardi, J.~M\'alek, J.~Ne\v cas and M.~Pokorn\'y,
\emph{On axially symmetric flows in $\R^3$},
Z. Anal. Anwend. \textbf{18} (1999), 639--649.

\bibitem{Leray33}
J.~Leray,
\emph{\'Etude de diverses \'equations int\'egrales non lin\'eaires et de quelques probl\`emes que pose l'hydrodynamique},
J. Math. Pures Appl. (9) \textbf{12} (1933), 1--82.

\bibitem{Liu}
Y.~Liu,
\emph{Solving the axisymmetric Navier--Stokes equations in critical spaces (I): The case with small swirl component},
J. Differential Equations \textbf{314} (2022), 287--315.

\bibitem{LiuZ}
Y.~Liu and P.~Zhang,
\emph{On the global well-posedness of 3-D axi-symmetric Navier--Stokes system with small swirl component},
Calc. Var. Partial Differential Equations \textbf{57} (2018), Art.~17, 31 pp.

\bibitem{O}
N.~C.~Overgaard,
\emph{On the taut string interpretation and other properties of the Rudin--Osher--Fatemi model in one dimension},
J. Math. Imaging Vision \textbf{61} (2019), 1276--1300.

\bibitem{Pal}
S.~Palasek,
\emph{A logarithmic regularity criterion for the axisymmetric Navier--Stokes equations},
preprint, \href{https://arxiv.org/abs/2610.29012v1}{arXiv:2610.29012v1} (2026).

\bibitem{UY}
M.~R.~Ukhovskii and V.~I.~Yudovich,
\emph{Axially symmetric flows of ideal and viscous fluids filling the whole space},
J. Appl. Math. Mech. \textbf{32} (1968), 52--62.

\bibitem{Wei}
D.~Wei,
\emph{Regularity criterion to the axially symmetric Navier--Stokes equations},
J. Math. Anal. Appl. \textbf{435} (2016), 402--413.

\bibitem{ZZ}
P.~Zhang and T.~Zhang,
\emph{Global axisymmetric solutions to three-dimensional Navier--Stokes system},
Int. Math. Res. Not. IMRN (2014), no.~3, 610--642.

\bibitem{QZ}
Q.~S.~Zhang,
\emph{A critical regularity condition on the angular velocity of axially symmetric Navier--Stokes equations},
preprint, \href{https://arxiv.org/abs/1505.00528}{arXiv:1505.00528} (2015).

\bibitem{Zhou}
D.~Zhou,
\emph{A special Hardy estimate in the axisymmetric swirl problem},
preprint, \href{https://arxiv.org/abs/2610.31435v1}{arXiv:2610.31435v1} (2026).
\end{thebibliography}
\end{document}